\documentclass[a4paper, reqno, 11pt]{amsart}
\usepackage{mlmodern}
\usepackage[utf8]{inputenc}
\usepackage[T1]{fontenc}
\usepackage{amsmath}
\usepackage{amssymb}
\usepackage{dsfont}
\usepackage{graphicx}
\usepackage{mathtools}
\usepackage{wasysym}

\usepackage{enumerate}
\usepackage{enumitem}
\usepackage{array}
\usepackage{amsfonts}
\usepackage{chngcntr}
\counterwithin{figure}{section}
\usepackage{amsthm}
\usepackage{xfrac}
\usepackage[dvipsnames]{xcolor}
\usepackage{tikz-cd}
\usepackage{pgfplots}
\pgfplotsset{compat=1.18}
\usetikzlibrary{arrows.meta}
\usepackage{algorithm}
\usepackage{algpseudocode}

\makeatletter
\def\paragraph{\@startsection{paragraph}{4}\z@\z@{-\fontdimen2\font}{\normalfont\bfseries}}
\makeatother

\usepackage[numbers, sort&compress]{natbib}

\usepackage[
urlcolor=pink,
linkcolor=magenta,
citecolor=Green,
colorlinks=true,
linktocpage=true
]{hyperref}

\allowdisplaybreaks

\tikzstyle{lien}
=[->,>=stealth,rounded
corners=5pt,thick]
\usepackage{geometry}
\usepackage{cleveref}

\crefformat{section}{\S#2#1#3} 
\crefformat{subsection}{\S#2#1#3}
\crefformat{subsubsection}{\S#2#1#3}

\newtheorem{thm}{Theorem}[section]
\newtheorem{prop}[thm]{Proposition}
\newtheorem{lem}[thm]{Lemma}
\newtheorem{cor}[thm]{Corollary}
\newtheorem{conj}[thm]{Conjecture}

\theoremstyle{definition}

\newtheorem{rem}[thm]{Remark}

\numberwithin{equation}{section}
\numberwithin{algorithm}{section}
\numberwithin{figure}{section}

\DeclareMathAlphabet{\mathpzc}{OT1}{pzc}{m}{it}

\newcommand{\R}{\mathbb{R}}
\newcommand{\N}{\mathbb{N}}
\newcommand{\E}[1]{\mathbb{E}\left[#1\right]}
\newcommand{\argmin}[1]{\underset{#1}{\mathrm{arg}\,\mathrm{min} \ }}
\newcommand{\argmax}[1]{\underset{#1}{\mathrm{arg}\,\mathrm{max} \ }}
\newcommand{\pSpace}{\mathcal{P}_2(\R^d)}
\newcommand{\phiSpace}[1]{\mathcal L^1(#1)}
\newcommand{\one}{\mathds{1}}
\newcommand{\rmax}{R_\mathrm{max}}
\newcommand{\pN}{\mathpzc{N}}
\newcommand{\pn}{\mathpzc{n}}

\newcommand{\myatop}[2]{
	\fontdimen10\textfont2=\fontdimen9\textfont2
	{\begingroup#1\endgroup\atop#2}}

\renewcommand{\exp}[1]{\mathrm{exp}\!\left(#1\right)}
\renewcommand{\ln}[1]{\mathrm{ln}\!\left(#1\right)}

\let\epsilon=\relax
\newcommand{\epsilon}{\varepsilon}
\let\d=\relax
\newcommand{\d}{\mathrm{d}}

\newcommand{\dx}{\d x}
\newcommand{\dy}{\d y}

\DeclareUnicodeCharacter{2217}{*}

\title[]{Iterating semi-discrete JKO steps by stochastic approximation}

\author[Thomas O. Gallouët]{Thomas O. Gallouët}
\address{Laboratoire de Mathématiques d'Orsay, INRIA, Universit{\'e} Paris-Saclay, 91405 Orsay cedex, France}
\email{thomas.gallouet@inria.fr}

\author[Quentin Giton]{Quentin Giton}
\address{Laboratoire de Mathématiques d'Orsay, INRIA, Universit{\'e} Paris-Saclay, 91405 Orsay, France}
\email{quentin.giton@universite-paris-saclay.fr}

\author[Ziad Kobeissi]{Ziad Kobeissi}
\address{Laboratoire des Signaux et Systèmes, INRIA, Universit{\'e} Paris-Saclay, CentraleSupélec, 91190 Gif-sur-Yvette, France}
\email{ziad.kobeissi@inria.fr}

\begin{document}
	\begin{abstract}
		We propose a scheme that iterates semi-discrete Jordan--Kinderlehrer--Otto (JKO) steps by stochastic approximation only, and analyse it for the Fokker--Planck equation, which can be seen as the Wasserstein gradient flow of the relative entropy with respect to the standard Gaussian.
		Each JKO step is solved through its Kantorovich semi-dual formulation, written as an expectation against the Gaussian equilibrium.
		When the current iterate is a uniform discrete measure supported on $N$ points, this formulation becomes the minimisation of a smooth convex functional on $\R^N$. 
		We solve it by projected stochastic gradient descent, using only Gaussian samples. 
		The next point cloud is obtained from the barycentres of the Laguerre cells, estimated by importance sampling. 
		We bound the error of one step by its optimisation, quantisation and Monte Carlo errors. 
		We then compare the iterates of the scheme with the solution of the Fokker--Planck equation.
		The error is bounded, uniformly in the number of steps, by the sum of the initial error, a time-discretisation term of order $\sqrt\tau$, and a space-discretisation term of order $N^{-\frac{1}{2d}}$ at fixed $\tau$, up to logarithmic factors.
		The space-discretisation error does not accumulate along the iterations. 
		We also prove convergence to the equilibrium at a geometric rate, up to the same space-discretisation term. 
		These bounds hold for explicit, polynomial sampling budgets, under a separation assumption on the point clouds, which we prove in dimension one for the exact barycentres.
		For a small time step, each step returns the velocity field of the Fokker--Planck equation at the computed measure, which is the target of flow matching along the variance-preserving diffusion path.
		Numerical experiments illustrate the flow tracking and the separation of the points along the iterations.
	\end{abstract}
	\maketitle
	
	\tableofcontents
	
	\section{Introduction}\label{sec:intro}
	
	We work on $\R^d$ with the Euclidean norm and write $\pSpace$ for the space of Borel probability measures with finite second-order moment, endowed with the Wasserstein-$2$ distance $W_2$.
	Given an energy $\mathcal E$ on $\pSpace$ and a time step $\tau>0$, the minimising movement scheme of Jordan, Kinderlehrer and Otto \cite{jordan_variational_1998} (the JKO scheme) recursively solves
	\begin{equation}\label{eq:JKO_scheme}
		\rho_{n+1}^\tau := \argmin{\rho\in\pSpace}\mathcal E(\rho)+\frac{1}{2\tau}W_2(\rho_n^\tau,\rho)^2,
	\end{equation}
	and its iterates approximate the gradient flow of $\mathcal E$ with respect to $W_2$.
	When $\mathcal E$ contains an entropy term, the minimiser is absolutely continuous.
	If the current iterate is a discrete measure supported on $N$ points, the transport problem in \eqref{eq:JKO_scheme} is therefore semi-discrete, and the step reduces to a problem over the $N$ weights of a Laguerre diagram (\cite{lmss2020} and Section \ref{sec:duality}).
	Iterating such steps raises two difficulties.
	First, the minimiser has to be quantised back to $N$ points before the next step.
	Second, the usual solvers of semi-discrete optimal transport integrate the density over each Laguerre cell \cite{merigot2011,levy_15,kitagawa2017convergencenewtonalgorithmsemidiscrete}, which requires a quadrature at each iteration.
	This paper proposes a way of iterating semi-discrete JKO steps in which both the step and the quantisation are written as expectations against a Gaussian measure, so that they are solved by stochastic approximation, from Gaussian samples only.
	
	We develop and analyse this approach for the Fokker--Planck equation
	\begin{equation}\label{eq:FPE}
		\partial_t\rho=\nabla\cdot(\rho\nabla(\ln{\rho}+V)),
	\end{equation}
	whose stationary solution is, under mild conditions on $V$, the Gibbs measure $\gamma\propto e^{-V}$.
	Equation \eqref{eq:FPE} is the gradient flow, with respect to $W_2$, of the relative entropy with respect to $\gamma$, up to an additive constant \cite{jordan_variational_1998},
	\begin{equation}\label{eq:free_energy}
		\mathcal E(\rho):=\int_{\R^d}V(x)\rho(\dx)+\int_{\R^d}\rho(x)\ln{\rho(x)}\dx.
	\end{equation}
	Throughout the paper, we take $V(x)=\frac12\|x\|^2$, so that the equilibrium $\gamma$ is the standard Gaussian: this is the prototypical setting in which every constant of the analysis can be made explicit.
	The analysis extends to potentials $V$ that are strongly convex and smooth, and partly to potentials that are strongly convex only outside a ball (Subsection \ref{subsec:beyond}).
	As an application, we obtain a Lagrangian scheme for \eqref{eq:FPE}, whose iterates are point clouds, and we prove that it tracks the solution of \eqref{eq:FPE} uniformly in time, with explicit sampling budgets (Section \ref{sec:multi step}).
	For a small time step, each step also computes the velocity fields that flow matching learns along the variance-preserving diffusion path, as explained below.
	
	Computing a JKO step requires solving an optimal transport problem coupled with the energy. 
	Eulerian methods represent the densities on a fixed grid or mesh. 
	Through the dynamic formulation of Benamou and Brenier \cite{benamou_computational_2000}, a JKO step becomes a convex problem over densities and momenta in space and time, solved by an augmented Lagrangian method \cite{benamou_carlier_laborde_2016} or by primal--dual splitting \cite{carrillo_craig_wang_wei_2021}. 
	Cancès, Gallouët and Todeschi \cite{cgt2020} discretise a linearisation of the step by upwind finite volumes, and Jacobs, Lee and Léger \cite{jll2021} solve the dual problem of the whole step by gradient ascent alternated with $c$-transforms. 
	Entropic regularisation \cite{cuturi2013sinkhorndistanceslightspeedcomputation, peyré2020computationaloptimaltransport} turns each step into a problem solved by scaling iterations \cite{peyre2015}. 
	The regularisation adds diffusion, and the regularised scheme converges to the gradient flow when the regularisation parameter vanishes fast enough with respect to $\tau$ \cite{cdps2017}. 
	On a grid of step $h$, all these methods handle at least of order $h^{-d}$ unknowns.
	
	Lagrangian methods move $N$ particles instead. 
	Semi-discrete optimal transport between a density and a point cloud amounts to maximising a concave function of the weights of a Laguerre diagram, by quasi-Newton or damped Newton methods that integrate the density over the cells \cite{merigot2011, levy_15, kitagawa2017convergencenewtonalgorithmsemidiscrete}. 
	Benamou, Carlier, Mérigot and Oudet \cite{bcmo2016} discretise a JKO step over convex functions defined on a point cloud, through a discrete Monge--Ampère operator built on Laguerre cells. 
	Leclerc, Mérigot, Santambrogio and Stra \cite{lmss2020} replace the entropy of a point cloud by its Moreau--Yosida regularisation with respect to $W_2$, that is, by the value of a JKO step started from the cloud, computed by semi-discrete optimal transport: the minimiser is a Gaussian restricted to each Laguerre cell, and each particle is driven towards the barycentre of its cell. 
	Convergence is proven in dimension one, and in higher dimension under an assumption on the cells that can be checked numerically. 
	Gallouët, Mérigot and Natale \cite{gallouet2022} use the same regularisation for the barotropic Euler and porous medium equations and prove, by a modulated energy argument, a bound of order $h_N^2\varepsilon^{-1}+h_N+\varepsilon+\tau\varepsilon^{-1}$ on the squared distance to smooth solutions on a compact domain, where $h_N$ is the particle scale and $\varepsilon$ the regularisation parameter, for discrete curves that satisfy the scheme exactly. 
	Each step of the present scheme moves the particles to the barycentres of the Laguerre cells of a JKO step started from the cloud, as in \cite{lmss2020}, with $\R^d$ in place of a compact domain and the entropy relative to $\gamma$ in place of the Boltzmann entropy. 
	Here, the JKO step is solved inexactly, by projected stochastic gradient descent driven by Gaussian samples, the barycentres are estimated by Monte Carlo, and both errors enter the bounds of Sections \ref{sec:one approx step} and \ref{sec:multi step}.
	
	The route to the scheme is the Kantorovich dual formulation, which represents the Wasserstein distance in terms of scalar potentials:
	\begin{equation}\label{eq:dual_kantorovich}
		W_2(\mu,\nu)^2 = \sup_{\varphi\in\phiSpace{\mu}}\left\{ \int\varphi(x)\mu(\dx)+\int\varphi^c(y)\nu(\dy) \right\},
	\end{equation}
	where $\varphi^c(y):=\inf_{x\in\R^d} c(x,y)-\varphi(x)$ is the $c$-transform of $\varphi$ \cite{villani_topics_nodate,villani_old_new}, and $\phiSpace{\mu}$ denotes the set of Borel functions $\varphi:\R^d\to[-\infty,\infty)$ with $\int|\varphi|\d\mu<\infty$.
	The dual problem of the whole JKO step, and not only of its transport cost, is solved on a grid in \cite{jll2021}, and its semi-dual form, an expectation with respect to the equilibrium, underlies the neural solver of \cite{choi2024scalablewassersteingradientflow}. 
	For the relative entropy and a uniform discrete current iterate, this semi-dual problem is the minimisation of a convex function of $N$ variables (Section \ref{sec:duality}). 
	This rewriting is what allows running a stochastic gradient descent (SGD) to solve a JKO step, without ever requiring a mesh, a quadrature or any evaluation of the current density. 
	The stochastic gradient treatment of semi-discrete Kantorovich duals, outside of any gradient flow context, goes back at least to \cite{genevay2016}, and has since been refined with variance-reduction and decreasing-regularisation schemes \cite{fx25, drag2025}. 
	The convergence analysis of such schemes has recently been revisited in \cite{fx25}, from which we borrow several proof methods. 
	The novelty here is the composition of these stochastic solvers along a gradient flow, and the error analysis that comes with it.

	Neural parametrisations of the JKO step target high-dimensional sampling and generative modelling: the transport map of each step is parametrised as the gradient of an input-convex neural network \cite{icnn, mokrov2021}, the energy of the flow is learned from population snapshots \cite{bunne2022}, the step is solved adversarially through its semi-dual formulation as a source-fixed unbalanced transport problem \cite{choi2024scalablewassersteingradientflow}, or each step is a residual block of a normalising flow \cite{xu_normalizing_2024}. 
	The inner problems are non-convex and their optimisation error is not controlled. 
	For the last model, Cheng, Lu, Tan and Xie \cite{cheng-lu-tan-xie23} prove geometric convergence to the equilibrium, in $W_2$ and in relative entropy, assuming that each step satisfies its first-order optimality condition up to an error $\varepsilon$. 
	Their bound has the structure of Theorem \ref{thm:cv to gaussian}, with $\varepsilon$ in place of the one-step error, which in the present work is derived from the sampling budgets.
	
	For a small time step, the scheme computes the velocity field targeted by flow matching \cite{lipman2023} along diffusion paths.
	With $V=\frac12\|\cdot\|^2$, equation \eqref{eq:FPE} is the Fokker--Planck equation of the Ornstein--Uhlenbeck process, the variance preserving diffusion of \cite{song2021sde} with constant noise rate.
	It is also the continuity equation of the velocity field $-\nabla\ln{\frac{\varrho_t}{\gamma}}$, where $\varrho_t$ denotes the solution.
	This field drives the probability flow ODE of \cite{song2021sde}, and, after time reversal and a linear change of time, flow matching along the variance-preserving path regresses onto it \cite[Example I and Appendix D]{lipman2023}.
	In the present scheme, one step computes a potential $\theta\in\R^N$, which partitions $\R^d$ into $N$ Laguerre cells (Section \ref{subsec:SD}).
	On the cell of $x_i$, the computed measure $\tilde\rho$ satisfies $-\nabla\ln{\frac{\tilde\rho}{\gamma}}(y)=\frac{y-x_i}{\tau}$.
	Each step therefore provides in closed form the velocity field of \eqref{eq:FPE} at the computed measure, through a stochastic convex optimisation over $N$ variables.
	The bounds of Section \ref{sec:multi step} concern the measures, and the convergence of the velocity fields is not studied here.
	
	\subsection{The scheme}\label{subsec:scheme}
	
	Starting from a uniform discrete measure $\hat\rho_0$ supported on $N$ points, one step of the scheme, denoted $\mathpzc T$ (Algorithm \ref{alg:T}), consists of three stages. 
	First, the Kantorovich semi-dual functional of the JKO step from the current cloud is minimised by a projected SGD over $\R^N$, using $K$ Gaussian samples; the feasible set of the projection being an explicit $\ell^\infty$ ball of radius at most $\frac{\ln{N}}{2}$ which is proven to contain the optimal potential. 
	Second, the next iterate (an absolutely continuous measure which, as we show, is a ``gluing'' of contracted Gaussians over the Laguerre cells of the computed potential) is discretised back onto $N$ points by one step of a Lloyd-type algorithm \cite{lloyd82,merigot21}: the new points are the approximated barycentres of the cells, using Monte Carlo estimates with importance sampling with $M$ further samples.
	Third, the points are projected onto a fixed ball, which confines the whole trajectory. 
	The output is again a uniform discrete measure, and this procedure can be iterated.
	
	\subsection{Contributions}
	
	\begin{enumerate}
		\item \emph{A JKO step as a stochastic optimisation problem.} We prove that a JKO step for the relative entropy is equivalent to the minimisation, over Kantorovich potentials, of an integral against the equilibrium $\gamma$, from whose minimiser the JKO step is recovered explicitly (Theorems \ref{thm:dual_JKO} and \ref{thm:removing_the_log}). 
		This opens the way to mesh-free numerical methods based on stochastic approximation, which only use samples. 
		When the current measure is discrete, the problem is a convex minimisation over $\R^N$, which we solve by projected stochastic gradient descent with a proven convergence rate (Proposition \ref{prop:pSGD_conv_SD}). 
		Its output is an absolutely continuous measure, close to the JKO step in $W_2$ (Proposition \ref{prop:SGDE}).
		
		\item \emph{Iterating semi-discrete JKO steps.} We build an iterative scheme approximating the JKO scheme, which takes a point cloud as input and returns a new point cloud (Algorithm \ref{alg:T}). 
		It couples the stochastic solver of the previous item with one step of Lloyd's algorithm \cite{lloyd82,merigot21}, whose barycentres are estimated by Monte Carlo with importance sampling. 
		The scheme is mesh-free and can be implemented in any dimension: it never constructs the Laguerre cells, which the standard solvers of semi-discrete optimal transport compute explicitly in order to integrate over them \cite{merigot2011, levy_15, kitagawa2017convergencenewtonalgorithmsemidiscrete}.
		We bound the expected $W_2$ distance between one step of the scheme and the exact JKO step, with explicit sampling budgets (Theorem \ref{thm:budgets}).
		
		\item \emph{Convergence to the Fokker--Planck flow.} We prove that the iterates of the scheme converge to the solution of \eqref{eq:FPE}, uniformly in time, when the number of points tends to infinity and the time step tends to zero at a compatible rate, with explicit polynomial sampling budgets and under a separation assumption on the point clouds (Theorem \ref{thm:flow tracking}).
		
		\item \emph{Long-time behaviour.} We prove that the iterates converge to the equilibrium $\gamma$ at a geometric rate, up to a stationary error of the order of the space discretisation (Theorem \ref{thm:cv to gaussian}).
		
		\item \emph{Beyond the Gaussian equilibrium.} The scheme and its analysis extend to an equilibrium proportional to $e^{-V}$, with $V$ strongly convex and smooth: the one-step bounds hold with explicit changes in the constants, and the rates hold with the time step multiplied by the convexity modulus of $V$ (Subsection \ref{subsec:beyond}).
		For potentials that are strongly convex only outside a ball, the sampling and the confinement of the iterates carry over, but not the rates (Subsection \ref{subsec:beyond}).
	\end{enumerate}
	
	The convergence results assume that, at every step, the point cloud $X=(x_1,\dots,x_N)$ produced by the scheme satisfies $\min_{i\neq j}\|x_i-x_j\|\geq CN^{-\frac1d}$, for some constant $C>0$ (Assumption \ref{ass:isotropic packing}), except on an event of small probability (Assumption \ref{ass:standing}).
	We expect this condition to hold, and it can be checked numerically.
	Section \ref{sec:numerics} reports how it behaves along the flow.

	Up to logarithmic factors and to constants depending on $d$, $C$, $\varrho_0$ and the radius of the initial cloud, and for $\tau\leq1$, the bounds are of the following orders.
	One step of the scheme is at expected distance of order $\tau^{-\frac{d+1}{4}}N^{-\frac{1}{2d}}$ from the exact JKO step, with of order $N$ Monte Carlo samples and at most of order $N^{3+\frac{7}{2d}}$ projected SGD iterations, up to factors polynomial in $\frac1\tau$ (Theorem \ref{thm:budgets}).
	After $n$ steps, the expected distance to the solution of \eqref{eq:FPE} at time $n\tau$ is at most the initial distance multiplied by $(1+\tau)^{-n}$, plus terms of order $\sqrt\tau$ and $\tau^{-1-\frac{d+1}{4}}N^{-\frac{1}{2d}}$, uniformly in $n$ (Theorem \ref{thm:flow tracking}).
	Taking $\tau$ of order $N^{-\frac{2}{d(d+7)}}$ balances the last two terms, which gives an error of order $N^{-\frac{1}{d(d+7)}}$.
	If the clouds stay in a ball of radius of order $\sqrt{\ln{N}}$, as samples of $\gamma$ do, the factor $\tau^{-\frac{d+1}{4}}$ disappears, the budgets contain no negative power of $\tau$, and taking $\tau$ of order $N^{-\frac{1}{3d}}$ gives an error of order $N^{-\frac{1}{6d}}$ (Subsection \ref{subsec:gamma scale}).
	The distance to $\gamma$ decays like $(1+\tau)^{-n}$ down to a floor of the same order as the last term (Theorem \ref{thm:cv to gaussian}).
	These budgets are much larger than those used in Section \ref{sec:numerics}.
	
	The semi-discrete regime considered here, with a fixed number of particles, falls outside the convergence framework of Di Marino, Naldi and Villa \cite{dimarino2025}, who assume access to approximate JKO steps satisfying summability conditions on their errors.
	Applied to our setting with atomic iterates, their convergence results would require the number of particles to tend to infinity along the iterations, since the limiting equilibrium is Gaussian.
	Here, we keep the number $N$ of particles fixed throughout the evolution and explicitly construct the approximate JKO step, with bounds on its optimisation, quantisation and Monte Carlo errors.
	
	\subsection{Structure of the paper}
	
	Section \ref{sec:duality} derives the dual formulation of a JKO step and removes its logarithm. 
	It then specialises the problem to a uniform discrete current iterate, for which the dual problem is the minimisation of the convex function $G_X^\tau$ on $\R^N$.
	We prove that its minimiser is unique and lies in an explicit ball.
	We also prove that $G_X^\tau$ is smooth, has quadratic growth, and is strongly convex near its minimiser.
	Section \ref{sec:pSGD} introduces the projected stochastic gradient descent, proves its convergence rate, and gives a number of iterations under which the cell masses of the computed potential lie in $[\frac{1}{2N},\frac{3}{2N}]$ with high probability. 
	Section \ref{sec:barycentric map} shows that the barycentres of the Laguerre cells then remain in a fixed ball, which confines the iterates. 
	Section \ref{sec:one approx step} describes one step of the scheme (Algorithm \ref{alg:T}) and bounds its distance to the exact JKO step by bounding separately the quantisation, Monte Carlo and optimisation errors. 
	Section \ref{sec:multi step} iterates the scheme, compares it with the solution of \eqref{eq:FPE} and with the equilibrium $\gamma$, and ends with Subsection \ref{subsec:beyond}, which explains how the analysis extends to equilibria proportional to $e^{-V}$, with $V$ strongly convex and smooth or with quadratic growth outside a ball.
	Section \ref{sec:numerics} presents the numerical experiments, and Section \ref{sec:conclusion} discusses open questions. 
	Appendix \ref{app:gaussian} gathers the properties of the Gaussian-like measures produced by a JKO step, and Appendix \ref{app:moment} propagates along the scheme a Gaussian moment of the point clouds, which bounds the second moment of the stochastic gradients when the projected SGD samples from $\gamma$.
	
	\section{A JKO step via Kantorovich duality}\label{sec:duality}
	
	Let $d\in\N^{*}$ denote the dimension and let $\gamma$ be the standard Gaussian $\mathcal{N}(0,I_{d})$. Let $\pSpace$ be the space of Borel probability measures on $\R^d$ with finite second-order moment and let $\rho_{0}\in\pSpace$. Finally, let $\tau>0$ and consider the JKO iterates $(\rho_{n}^{\tau})_{n\in\N}$ coming from \eqref{eq:JKO_scheme} for the free energy \eqref{eq:free_energy} with potential
	\begin{equation*}
		V(x) = \frac{\| x\|^{2}}{2}.
	\end{equation*}
	Throughout the paper, we use the cost function $c(x,y)=\| x-y\|^{2}$, so that the dual formulation \eqref{eq:dual_kantorovich} can be written
	\begin{equation*}
		\frac{1}{2\tau}W_{2}(\mu,\nu)^{2} = \sup_{\psi\in\phiSpace{\mu}}\left\{ \int\psi
		(x)\mu(\d x)+\int\psi^{c_\tau}(y)\nu(\d y) \right\},
	\end{equation*}
	where we used the notation $c_\tau(x,y):=\frac{\|x-y\|^2}{2\tau}$, and where $\psi^{c_{\tau}}(y):=\inf_{x\in\R^d}\{c_{\tau}(x,y)-\psi(x)\}$ is the $c_\tau$-transform of $\psi$. 	Here $\phiSpace{\mu}$ denotes the set of Borel functions $\varphi:\R^d\to[-\infty,\infty)$ with $\int|\varphi|\d\mu<\infty$.
	
	\subsection{A dual formula for one JKO step}
	
	Let $\mu\in\pSpace$ be a fixed arbitrary measure.
	
	\begin{thm}\label{thm:dual_JKO}
		Let $\mu\in\pSpace$, $\tau>0$, and define
		\begin{equation*}
			\tilde J^\tau(\psi):=\ln{\int_{\R^d}\exp{-\psi^{c_\tau}(y)}\gamma(\dy)}-\int_{\R^d}\psi(x)\mu(\dx),\quad \mathcal F_\mu^\tau(\rho):=\mathcal E(\rho)+\frac{1}{2\tau}W_2(\mu,\rho)^2.
		\end{equation*}
		Then:
		\begin{enumerate}
			\item \emph{(Duality)} $\inf_{\rho\in\pSpace}\mathcal{F}_\mu^\tau(\rho)=-\frac d2\ln{2\pi} -\inf_{\psi\in\phiSpace{\mu}}\tilde J^\tau(\psi)$.
			\item\emph{(Primal attainment)} $\mathcal F_\mu^\tau$ admits a unique minimiser $\rho^\star\in\pSpace$.
			\item\emph{(Dual attainment and primal recovery)} The infimum of $\tilde J^\tau$ is attained at some $\psi^\star\in\phiSpace{\mu}$, and
			\begin{equation}\label{eq:gibbs recovery}
				\rho^\star(\dy)=\frac{1}{Z(\psi^\star)}\exp{-\psi^{\star,c_\tau}(y)}\gamma(\dy),\quad Z(\psi):=\int_{\R^d}\exp{-\psi^{c_\tau}(y)}\gamma(\dy).
			\end{equation}
		\end{enumerate}
	\end{thm}
	
	The proof can be found in Appendix \ref{app:proof of 2.1}, it relies on standard arguments from optimal transport.
	
	The above theorem allows us to rewrite the problem of solving one JKO step as minimising its dual functional $\tilde J^\tau=\ln{Z(\psi)}-\int\psi\d\mu$.
	
	\begin{prop}\label{prop:J tilde convex}
		The dual functional $\tilde J^\tau$ is convex.
	\end{prop}
	\begin{proof}
		Since $\tilde{J}^\tau$ is the sum of $\ln{Z(\psi)}$ and a linear term, it is enough to prove that $\ln{Z(\psi)}$ is convex. Let $\psi_{0},\psi_{1}\in\phiSpace{\mu}$ and $\psi_{t} := (1-t)\psi_{0}+t\psi_{1}$, for $t\in(0,1)$.
		The map $\psi\mapsto\psi^{c_\tau}(y)$ is concave, as an infimum of affine functions of $\psi$, so that $\psi_t^{c_\tau}\geq(1-t)\psi_0^{c_\tau}+t\psi_1^{c_\tau}$.
		Since $x\mapsto\exp{-x}$ is non-increasing, this gives, for all $y\in\R^d$,
		\begin{equation*}
			e^{-\psi^{c_\tau}_t(y)}\leq\left(e^{-\psi^{c_\tau}_0(y)}\right)^{1-t}\left(e^{-\psi^{c_\tau}_1(y)}\right)^{t}.
		\end{equation*}
		Integrating both sides with respect to $\gamma$ and applying H\"older's inequality with exponents $\frac{1}{1-t}$ and $\frac{1}{t}$ to the right-hand side yields $Z(\psi_t)\leq Z(\psi_0)^{1-t}Z(\psi_1)^t$. 
		We conclude by taking the logarithm in the latter inequality.
	\end{proof}
	
	In Theorem \ref{thm:removing_the_log} below, we will state that, up to an additive constant, minimising $\tilde{J}^\tau$ is equivalent to minimising $J^\tau$ defined by
	\begin{equation}\label{eq:J_functional} 
		J^{\tau}(\psi) := \int_{\R^d}\exp{-\psi^{c_\tau}(y)}\gamma(\d y)-\int_{\R^d}\psi(x)\mu(\d x).
	\end{equation}
	The functionals $\tilde J^\tau$ and $J^\tau$ only differ by an additional logarithm in $\tilde J^\tau$.
	Without it, $J^\tau$ is an integral, so that a minimiser of $J^\tau$ can be approximated by stochastic gradient descent (SGD) \cite{genevay2016}.
	This is the main motivation for introducing $J^\tau$, and we prove explicit convergence rates for our SGD method on $J^\tau$ (Proposition \ref{prop:pSGD_conv_SD}, in the semi-discrete setting).

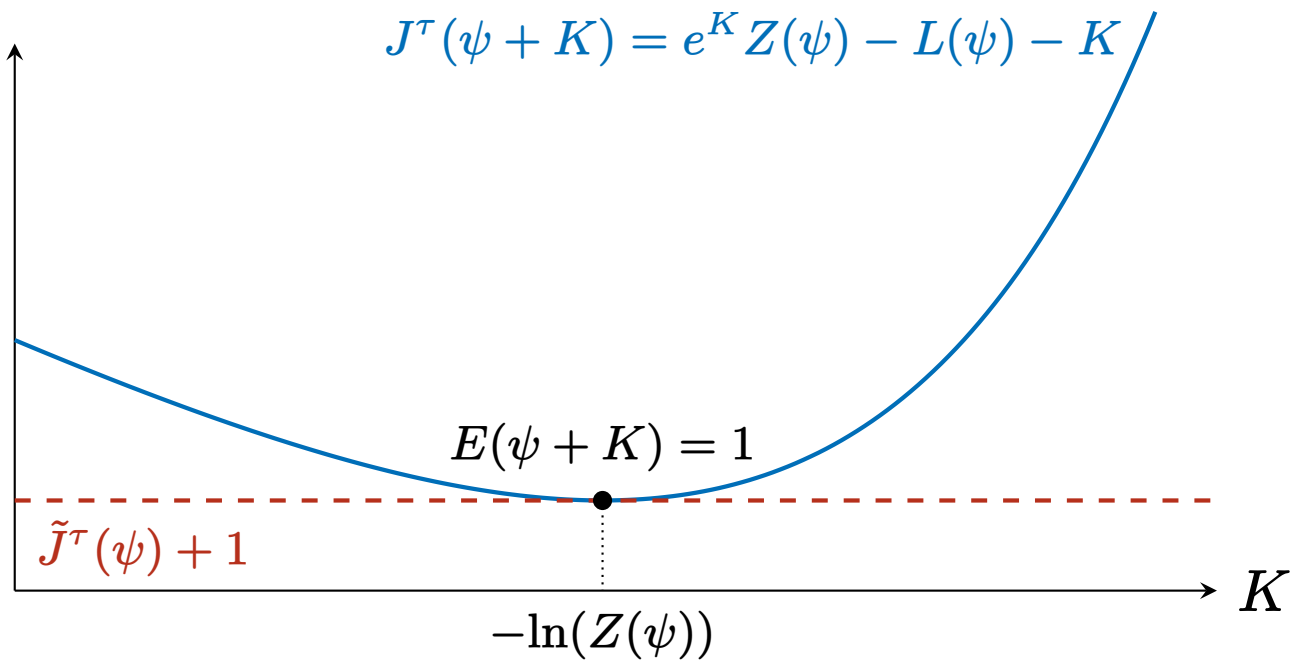
\begin{figure}[ht]
		\centering
		\begin{tikzpicture}
			\begin{axis}[width=0.62\textwidth,height=5.2cm,axis lines=left,xmin=-2.6,xmax=1.3,ymin=0.6,ymax=4.2,xtick=\empty,ytick=\empty,xlabel={$K$},xlabel style={at={(axis description cs:1,0)},anchor=west},ylabel={},samples=150,clip=false]
				\addplot[thick,NavyBlue,domain=-2.6:1.1] {2*exp(x)-0.5-x} node[pos=0.97,left,font=\footnotesize] {$J^\tau(\psi+K)=e^KZ(\psi)-L(\psi)-K$};
				\addplot[thick,BrickRed,dashed,domain=-2.6:1.3] {0.69315-0.5+1} node[pos=0,below right,font=\footnotesize] {$\tilde J^\tau(\psi)+1$};
				\fill[black] (axis cs:-0.69315,1.19315) circle (1.8pt);
				\draw[densely dotted] (axis cs:-0.69315,1.19315)--(axis cs:-0.69315,0.6) node[below,font=\footnotesize] {$-\ln{Z(\psi)}$};
				\node[font=\footnotesize,anchor=south] at (axis cs:-0.69315,1.25) {$E(\psi+K)=1$};
			\end{axis}
		\end{tikzpicture}
		\caption{Along the orbit $\{\psi+K:K\in\R\}$, $\tilde J^\tau$ is constant, whereas $J^\tau$ is strictly convex in $K$ and touches the level $\tilde J^\tau(\psi)+1$ once, at the shift for which $Z(\psi+K)=1$. Minimising $J^\tau$ thus minimises $\tilde J^\tau$ and selects the normalised representative of each orbit.}
		\label{fig:removing log}
	\end{figure}

	Removing the logarithm has a cost.
	The functional $\tilde J^\tau$ is invariant under the addition of a constant to $\psi$, whereas $J^\tau$ is not, so that a minimiser of $J^\tau$ satisfies the additional constraint $Z(\psi)=1$ (Theorem \ref{thm:removing_the_log} below).
	In practice, minimising $J^\tau$ thus also approximates a normalising constant, which minimising $\tilde J^\tau$ does not require.
	Approximating a normalising constant is known to be difficult, especially in large dimension.
	However, we are mostly interested in $\psi$ for its gradient, from which the optimal flow is recovered.
	A rough approximation of the constant should therefore not badly affect the numerical approximation, as long as the rest of $\psi$ is accurately approximated.
	\begin{thm}\label{thm:removing_the_log}
		With $J^\tau$ the functional \eqref{eq:J_functional}, we have
		\begin{equation*}
			\argmin{\psi\in\phiSpace{\mu}}J^{\tau}(\psi) \subseteq \argmin{\psi\in\phiSpace{\mu}}
			\tilde{J}^{\tau}(\psi)\quad\text{and}\quad
			\argmin{\myatop{\psi\in\phiSpace{\mu}}{Z(\psi)=1}}\tilde J^{\tau}(\psi) = \argmin{\psi\in\phiSpace{\mu}}
			J^{\tau}(\psi).
		\end{equation*}
	\end{thm}
	\begin{proof}
		Let $L(\psi):=\int_{\R^d}\psi(x)\mu(\d x)$, so that we can write
		\begin{equation*}
			\tilde{J}^{\tau}(\psi) = \ln{Z(\psi)}-L (\psi) \quad\mathrm{and}\quad J^{\tau}(\psi) = Z(\psi)-L (\psi).
		\end{equation*}
		Let $K\in\R$, we thus have
		\begin{equation*}
			\tilde J^\tau(\psi+K)=\tilde{J}^\tau(\psi)\quad\text{and}\quad J^\tau(\psi+K)=e^KZ(\psi)-L(\psi)-K.
		\end{equation*}
		For fixed $\psi$, minimising $J^\tau$ in $K$ yields $K_\mathrm{opt}=-\ln{Z(\psi)}$ and therefore
		\begin{equation*}
			\min_K J^\tau(\psi+K)=1+\ln{Z(\psi)}-L(\psi)=\tilde{J}^\tau(\psi)+1.
		\end{equation*}
		Hence, $J^\tau\geq\tilde{J}^\tau+1$ on each translation orbit $\{\psi+K\::\: K\in \R\}$ (Figure \ref{fig:removing log}), with equality if, and only if, $Z(\psi)=1$ (which is the unique positive solution to $x-\ln{x}-1=0$). We thus have shown that
		\begin{equation*}
			\argmin{\psi\in\phiSpace{\mu}}J^{\tau}(\psi) \subseteq \argmin{\psi\in\phiSpace{\mu}}
			\tilde{J}^{\tau}(\psi)\quad\text{and}\quad
			\argmin{\myatop{\psi\in\phiSpace{\mu}}{Z(\psi)=1}}\tilde J^{\tau}(\psi) = \argmin{\psi\in\phiSpace{\mu}}
			J^{\tau}(\psi).
		\end{equation*}
	\end{proof}
	
	As stated before, $J^\tau$ can be written as a single expectation
	\begin{equation*}
		J^{\tau}(\psi) = \mathbb{E}_{y\sim\gamma}\left[\exp{-\psi^{c_\tau}(y)}
		-\int\psi(x)\mu(\d x)\right],
	\end{equation*}
	allowing us to numerically approximate one of its minimisers $\psi^\star$, if it exists, using a stochastic gradient descent algorithm.
	This transformation has a price: the stochastic gradients have an exponential scale, which a projection must contain.
	Both are discussed in Section \ref{sec:pSGD}.
	
	\subsection{Semi-discrete parametrisation}\label{subsec:SD}
	
	Let $X=(x_1,\dots,x_N)\in(\R^d)^N$ be a point cloud, where $N\in\N^\star$. 	If we model $\mu$ as a discrete uniform measure $\mu=\frac{1}{N}\sum_{i=1}^N \delta_{x_i}$ over the $N$ points of $X$, a Kantorovich potential only matters through its values $\theta=(\theta_1,\dots,\theta_N)^\top\in\R^N$ at the atoms. Indeed, among the elements of $\phiSpace{\mu}$ taking the values $\theta_i$ at the points $x_i$, the one equal to $-\infty$ off $X$ has the largest $c_\tau$-transform, the infimum over $\R^d$ being at most the minimum over the atoms, namely
	\begin{equation*}
		\theta^{c_\tau}(y):=\min_{1\leq i\leq N}\left\{c_\tau(x_i,y)-\theta_i\right\},\qquad y\in\R^d.
	\end{equation*}
	We therefore identify potentials with vectors $\theta\in\R^N$ and call $\theta$ the potential. Let $\mathbb D_N$ denote the generalised diagonal
	\begin{equation*}
		\mathbb D_N := \{ X\in(\R^d)^N\::\: \exists i\neq j,\ x_i=x_j \}.
	\end{equation*}
	From here on, we assume $X\in(\R^d)^N\setminus\mathbb D_N$. Given such a point cloud and a vector $\theta\in\R^N$, one can partition the space $\R^d$ into Laguerre cells
	\begin{equation}\label{eq:Lag_cells}
		\mathrm{Lag}_i(X,\theta) := \left\{ y\in\R^d\::\: \forall j\in[\![1,N]\!],\ c_\tau(x_i,y)-\theta_i \leq c_\tau(x_j,y)-\theta_j \right\}.
	\end{equation}
	The dual functional $J^\tau$ restricted to the above parametrisation becomes
	\begin{align}\label{eq:G_sd}
		G_X^\tau(\theta):= J^\tau(\psi_\theta) &= \int_{\R^d} e^{-\min_{1\leq i\leq N}\{c_\tau(x_i,y)-\theta_i\}}\gamma(\dy)-\frac1N\sum_{i=1}^{N}\theta_i \notag \\
		&=\sum_{i=1}^{N}\mu_i(X,\theta)-\frac1N\sum_{i=1}^{N}\theta_i, 
	\end{align}
	where $\mu_i(X,\theta):=\int_{\mathrm{Lag}_i(X,\theta)} e^{\theta_i-c_\tau(x_i,y)}\gamma(\dy)$. By completing the square, we write
	\begin{equation}\label{eq:sq completion}
		e^{\theta_i-c_\tau(x_i,y)}\gamma(y)=A_i(X,\theta)\pn_{X,i}(y),\qquad A_i(X,\theta)=\left(\frac{\tau}{1+\tau}\right)^\frac{d}{2}e^{\theta_i-\frac{\|x_i\|^2}{2(1+\tau)}},
	\end{equation}
	where $\gamma$ and $\pn_{X,i}$ respectively denote the density of the standard Gaussian and of the Gaussian $\pN_{X,i}:=\mathcal N(\frac{x_i}{1+\tau},\frac{\tau}{1+\tau}I_d)$, both with respect to the Lebesgue measure.
	\begin{lem}\label{lem:gradient of G}
		Let $X\in(\R^d)^N\setminus\mathbb D_N$. Then, the functional $G_X^\tau$ is differentiable everywhere and
		\begin{equation}\label{eq:grad G}
			\partial_{\theta_i}G_X^\tau(\theta)=\mu_i(X,\theta)-\frac1N,\qquad \vert\partial_{\theta_i}G_X^\tau(\theta)\vert\leq\max\left\{A_i(X,\theta);\frac1N\right\}.
		\end{equation}
	\end{lem}
	\begin{proof}
		Fix $\theta\in\R^N$ and $y\in\R^d$.
		The map $\vartheta\mapsto e^{\max_i\{\vartheta_i-c_\tau(x_i,y)\}}$ is differentiable at $\theta$ as soon as $y$ does not lie on the boundary between two Laguerre cells.
		Since the points $x_i$ are distinct, these boundaries have $\gamma$-measure zero, so the map is differentiable at $\theta$ for $\gamma$-almost every $y$.
		Its partial derivatives are bounded by $e^{\|\vartheta\|_\infty}$, which is locally uniformly integrable.
		Differentiating under the integral therefore gives $\partial_{\theta_i}G_X^\tau(\theta)=\mu_i(X,\theta)-\frac1N$.
		For the bound, we use $0\leq\mu_i(X,\theta)\leq A_i(X,\theta)$:
		\begin{equation*}
			\left\vert\mu_i(X,\theta)-\frac1N\right\vert\leq\max\left\{\mu_i(X,\theta);\frac1N\right\}\leq\max\left\{A_i(X,\theta);\frac1N\right\}.
		\end{equation*}
	\end{proof}
	In what follows, we show that $G_X^\tau$ admits a unique minimiser.
	We first introduce, for $\theta\in\R^N$, the function $F_\theta(y):=\max_{1\leq i\leq N}e^{\theta_i-c_\tau(x_i,y)}$ and the probability measure
	\begin{equation*}
		\tilde\rho_{X,\theta}(\dy):=\frac{1}{Z_{X,\theta}}F_\theta(y)\gamma(\dy),\qquad Z_{X,\theta}:=\int_{\R^d}F_\theta\d\gamma=\sum_{j=1}^N\mu_j(X,\theta).
	\end{equation*}
	The last equality holds because $F_\theta=e^{\theta_j-c_\tau(x_j,\cdot)}$ on $\mathrm{Lag}_j(X,\theta)$, so that $\mu_j(X,\theta)$ is the mass of this cell under the unnormalised measure $F_\theta\gamma$.
	In particular, $G_X^\tau(\theta)=Z_{X,\theta}-\frac{1}{N}\sum_i\theta_i$.
	The normalised mass of the $i$-th cell and, whenever it is positive, its barycentre are
	\begin{equation*}
		p_i(X,\theta):=\tilde\rho_{X,\theta}(\mathrm{Lag}_i(X,\theta))=\frac{\mu_i(X,\theta)}{Z_{X,\theta}},\qquad b_i(X,\theta):=\frac{1}{p_i(X,\theta)}\int_{\mathrm{Lag}_i(X,\theta)} y\,\tilde\rho_{X,\theta}(\dy).
	\end{equation*}
	\begin{prop}\label{prop:unique_min_SD}
		Let $X\in(\R^d)^N\setminus\mathbb D_N$. The functional $G_X^\tau$ has a unique minimiser denoted $\theta_X^\star$ which satisfies $Z_{X,\theta^\star_X}=1$ and
		\begin{equation*}
			\argmin{\rho\in\pSpace}\left\{\mathcal E(\rho)+\frac{1}{2\tau}W_2(\mu,\rho)^2\right\}=\tilde\rho_{X,\theta_X^\star}.
		\end{equation*}
	\end{prop}
	\begin{proof}
		We first show that $G_X^\tau$ has a minimiser.
		By dominated convergence on every ball of $\R^N$, $G_X^\tau$ is continuous.
		It is convex, since $\theta\mapsto\theta^{c_\tau}(y)$ is concave for every $y$.
		It remains to show that it is coercive.
		Let $i^\star$ be an index such that $\theta_{i^\star}=\max_i\theta_i$.
		Keeping only the term $i^\star$ in the maximum gives
		\begin{equation*}
			\int_{\R^d}\max_i e^{\theta_i-c_\tau(x_i,y)}\gamma(\dy)\geq e^{\theta_{i^\star}}\int_{\R^d}\exp{-\frac{\|x_{i^\star}-y\|^2}{2\tau}}\gamma(\dy)=A_{i^\star}(X,0)e^{\theta_{i^\star}}>0,
		\end{equation*}
		where the equality comes from integrating \eqref{eq:sq completion} with $\theta=0$. Hence, we obtain
		\begin{equation*}
			G_X^\tau(\theta)\geq\Big(\min_j A_j(X,0)\Big)e^{\theta_{i^\star}}-\frac{1}{N}\sum_{i=1}^N \theta_i.
		\end{equation*}
		Now let $\|\theta\|\to\infty$ along a sequence. Up to a subsequence, two things can happen:
		\begin{itemize}
			\item either $\max_i \theta_i\to\infty$, and then $G_X^\tau(\theta)\geq\Big(\min_j A_j(X,0)\Big)e^{\max_i\theta_i}-\max_i\theta_i\to\infty$;
			\item or $\max_i \theta_i\leq C_0$ along the sequence, for some $C_0$. Since $\|\theta\|\to\infty$, we then have $\min_i\theta_i\to-\infty$, and
			\begin{equation*}
				G_X^\tau(\theta)\geq-\frac1N\sum_i\theta_i\geq-\frac{N-1}{N}C_0-\frac1N\min_i\theta_i\to+\infty.
			\end{equation*}
		\end{itemize}
		Hence, $G_X^\tau$ has at least one minimiser.
		
		By Lemma \ref{lem:gradient of G}, any minimiser $\theta^\star$ of $G_X^\tau$ satisfies the first-order condition
		\begin{equation}\label{eq:first_order_SD}
			\forall 1\leq i\leq N,\quad \mu_i(X,\theta^\star)=\frac{1}{N}.
		\end{equation}		
		We now identify the JKO iterate.
		Let $\theta^\star$ be any minimiser of $G_X^\tau$, and abbreviate $\tilde\rho:=\tilde\rho_{X,\theta^\star}$.
		Summing the first-order condition \eqref{eq:first_order_SD} over the indices gives $Z_{X,\theta^\star}=\sum_i\mu_i(X,\theta^\star)=1$.
		Hence $p_i(X,\theta^\star)=\frac1N$ for every $i$, and $\frac{\d\tilde\rho}{\d\gamma}=e^{-\theta^{\star,c_\tau}}$.
		Since $c_\tau\geq0$,
		\begin{equation*}
			-\max_i\theta_i^\star\leq\theta^{\star,c_\tau}(y)\leq c_\tau(x_1,y)-\theta_1^\star.
		\end{equation*}
		So $\frac{\d\tilde\rho}{\d\gamma}$ is bounded, $\tilde\rho\in\pSpace$, and $\theta^{\star,c_\tau}$ is integrable against every $\rho\in\pSpace$.
		
		We start by bounding the cost from below.
		By definition of the $c_\tau$-transform,
		\begin{equation}\label{eq:ctau ineq}
			\theta_i^\star+\theta^{\star,c_\tau}(y)\leq c_\tau(x_i,y)\qquad\text{for all }i\text{ and }y.
		\end{equation}
		Let $\rho\in\pSpace$, and let $\pi$ be an optimal coupling of $(\mu,\rho)$ for the cost $c_\tau$.
		Integrating \eqref{eq:ctau ineq} against $\pi$, whose first marginal $\mu$ gives mass $\frac1N$ to each $x_i$, gives
		\begin{equation}\label{eq:transport lower bound}
			\frac{1}{2\tau}W_2(\mu,\rho)^2\geq\frac1N\sum_i\theta_i^\star+\int\theta^{\star,c_\tau}\d\rho.
		\end{equation}
		For $\rho=\tilde\rho$, this is an equality.
		Indeed, the cell boundaries are $\gamma$-negligible, so the assignment map $T(y):=x_i$ on $\mathrm{Lag}_i(X,\theta^\star)$ is defined $\tilde\rho$-almost everywhere.
		It satisfies $T_\#\tilde\rho=\sum_ip_i(X,\theta^\star)\delta_{x_i}=\mu$, and equality holds in \eqref{eq:ctau ineq} along it: $c_\tau(T(y),y)=\theta^\star_{T(y)}+\theta^{\star,c_\tau}(y)$.
		Integrating this equality against $\tilde\rho$ shows that the coupling $(T,\mathrm{id})_\#\tilde\rho$ has cost equal to the right-hand side of \eqref{eq:transport lower bound}, which is therefore also at least $\frac{1}{2\tau}W_2(\mu,\tilde\rho)^2$.
		
		We then bound the entropy.
		Let $\rho\in\pSpace$ with $\mathcal F_\mu^\tau(\rho)<\infty$.
		Then $\rho\ll\gamma$, and hence $\rho\ll\tilde\rho$, since $\frac{\d\tilde\rho}{\d\gamma}=e^{-\theta^{\star,c_\tau}}>0$.
		Since $\ln{\frac{\d\tilde\rho}{\d\gamma}}=-\theta^{\star,c_\tau}$, we have
		\begin{equation*}
			\mathrm{KL}(\rho\vert\vert\gamma)=\mathrm{KL}(\rho\vert\vert\tilde\rho)-\int\theta^{\star,c_\tau}\d\rho.
		\end{equation*}
		Since $\mathcal E(\rho)=\mathrm{KL}(\rho\vert\vert\gamma)-\frac d2\ln{2\pi}$ for $V=\frac{\|\cdot\|^2}{2}$, adding \eqref{eq:transport lower bound} makes the integrals of $\theta^{\star,c_\tau}$ cancel, and
		\begin{equation*}
			\mathcal F_\mu^\tau(\rho)\geq-\frac d2\ln{2\pi}+\frac1N\sum_i\theta_i^\star+\mathrm{KL}(\rho\vert\vert\tilde\rho),
		\end{equation*}
		with equality for $\rho=\tilde\rho$.
		Hence $\tilde\rho$ is the unique minimiser of $\mathcal F_\mu^\tau$, and $\min\mathcal F_\mu^\tau=-\frac d2\ln{2\pi}+\frac1N\sum_i\theta_i^\star$.
		
		It remains to show that $G_X^\tau$ has a unique minimiser.
		If $\theta'$ is another minimiser, the previous paragraph, applied to $\theta'$, shows that $\tilde\rho_{X,\theta'}$ is also the unique minimiser of $\mathcal F_\mu^\tau$.
		Hence $e^{-\theta'^{c_\tau}}=e^{-\theta^{\star,c_\tau}}$ $\gamma$-almost everywhere, and everywhere since both functions are continuous.
		By \eqref{eq:first_order_SD}, the cell $\mathrm{Lag}_i(X,\theta^\star)$ has positive $\gamma$-mass and thus contains a point $y_i$.
		At this point, the definition of the $c_\tau$-transform gives
		\begin{equation*}
			c_\tau(x_i,y_i)-\theta_i^\star=\theta^{\star,c_\tau}(y_i)=\theta'^{c_\tau}(y_i)\leq c_\tau(x_i,y_i)-\theta'_i,
		\end{equation*}
		that is, $\theta'_i\leq\theta_i^\star$.
		Exchanging the roles of $\theta^\star$ and $\theta'$ gives the reverse inequality, hence $\theta'=\theta^\star$, which concludes the proof.
	\end{proof}
	
	On each Laguerre cell $\mathrm{Lag}_i(X,\theta_X^\star)$, the density of the semi-discrete JKO iterate is a multiple of the density $\pn_{X,i}$ of the Gaussian $\pN_{X,i}$ of \eqref{eq:sq completion} (Lemma \ref{lem:structure lemma} in Appendix \ref{app:gaussian}).
	We write $\sigma^2:=\frac{\tau}{1+\tau}$ for the common variance of these Gaussians, and $m_i:=\frac{x_i}{1+\tau}$ for the mean of $\pN_{X,i}$.
	Figure \ref{fig:structure} below illustrates this structure in dimension one.
	
	\begin{figure}[ht]
		\centering
		\begin{tikzpicture}
			\begin{axis}[width=\textwidth,height=6cm,axis lines=none,xmin=-3.6,xmax=3.4,ymin=-0.1,ymax=0.33,samples=200,clip=false]
				\addplot[draw=NavyBlue,thick,fill=NavyBlue!25,domain=-3.6:-1.07485] {0.28638/(sqrt(2*pi)*0.57735)*exp(-(x+1.73333)^2/(2/3))} \closedcycle;
				\addplot[draw=BrickRed,thick,fill=BrickRed!25,domain=-1.07485:0.05080] {0.39808/(sqrt(2*pi)*0.57735)*exp(-(x+0.26667)^2/(2/3))} \closedcycle;
				\addplot[draw=ForestGreen,thick,fill=ForestGreen!25,domain=0.05080:1.08138] {0.41092/(sqrt(2*pi)*0.57735)*exp(-(x-0.4)^2/(2/3))} \closedcycle;
				\addplot[draw=Plum,thick,fill=Plum!25,domain=1.08138:3.4] {0.30657/(sqrt(2*pi)*0.57735)*exp(-(x-1.6)^2/(2/3))} \closedcycle;
				\addplot[NavyBlue,dashed,domain=-3.6:3.4] {0.28638/(sqrt(2*pi)*0.57735)*exp(-(x+1.73333)^2/(2/3))};
				\addplot[BrickRed,dashed,domain=-3.6:3.4] {0.39808/(sqrt(2*pi)*0.57735)*exp(-(x+0.26667)^2/(2/3))};
				\addplot[ForestGreen,dashed,domain=-3.6:3.4] {0.41092/(sqrt(2*pi)*0.57735)*exp(-(x-0.4)^2/(2/3))};
				\addplot[Plum,dashed,domain=-3.6:3.4] {0.30657/(sqrt(2*pi)*0.57735)*exp(-(x-1.6)^2/(2/3))};
				\draw[densely dotted] (axis cs:-1.07485,0)--(axis cs:-1.07485,0.31) (axis cs:0.05080,0)--(axis cs:0.05080,0.31) (axis cs:1.08138,0)--(axis cs:1.08138,0.31);
				\node[font=\footnotesize] at (axis cs:-2.35,0.32) {$\mathrm{Lag}_1$};
				\node[font=\footnotesize] at (axis cs:-0.51,0.32) {$\mathrm{Lag}_2$};
				\node[font=\footnotesize] at (axis cs:0.566,0.32) {$\mathrm{Lag}_3$};
				\node[font=\footnotesize] at (axis cs:2.2,0.32) {$\mathrm{Lag}_4$};
				\node[font=\footnotesize] at (axis cs:-1.75,0.06) {$\frac14$};
				\node[font=\footnotesize] at (axis cs:-0.51,0.09) {$\frac14$};
				\node[font=\footnotesize] at (axis cs:0.566,0.09) {$\frac14$};
				\node[font=\footnotesize] at (axis cs:1.75,0.06) {$\frac14$};
				\draw[->] (axis cs:-3.6,0)--(axis cs:3.45,0) node[right] {$y$};
				\fill[NavyBlue!70!black] (axis cs:-2.6,0) circle (1.6pt);
				\fill[BrickRed!70!black] (axis cs:-0.4,0) circle (1.6pt);
				\fill[ForestGreen!70!black] (axis cs:0.6,0) circle (1.6pt);
				\fill[Plum!70!black] (axis cs:2.4,0) circle (1.6pt);
				\draw[NavyBlue!70!black,fill=white] (axis cs:-1.73333,0) circle (1.6pt);
				\draw[BrickRed!70!black,fill=white] (axis cs:-0.26667,0) circle (1.6pt);
				\draw[ForestGreen!70!black,fill=white] (axis cs:0.4,0) circle (1.6pt);
				\draw[Plum!70!black,fill=white] (axis cs:1.6,0) circle (1.6pt);
				\fill[NavyBlue!70!black] (axis cs:-1.87102,0) ++(0pt,2.6pt) -- ++(-2.3pt,-4pt) -- ++(4.6pt,0pt) -- cycle;
				\fill[BrickRed!70!black] (axis cs:-0.44428,0) ++(0pt,2.6pt) -- ++(-2.3pt,-4pt) -- ++(4.6pt,0pt) -- cycle;
				\fill[ForestGreen!70!black] (axis cs:0.52663,0) ++(0pt,2.6pt) -- ++(-2.3pt,-4pt) -- ++(4.6pt,0pt) -- cycle;
				\fill[Plum!70!black] (axis cs:1.78868,0) ++(0pt,2.6pt) -- ++(-2.3pt,-4pt) -- ++(4.6pt,0pt) -- cycle;
			\end{axis}
			\node[font=\footnotesize,anchor=north] at ([yshift=-0.00cm]current axis.south) {$\bullet$ points $x_i$\qquad $\circ$ centres $m_i=\frac{x_i}{1+\tau}$\qquad $\blacktriangle$ barycentres $b_i$};
		\end{tikzpicture}
		\caption{The JKO step from $\mu=\frac14\sum_i\delta_{x_i}$ in dimension one. Dashed: the four Gaussians $A_i(X,\theta)\pn_{X,i}$, centred at the points $m_i$. Solid: their maximum, which is the density of $\tilde\rho_{X,\theta}$ (Lemma \ref{lem:structure lemma}). The density on $\mathrm{Lag}_i(X,\theta)$ is a truncated Gaussian and the barycentre $b_i$ is a conditional mean of $\pN_{X,i}$.}
		\label{fig:structure}
	\end{figure}
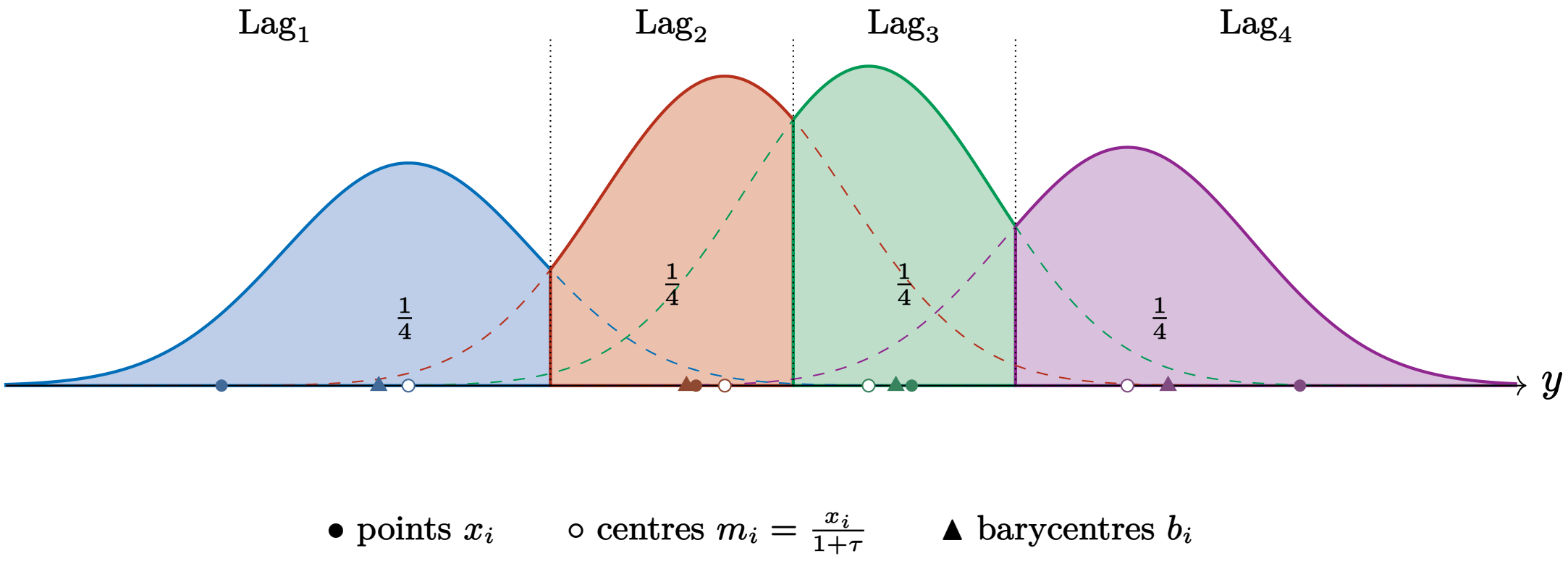
	
	Let $\epsilon_N:=\min_{i\neq j}\|x_i-x_j\|$ be the minimal separation of the cloud, and let $\omega_d$ be the volume of the unit ball of $\R^d$. We set
	\begin{equation}\label{eq:useful quantities bis}
		\mathcal B:=\left\{\theta\in\R^N:\ \forall i,\ \frac1N\leq A_i(X,\theta)\leq\min\left\{1;\frac{e^{\frac18}(8\pi)^{\frac d2}}{\omega_d}\frac{(1+\tau)^d\sigma^d}{N\min\{\epsilon_N;\sqrt\tau\}^d}\right\}\right\}.
	\end{equation}
	The factor $\sigma^d$ compensates the factor $\sigma^{-d}$ of the densities $\pn_{X,i}$ in the bounds of Sections \ref{sec:pSGD} to \ref{sec:one approx step}.
	Assume $N\geq2$. Since $\omega_d\leq2^d$ and $\min\{\epsilon_N;\sqrt\tau\}\leq\sqrt\tau=\sqrt{1+\tau}\,\sigma$, the upper bound in \eqref{eq:useful quantities bis} is larger than $\frac1N$.
	By \eqref{eq:sq completion}, $\ln{A_i(X,\theta)}=\theta_i-\frac{\|x_i\|^2}{2(1+\tau)}+\ln{\sigma^d}$, so that $\mathcal B$ is the product of the intervals
	\begin{equation*}
		\frac{\|x_i\|^2}{2(1+\tau)}+\ln{\frac{\sigma^{-d}}{N}}\leq\theta_i\leq\frac{\|x_i\|^2}{2(1+\tau)}+\ln{\min\left\{\sigma^{-d};\frac{e^{\frac18}(8\pi)^{\frac d2}(1+\tau)^d}{\omega_dN\min\{\epsilon_N;\sqrt\tau\}^d}\right\}},
	\end{equation*}
	for $1\leq i\leq N$, in whose upper end the factor $\sigma^d$ has cancelled.
	These intervals all have the same length, which lies in $(0,\ln{N}]$, so that $\mathcal B$ is a closed $\ell^\infty$ ball of radius at most $\frac12\ln{N}$.
	In particular, $\mathcal B$ is compact and convex, and the projection onto it is well defined.
	\begin{lem}\label{lem:a priori localisation of theta}
		The minimiser $\theta_X^\star$ of $G_X^\tau$ lies in the set $\mathcal B$ of \eqref{eq:useful quantities bis}.
	\end{lem}
	\begin{proof}
		For readability, write $\theta^\star=\theta_X^\star$ and $A_i=A_i(X,\theta^\star)$.
		
		From \eqref{eq:sq completion}, $A_i\pn_{X,i}$ is a Gaussian density of mass $A_i$, centred at $m_i$ and of covariance matrix $\sigma^2 I_d$ (the same for every index $i$).
		By Lemma \ref{lem:structure lemma}, the unnormalised optimal measure $Z_{X,\theta^\star}\tilde\rho_{X,\theta^\star}$ has density the upper envelope of these Gaussian densities, and therefore $A_i\leq Z_{X,\theta^\star}$.
		Since $\theta^\star$ is optimal, by Proposition \ref{prop:unique_min_SD} $Z_{X,\theta^\star}=1$.
		By optimality of $\theta^\star$ \eqref{eq:first_order_SD}, the Gaussian $A_i\pn_{X,i}$ restricted to the $i$-th Laguerre cell $\mathrm{Lag}_i(X,\theta^\star)$ has mass $\frac1N$, hence $\frac1N\leq A_i$.
		This shows that for all $i$,
		\begin{equation*}
			\frac1N\leq A_i\leq 1.
		\end{equation*}
		
		We now bound $A_i$ by the second argument of the minimum in \eqref{eq:useful quantities bis}.
		Let $j$ be such that $A_j=\max_i A_i$.
		Since all the Gaussian densities have the same covariance matrix and $A_j\geq A_i$, if $\|y-m_j\|\leq\|y-m_i\|$ for some index $i$, then $A_j\pn_{X,j}(y)\geq A_i\pn_{X,i}(y)$.
		So, on the whole Voronoi cell of $m_j$, the density $A_j\pn_{X,j}$ is above every other density $A_i\pn_{X,i}$.
		By \eqref{eq:sq completion}, $\mathrm{Lag}_j(X,\theta^\star)$ is exactly the set where $A_j\pn_{X,j}$ is the largest of these densities, so that it contains this Voronoi cell.
		Since the centres are at least $\frac{\epsilon_N}{1+\tau}$ apart, this Voronoi cell contains the ball $B(m_j,\frac{\epsilon_N}{2(1+\tau)})$, hence the ball $B(m_j,\frac{\min\{\epsilon_N;\sqrt\tau\}}{2(1+\tau)})$.
		Therefore,
		\begin{equation*}
			\frac1N = \int_{\mathrm{Lag}_j(X,\theta^\star)}A_j\pn_{X,j}(y)\dy \geq \int_{B(m_j,\frac{\min\{\epsilon_N;\sqrt\tau\}}{2(1+\tau)})}A_j\pn_{X,j}(y)\dy=A_j\gamma\Big(B\Big(0,\frac{\min\{\epsilon_N;\sqrt\tau\}}{2(1+\tau)\sigma}\Big)\Big),
		\end{equation*}
		by the change of variables $y=m_j+\sigma z$.
		The radius of this last ball is at most $\frac{\sqrt\tau}{2(1+\tau)\sigma}=\frac{1}{2\sqrt{1+\tau}}\leq\frac12$, so that the density of $\gamma$ is at least $(2\pi)^{-\frac d2}e^{-\frac18}$ on it, and
		\begin{equation*}
			\gamma\Big(B\Big(0,\frac{\min\{\epsilon_N;\sqrt\tau\}}{2(1+\tau)\sigma}\Big)\Big)\geq\frac{\omega_d}{e^{\frac18}(2\pi)^{\frac d2}}\Big(\frac{\min\{\epsilon_N;\sqrt\tau\}}{2(1+\tau)\sigma}\Big)^d.
		\end{equation*}
		Hence $A_i\leq A_j\leq \frac{e^{\frac18}(8\pi)^{\frac d2}}{\omega_d}\frac{(1+\tau)^d\sigma^d}{N\min\{\epsilon_N;\sqrt\tau\}^d}$ for every $i$.
		
		Together with $\frac1N\leq A_i\leq1$, this gives $\theta^\star\in\mathcal B$.
	\end{proof}
	
	\subsection{Additional properties of $G_X^\tau$}\label{subsec:additional G}
	
	This subsection gathers general results about the semi-discrete dual functional $G_X^\tau$, which are needed later on. We start by showing that it is $L$-smooth and strongly convex near its minimiser.
	
	\begin{lem}\label{lem: G smoothness}
		For $c\in\R$, let $\mathcal S_c:=\{\theta\in\R^N\,:\,\forall i,\ A_i(X,\theta)\leq e^c\}$, so that $\mathcal B\subset\mathcal S_c$ when $e^c$ is the upper bound on the $A_i$ in \eqref{eq:useful quantities bis}. 
		For any point cloud $X\in(\R^d)^N\setminus\mathbb D_N$, with minimal separation $\epsilon_N$, the semi-dual JKO functional $G_X^\tau$ is $L_c$-smooth on $\mathcal S_c$, with
		\begin{equation}\label{eq: Smoothness bound}
			L_c := e^c \left(1+\frac{2 d^\frac14 \sqrt{\tau(1+\tau)}}{\epsilon_N}\right).
		\end{equation}
		Furthermore, at every $\theta$ at which $G_X^\tau$ is twice differentiable (hence almost everywhere), the Hessian $\nabla^2 G_X^\tau(\theta)$ is diagonally dominant and we have
		\begin{equation}\label{eq:stg convexity}
			\lambda_{\min}(\nabla^2 G_X^\tau(\theta))\geq \min_i \mu_i(X,\theta).
		\end{equation}
	\end{lem}
	\begin{proof}
		For $j\neq i$, let $F_{ij}(X,\theta):=\mathrm{Lag}_i(X,\theta) \cap \mathrm{Lag}_j(X,\theta)$.
		Here and below, integrals over hyperplanes are taken with their $(d-1)$-dimensional Lebesgue measure in orthonormal coordinates.
		
		\emph{Step 1: $\nabla G_X^\tau$ is locally Lipschitz.}
		The co-area formula \cite[Chapter 3]{evans-gariepy92}, applied to the affine function $y\mapsto c_\tau(x_j,y)-c_\tau(x_i,y)$, whose gradient has norm $\frac{\|x_i-x_j\|}{\tau}$, yields for $j\neq i$
		\begin{equation*}
			\mu_i(X,\theta+he_j)-\mu_i(X,\theta)=-\frac{\tau}{\|x_j-x_i\|}\int_0^h\left(\int_{F_{ij}(X,\theta+te_j)}e^{\theta_i-c_\tau(x_i,y)}\gamma(y)\dy\right)\d t.
		\end{equation*}
		The inner integral is bounded uniformly for $\theta$ in bounded sets, so that $\mu_i(X,\cdot)$ is locally Lipschitz in each $\theta_j$, $j\neq i$.
		For $j=i$, adding $h$ to every coordinate of $\theta$ leaves the cells unchanged and multiplies $\mu_i$ by $e^h$, so that
		\begin{equation*}
			\mu_i(X,\theta+he_i)=e^h \mu_i\Big(X,\theta-h\sum_{j\neq i}e_j\Big),
		\end{equation*}
		which reduces this case to the previous one.
		Hence $\nabla G_X^\tau=(\mu_i(X,\cdot)-\frac1N)_i$ is locally Lipschitz.
		By Rademacher's theorem, it is differentiable almost everywhere, and it is absolutely continuous on every segment, so that its weak derivatives are represented by the Hessian $H_X:=\nabla^2G_X^\tau$, defined almost everywhere.
		It therefore suffices to bound $H_X$ uniformly at the points where it exists to obtain the $L_c$-smoothness on the convex set $\mathcal S_c$.
		(It is convex because $A_i(X,\theta)$ is an increasing function of $\theta_i$ alone.)
		
		\emph{Step 2: the Hessian.}
		We now compute the Hessian and bound it uniformly where it is defined. For $j \neq i$, an increase in $\theta_j$ expands the adjacent cell $\mathrm{Lag}_j(X,\theta)$ at the expense of $\mathrm{Lag}_i(X,\theta)$. The boundary between the two cells is the affine hyperplane where $\theta_i - c_\tau(x_i, y) = \theta_j - c_\tau(x_j, y)$. The normal velocity of this boundary as $\theta_j$ changes is determined by the gradient of the difference in costs. Since $c_\tau(x, y) = \frac{\|x-y\|^2}{2\tau}$, the spatial gradient is $\nabla_y(c_\tau(x_j, y) - c_\tau(x_i, y)) = \frac{x_i - x_j}{\tau}$. 
		Consequently, the rate of mass transfer across the interface $F_{ij}(X,\theta)$ is, still denoting $\dy$ for the $(d-1)$-dimensional Lebesgue measure,
		\begin{equation*}
			H_{X,ij}(\theta) = \frac{\partial \mu_i(X,\cdot)}{\partial \theta_j}(\theta) = - \frac{\tau}{\|x_i - x_j\|} \int_{F_{ij}(X,\theta)} A_i(X,\theta)\pn_{X,i}(y) \dy, \quad \forall j \neq i.
		\end{equation*}
		For the diagonal terms $i = j$, an increase in $\theta_i$ both increases the density inside $\mathrm{Lag}_i(X,\theta)$ and expands $\mathrm{Lag}_i(X,\theta)$ outward into all adjacent cells. Thus:
		\begin{equation*}
			H_{X,ii}(\theta) = \frac{\partial \mu_i(X,\cdot)}{\partial \theta_i}(\theta) = \mu_i(X,\theta) + \sum_{j \neq i} \frac{\tau}{\|x_i - x_j\|} \int_{F_{ij}(X,\theta)} A_i(X,\theta)\pn_{X,i}(y) \dy.
		\end{equation*}
		\emph{Step 3: the bound.} To bound the spectral norm of the Hessian, we use Gershgorin's circle theorem. Since $H_{X,ij} \leq 0$ for $i \neq j$, the absolute row sum for row $i$ is:
		\begin{align*}
			\sum_{j=1}^N |H_{X,ij}| &= H_{X,ii} - \sum_{j \neq i} H_{X,ij} = \mu_i(X,\theta) + 2 \sum_{j \neq i} \frac{\tau}{\|x_i - x_j\|} \int_{F_{ij}(X,\theta)} A_i(X,\theta)\pn_{X,i}(y) \dy \\
			&= A_i(X,\theta)\left( \int_{\mathrm{Lag}_i(X,\theta)} \pn_{X,i}(y)\dy+2\sum_{j\neq i}\frac{\tau}{\|x_i-x_j\|}\int_{F_{ij}(X,\theta)}\pn_{X,i}(y) \dy \right)
		\end{align*}
		
		We now bound these terms uniformly. 
		We use that the Gaussian perimeter of every convex set $C\subset\R^d$ satisfies $\int_{\partial C}\gamma(y)\dy\leq\sqrt{\frac2\pi}+0.59(d^\frac14 -1)\leq d^\frac14$ \cite[Theorem 1.2]{raic19}.
		Since $\|x_i-x_j\|\geq\epsilon_N$, we have
		\begin{equation*}
			\sum_{j\neq i} \frac{\tau}{\|x_i-x_j\|}\int_{F_{ij}(X,\theta)}\pn_{X,i}(y)\dy\leq\frac{\tau}{\epsilon_N}\int_{\partial\mathrm{Lag}_i(X,\theta)}\pn_{X,i}(y)\dy\leq\frac{\tau d^\frac14}{\sigma\epsilon_N}=\frac{d^\frac14\sqrt{\tau(1+\tau)}}{\epsilon_N}.
		\end{equation*}
		For almost every $\theta$, two distinct facets $F_{ij}(X,\theta)$ and $F_{ik}(X,\theta)$ meet on an $\mathcal H^{d-1}$-negligible set, so that the first inequality holds for almost every $\theta$.
		The second inequality follows from the change of variables $y=\frac{x_i}{1+\tau}+\sigma z$, which maps the boundary of the convex set $\sigma^{-1}\big(\mathrm{Lag}_i(X,\theta)-\frac{x_i}{1+\tau}\big)$ onto $\partial\mathrm{Lag}_i(X,\theta)$. 
		Since $\int_{\mathrm{Lag}_i(X,\theta)}\pn_{X,i}(y)\dy\leq1$ and $A_i(X,\theta)\leq e^c$ on $\mathcal S_c$, we obtain
		\begin{equation*}
			\sum_{j=1}^N \vert H_{X,ij}\vert\leq e^c\left(1+\frac{2d^\frac14\sqrt{\tau(1+\tau)}}{\epsilon_N}\right)=L_c,
		\end{equation*}
		which shows that $G_X^\tau$ is $L_c$-smooth on $\mathcal S_c$.
		
		\emph{Step 4: the lower bound on the spectrum.} Let $\theta\in\R^N$ be fixed and such that $\nabla G_X^\tau$ is differentiable at $\theta$. To establish the strong convexity of $G_X^\tau$, we use Gershgorin's circle theorem once again. For any eigenvalue $\lambda$ of the Hessian $\nabla^2 G_X^\tau(\theta)$, there exists an index $1\leq i\leq N$ for which
		\begin{equation*}
			\vert \lambda-H_{X,ii}\vert\leq\sum_{j\neq i}\vert H_{X,ij}\vert.
		\end{equation*}
		Because the Hessian is a symmetric matrix, its eigenvalues are real and hence the above inequality implies
		\begin{equation*}
			\lambda\geq H_{X,ii}-\sum_{j\neq i}\vert H_{X,ij}\vert.
		\end{equation*}
		Recalling that $H_{X,ii}=\mu_i(X,\theta)+\sum_{j\neq i}\vert H_{X,ij}\vert$, it follows that $\lambda \geq \mu_i(X,\theta)$. Taking the minimum of the above inequality over all indices $i$ yields the desired result. Therefore, the functional $G_X^\tau$ is strongly convex whenever the cell masses are all bounded away from zero.
	\end{proof}
	
	\begin{lem}\label{lem:descent, stg cvxity, and quad growth}
		Let $X\in(\R^d)^N\setminus\mathbb D_N$, with minimal separation $\epsilon_N$. 
		Let
		\begin{equation*}
			L_+:=\max\left\{1;e^{\frac1N}\min\left\{1;\frac{e^{\frac18}(8\pi)^{\frac d2}}{\omega_d}\frac{(1+\tau)^d\sigma^d}{N\min\{\epsilon_N;\sqrt\tau\}^d}\right\}\left(1+\frac{2d^\frac14\sqrt{\tau(1+\tau)}}{\epsilon_N}\right)\right\},
		\end{equation*}
		which bounds the smoothness constant of $G_X^\tau$, given by Lemma \ref{lem: G smoothness}, over the set $\mathcal S_c$ for which $e^c$ is $e^{\frac1N}$ times the upper bound on the $A_i$ in \eqref{eq:useful quantities bis}.
		Let $\theta_X^\star$ be the unique minimiser of $G_X^\tau$. Then:
		\begin{enumerate}
			\item For all $\theta\in\mathcal B$, $\|\nabla G_X^\tau(\theta)\|_2^2\leq 2L_+(G_X^\tau(\theta)-G_X^\tau(\theta_X^\star))$.
			\item For all $\theta\in\mathcal B$, we have $G_X^\tau(\theta)-G_X^\tau(\theta_X^\star)\geq c_\mathrm{qg}\|\theta-\theta_X^\star\|_2^2$, where $c_\mathrm{qg}:=\frac{\ln{N}-1+\frac1N}{N\ln{N}^2}$. 
		\end{enumerate}
	\end{lem}
	\begin{proof}
		We start by showing the first item. Let $\theta^+:=\theta-\frac{1}{L_+}\nabla G_X^\tau(\theta)$. By \eqref{eq:grad G}, we have, for every index $i$,
		\begin{equation*}
			\theta_i^+=\theta_i-\frac{1}{L_+}\left(\mu_i(X,\theta)-\frac1N\right)\leq \theta_i+\frac1N
		\end{equation*}
		since $\mu_i(X,\theta)>0$ and $L_+\geq 1$. 
		Since $\theta\in\mathcal B$ and $A_i(X,\theta)$ depends on $\theta$ only through the factor $e^{\theta_i}$, this gives $A_i(X,\theta^+)\leq e^{\frac1N}A_i(X,\theta)$, that is, $\theta^+$ lies in the set $\mathcal S_c$ of the statement.
		Since this set is convex, the whole segment $[\theta,\theta^+]$ lies in it, and the Hessian bound of Lemma \ref{lem: G smoothness} holds there with constant $L_+$. The descent lemma along the segment $[\theta;\theta^+]$ gives
		\begin{equation*}
			G_X^\tau(\theta_X^\star)\leq G_X^\tau(\theta^+)\leq G_X^\tau(\theta)-\frac{1}{2L_+}\|\nabla G_X^\tau(\theta)\|_2^2.
		\end{equation*}
		Rearranging gives the desired result.
		
		We now show the second item. To lighten the notation, we abbreviate $G:=G_X^\tau$ and $\theta^\star:=\theta_X^\star$. With $F_\theta$ as in Subsection \ref{subsec:SD}, we have $G(\theta)=\int_{\R^d}F_\theta\d\gamma-\frac1N\sum_i\theta_i$ for $\theta\in\R^N$.
		Let $\theta\in\R^N$ be fixed, and $\delta_i:=\theta_i-\theta_i^\star$. Then
		\begin{equation*}
			G(\theta)-G(\theta^\star)=\sum_i \int_{\mathrm{Lag}_i(X,\theta^\star)} (F_\theta-F_{\theta^\star})\d\gamma-\frac1N\sum_i \delta_i.
		\end{equation*}
		For any index $i$ and any $y\in \mathrm{Lag}_i(X,\theta^\star)$, we have
		\begin{equation*}
			F_{\theta^\star}(y)=e^{\theta_i^\star-c_\tau(x_i,y)},\qquad F_\theta(y)\geq e^{\theta_i-c_\tau(x_i,y)}=e^{\delta_i}F_{\theta^\star}(y).
		\end{equation*}
		Therefore,
		\begin{align*}
			\sum_i \int_{\mathrm{Lag}_i(X,\theta^\star)}(F_\theta-F_{\theta^\star})\d\gamma &\geq \sum_i (e^{\delta_i}-1)\int_{\mathrm{Lag}_i(X,\theta^\star)} e^{\theta_i^\star-c_\tau(x_i,y)}\gamma(\dy) \\
			&= \sum_i (e^{\delta_i}-1)\mu_i(X,\theta^\star) = \frac1N \sum_i (e^{\delta_i}-1),
		\end{align*}
		where the last equality comes from \eqref{eq:first_order_SD}, showing that
		\begin{equation*}
			\forall\theta\in\R^N,\qquad G(\theta)-G(\theta^\star)\geq\frac1N\sum_i (e^{\delta_i}-1-\delta_i).
		\end{equation*}
		We now assume that $\theta\in\mathcal B$. 
		Since $\theta^\star\in\mathcal B$ by Lemma \ref{lem:a priori localisation of theta}, we have $\vert\delta_i\vert\leq\ln{N}$ for all $i$, since the intervals defining $\mathcal B$ have length at most $\ln{N}$.
		For all $t\geq-\ln{N}$, we have
		\begin{equation*}
			e^t-1-t=t^2\int_0^1 (1-s)e^{st}\d s\geq t^2\int_0^1 (1-s)N^{-s}\d s=\frac{\ln{N}-1+\frac1N}{\ln{N}^2}t^2.
		\end{equation*}
		Applying this inequality to each $\delta_i$, we conclude that
		\begin{equation*}
			\forall \theta\in\mathcal B,\qquad G(\theta)-G(\theta^\star)\geq\frac{\ln{N}-1+\frac1N}{N\ln{N}^2}\|\theta-\theta^\star\|_2^2,
		\end{equation*}
		ending the proof.
	\end{proof}
	
	Let $p(X,\theta):=(p_1(X,\theta),\dots,p_N(X,\theta))$ be the vector of normalised masses of each Laguerre cell.
	
	\begin{lem}\label{lem:l_infty bound}
		Let $X\in(\R^d)^N$ and $\theta\in\R^N$ be arbitrary. If $Z_{X,\theta}\geq\frac{1}{2}$, then
		\begin{equation*}
			\|p(X,\theta)-N^{-1}\one\|_\infty \leq \frac{1}{Z_{X,\theta}}\left(\|\nabla G_X^\tau(\theta)\|_\infty+\frac{\vert 1-Z_{X,\theta}\vert}{N}\right)\leq 4\|\nabla G_X^\tau(\theta)\|_2.
		\end{equation*}
	\end{lem}
	\begin{proof}
		For all $\theta$, we have by Cauchy--Schwarz and \eqref{eq:grad G}
		\begin{equation}\label{eq:1-Z}
			\vert 1-Z_{X,\theta}\vert =\vert \langle\one,\ \nabla G_X^\tau(\theta)\rangle\vert\leq\sqrt{N}\|\nabla G_X^\tau(\theta)\|_2.
		\end{equation}
		Then
		\begin{equation*}
			p_i(X,\theta)-\frac{1}{N}=\frac{\mu_i(X,\theta)-\frac{1}{N}}{Z_{X,\theta}}+\frac{1-Z_{X,\theta}}{NZ_{X,\theta}}.
		\end{equation*}
		Taking the $\ell^\infty$ norm, and using $\mu_i(X,\theta)-\frac1N=\partial_{\theta_i}G_X^\tau(\theta)$, $\|\cdot\|_\infty\leq\|\cdot\|_2$, \eqref{eq:1-Z} and $Z_{X,\theta}\geq\frac12$, we obtain
		\begin{align*}
			\|p(X,\theta)-N^{-1}\one\|_\infty&\leq\frac{1}{Z_{X,\theta}}\left(\|\nabla G_X^\tau(\theta)\|_\infty+\frac{\vert 1-Z_{X,\theta}\vert}{N}\right)\\
			&\leq2\left(1+\frac{1}{\sqrt N}\right)\|\nabla G_X^\tau(\theta)\|_2\leq4\|\nabla G_X^\tau(\theta)\|_2.
		\end{align*} 
	\end{proof}
	
	\section{Projected SGD for $G_X^\tau$}\label{sec:pSGD}
	
	Assume that $X\in(\R^d)^N\setminus\mathbb D_N$ and $N\geq 2$. In this section, we approximate the minimiser of $G_X^\tau$ by a projected stochastic gradient descent. The functional $G_X^\tau$ can be written as
	\begin{equation*}
		G_X^\tau(\theta) = \mathbb{E}_{\gamma}\Bigg[ \underbrace{\exp{-\min_{1\leq i\leq N} \left\{ c_\tau(x_i,y)-\theta_i\right\}} - \frac{1}{N}\sum_{i=1}^N \theta_i}_{=:\mathcal G_X^\tau(y;\theta)} \Bigg].
	\end{equation*}
	Let $s\geq1$, let $q_s:=\mathcal N(0,s^2 I_d)$, whose density is also denoted $q_s$, and let
	\begin{equation*}
		w_s(y):=\frac{\gamma(y)}{q_s(y)}=s^d e^{-\frac{(1-s^{-2})\|y\|^2}{2}}
	\end{equation*}
	be the corresponding importance weight. For $s=1$, we have $q_1=\gamma$ and $w_1=1$.
	For $y\in\R^d$ and $\theta\in\R^N$, let $i$ be the index reaching the minimum in the definition of $\mathcal G_X^\tau(y;\theta)$, let $e_i$ be the $i$-th canonical basis vector of $\R^N$, and let
	\begin{equation*}
		g_s(y;\theta):=w_s(y)e^{\theta_i-c_\tau(x_i,y)}e_i-\frac1N\one.
	\end{equation*}
	By Lemma \ref{lem:stoch_grads_SD} below, $g_s$ is an unbiased estimate of $\nabla G_X^\tau(\theta)$, with bounded second-order moment on $\mathcal B$.
	Starting from $\theta^{(1)}\in\mathcal B$ (see \eqref{eq:useful quantities bis}), with step sizes $(\alpha_k)$, the projected stochastic gradient descent (pSGD) reads
	\begin{equation}\label{eq:pSGD_SD}
		\left\{
		\begin{array}{l}
			\text{pick } y_k\sim q_s \text{ independent of } \theta^{(k)} \text{ and of } y_1,\dots,y_{k-1}, \\
			\theta^{(k+1)} := \mathrm{proj}_{\mathcal B}\left( \theta^{(k)} -  \alpha_k g_s(y_k;\theta^{(k)}) \right),
		\end{array}
		\right.
	\end{equation}
	where $\mathrm{proj}_{\mathcal B}$ is the Euclidean projection onto $\mathcal B$.
	
	For comparison, the semi-discrete restriction $\widetilde G_X^\tau(\theta):=\widetilde J^\tau(\psi_\theta)=\ln{Z_{X,\theta}}-\frac1N\sum_{i=1}^N\theta_i$ of the functional of Theorem \ref{thm:dual_JKO} has gradient $p(X,\theta)-\frac1N\one$, of $\ell^1$-norm at most $2$ for every $\theta$, so that gradient descent on $\widetilde G_X^\tau$ would need no projection. 
	However, a weighted sample gives an unbiased estimate of $Z_{X,\theta}$ and not of $\ln{Z_{X,\theta}}$. 
	Removing the logarithm (Theorem \ref{thm:removing_the_log}) makes unbiased stochastic gradients available, at the price of their exponential scale, which the projection onto $\mathcal B$ (Lemma \ref{lem:a priori localisation of theta}) controls.
	
	\begin{lem}\label{lem:stoch_grads_SD}
		Let $s\geq1$. The stochastic gradients $g_s(\cdot;\theta)$ enjoy the two following properties on $\mathcal B$:
		\begin{enumerate}
			\item $\mathbb E_{q_s} [g_s(y;\theta)]= \nabla_\theta G_X^\tau(\theta)$;
			\item Let $r_X:=\max_i\|x_i\|$ and
			\begin{equation*}
				P_s :=\left(\frac{s^4}{\sigma^2(2s^2-\sigma^2)}\right)^{\frac d2},\qquad K_s:=\left(1+\frac{4sr_X}{(1+\tau)\sigma\sqrt{2\pi(2s^2-\sigma^2)}}\right)^d.
			\end{equation*}
			Then we have $\mathbb E_{q_s} \|g_s(y;\theta)\|^2\leq B_s^2$, where
			\begin{align*}
				B_s^2:=\frac1N&+\min\left\{1;\frac{e^{\frac14}(8\pi)^d(1+\tau)^{2d}}{\omega_d^2}\frac{\sigma^{2d}}{N^2\min\{\epsilon_N;\sqrt\tau\}^{2d}}\right\}\\
				&\times P_s\min\left\{\sum_{i=1}^N e^{\frac{\|x_i\|^2}{(1+\tau)^2(2s^2-\sigma^2)}}; K_s e^{\frac{r_X^2}{(1+\tau)^2(2s^2-\sigma^2)}}\right\}.
			\end{align*}
			Moreover, the last minimum is at most $e^{\frac{r_X^2}{2s^2(1+\tau)}}\min\{N;K_s\}$.
		\end{enumerate}
	\end{lem}
	\begin{proof}
		\begin{enumerate}
			\item Since $w_s q_s=\gamma$, we have $\mathbb E_{q_s}[g_s(y;\theta)]=\mathbb E_\gamma [\nabla_\theta\mathcal G_X^\tau(y;\theta)]$.
			For $\gamma$-almost every $y$, the map $\mathcal G_X^\tau(y;\cdot)$ is differentiable, and on $\mathcal B$ its gradient has norm at most $\sigma^{-d}e^{\frac{\max_i\|x_i\|^2}{2(1+\tau)}}+1$.
			The equality with $\nabla_\theta G_X^\tau(\theta)$ is therefore a consequence of the dominated convergence theorem.
			\item Writing $i$ for the index reaching the minimum in the expression of $\mathcal G_X^\tau(y;\theta)$, we have
			\begin{equation*}
				\|g_s(y;\theta)\|^2=w_s(y)^2e^{2(\theta_i-c_\tau(x_i,y))}-\frac2N w_s(y)e^{\theta_i-c_\tau(x_i,y)}+\frac1N.
			\end{equation*}
			Integrating against $q_s$, with $F_\theta$ and $Z_{X,\theta}=\int F_\theta\d\gamma$ as in Section \ref{subsec:SD}, gives
			\begin{equation*}
				\mathbb E_{q_s}\|g_s(y;\theta)\|^2=\int\frac{F_\theta^2\gamma^2}{q_s}\dy-\frac{2Z_{X,\theta}}{N}+\frac1N\leq\int\frac{F_\theta^2\gamma^2}{q_s}\dy+\frac1N,
			\end{equation*}
			since $Z_{X,\theta}\geq0$.
			By \eqref{eq:sq completion}, $F_\theta\gamma=\max_i A_i(X,\theta)\pn_{X,i}$.
			Over $\mathcal B$, each $A_i(X,\theta)$ is at most the upper bound in \eqref{eq:useful quantities bis}.
			Therefore, $F_\theta^2\gamma^2$ is at most the square of this bound, which is the first minimum in the definition of $B_s^2$, times $\max_i\pn_{X,i}^2$.
			Completing the square in $-\frac{\|y-m_i\|^2}{\sigma^2}+\frac{\|y\|^2}{2s^2}$ gives
			\begin{equation*}
				\frac{\pn_{X,i}(y)^2}{q_s(y)}=P_se^{\frac{\|m_i\|^2}{2s^2-\sigma^2}}q_{s,i}(y),
			\end{equation*}
			where $q_{s,i}$ is the density of $\mathcal N(\frac{2s^2}{2s^2-\sigma^2}m_i,v_sI_d)$ and $v_s:=\frac{s^2\sigma^2}{2s^2-\sigma^2}$.
			Since $\|m_i\|=\frac{\|x_i\|}{1+\tau}$, bounding the maximum by the sum and using that each $q_{s,i}$ is a probability density gives the first argument of the last minimum defining $B_s^2$.
			For the second one, we bound each exponential factor by $e^{\frac{r_X^2}{(1+\tau)^2(2s^2-\sigma^2)}}$, since $\|m_i\|\leq\frac{r_X}{1+\tau}$.
			The means $\frac{2s^2}{2s^2-\sigma^2}m_i$ of the densities $q_{s,i}$ lie in $[-\ell_s,\ell_s]^d$ with $\ell_s=\frac{2s^2r_X}{(1+\tau)(2s^2-\sigma^2)}$.
			In dimension one,
			\begin{equation*}
				\int_\R \sup_{\vert m\vert\leq\ell_s}\frac{e^{-\frac{(t-m)^2}{2v_s}}}{\sqrt{2\pi v_s}}\d t=1+\frac{2\ell_s}{\sqrt{2\pi v_s}}.
			\end{equation*}
			Since all these means lie in $[-\ell_s,\ell_s]^d$, the function $\max_iq_{s,i}$ is bounded by the product over the coordinates of the one-dimensional suprema above.
			Integrating coordinatewise yields $\int\max_i q_{s,i}\leq\big(1+\frac{2\ell_s}{\sqrt{2\pi v_s}}\big)^d=K_s$.
			Finally, since $(1+\tau)\sigma^2=\tau$ and $s\geq1$, we have $(1+\tau)(2s^2-\sigma^2)=2s^2+(2s^2-1)\tau\geq2s^2$.
			Hence every exponent in the definition of $B_s^2$ is at most $\frac{r_X^2}{2s^2(1+\tau)}$, which gives the bound on the last minimum.
		\end{enumerate}
	\end{proof}
	
	\begin{cor}\label{cor:B scale}
		Let $\tau\leq1$ and $\epsilon_N\leq\sqrt\tau$, and define $\lambda:=\frac{r_X^2}{2\ln{N}}$.
		If $s^2=\max\{1;\frac{r_X^2}{2}\}$, then
		\begin{equation*}
			B_s^2\leq\frac1N+\frac{c}{N^2\epsilon_N^{2d}}\min\left\{N\big(\tau(1+\lambda\ln{N})\big)^{\frac d2};(1+\lambda\ln{N})^d\right\}.
		\end{equation*}
		If instead $s\geq1$ is fixed, then
		\begin{equation*}
			B_s^2\leq\frac1N+\frac{c}{N^2\epsilon_N^{2d}}N^{\frac{\lambda}{(1+\tau)s^2}}\min\left\{\tau^{\frac d2}N;(1+\lambda\ln{N})^{\frac d2}\right\}.
		\end{equation*}
		In both estimates, $c$ is independent of $\tau$, $\lambda$ and $N$. It depends on $d$, and on $s$ in the second estimate.
	\end{cor}
	\begin{proof}
		Since $\tau\leq1$ and $\epsilon_N\leq\sqrt\tau$, we have $\min\{\epsilon_N;\sqrt\tau\}=\epsilon_N$ and $2(1+\tau)\leq4$, so that the first minimum in the definition of $B_s^2$ in Lemma \ref{lem:stoch_grads_SD} is at most $\frac{e^{\frac14}(2\pi)^d16^d}{\omega_d^2}\frac{\sigma^{2d}}{N^2\epsilon_N^{2d}}$.
		Since $s\geq1>\sigma$, we have $2s^2-\sigma^2\geq s^2$, hence $P_s\leq(\frac s\sigma)^d$ and $K_s\leq(1+\frac{2r_X}{\sigma})^d$.
		Moreover, $e^{\frac{r_X^2}{2s^2(1+\tau)}}=N^{\frac{\lambda}{(1+\tau)s^2}}$.
		Inserting these bounds in Lemma \ref{lem:stoch_grads_SD}, together with its bound on the last minimum, gives, for a constant $c$ depending only on $d$,
		\begin{equation*}
			B_s^2\leq\frac1N+\frac{cs^d}{N^2\epsilon_N^{2d}}N^{\frac{\lambda}{(1+\tau)s^2}}\min\left\{N\sigma^d;(\sigma+2r_X)^d\right\}.
		\end{equation*}
		The second estimate follows, since $\sigma^2\leq\tau$ and $\sigma+2r_X\leq1+2\sqrt{2\lambda\ln{N}}\leq4(1+\lambda\ln{N})^{\frac12}$.
		For the first one, we have $\lambda\ln{N}\leq s^2\leq1+\lambda\ln{N}$, so that $N^{\frac{\lambda}{(1+\tau)s^2}}\leq e$ and $s^d\leq(1+\lambda\ln{N})^{\frac d2}$.
	\end{proof}
	
	\begin{rem}\label{rem:B tau free}
		Under Assumption \ref{ass:isotropic packing} below, the factor $\frac{c}{N^2\epsilon_N^{2d}}$ of Corollary \ref{cor:B scale} is bounded independently of $N$ and $\tau$.
		The worst-case radius $R_\star$ of Proposition \ref{prop:compactness} below corresponds to $\lambda\leq\frac{2(1+\tau)}{\tau}$.
		At this radius, choosing $s^2=\max\{1;\frac{r_X^2}{2}\}$ gives $B_s^2$ of order $N\ln{N}^{\frac d2}$.
		
		The case $\lambda=1$ is more representative of the radii observed in our simulations.
		We expect this scale to be typical unless the initial point cloud is unusually spread out.
		In this case, choosing $s^2=\max\{1;\frac{r_X^2}{2}\}$ gives $B_s^2$ of order $\ln{N}^d$, uniformly in $\tau$ in the regime of the corollary.
		For fixed $s$, the corresponding bound is of order $\ln{N}^{\frac d2}N^{\frac{1}{s^2}}$, which is of order $N\ln{N}^{\frac d2}$ when $s=1$.
		Subsection \ref{subsec:gamma scale} below considers clouds produced by the scheme at this scale.
		
		These bounds provide convergence guarantees and need not be sharp.
		In our simulations, $s=1$ generally performed better than $s^2=\frac{r_X^2}{2}$, although the latter choice gives smaller theoretical bounds.
		This empirical observation motivated our use of $s=1$ in some experiments (Subsection \ref{subsec:fast variant}).
		We did not investigate the optimal choice of $s$ further.
	\end{rem}
	
	In the rest of the paper, $B$ denotes $B_s$ for the variance $s^2$ of Algorithm \ref{alg:T}, which Corollary \ref{cor:B importance sampling} bounds.
	
	We now show the main result of this section, that the projected SGD algorithm defined above \eqref{eq:pSGD_SD} converges.
	\begin{prop}\label{prop:pSGD_conv_SD}
		Let $(\theta^{(k)})_{k=1}^K$ be the iterates obtained by running algorithm \eqref{eq:pSGD_SD} with step-sizes $\alpha_k = \frac{2}{c_{\mathrm{qg}}(k+1)}$, where $c_{\mathrm{qg}}$ is the quadratic growth constant of Lemma \ref{lem:descent, stg cvxity, and quad growth}, starting from $\theta^{(1)}\in\mathcal B$. Define $\hat\theta_K$ to be the weighted mean of all iterates up to time $K$ defined by
		\begin{equation*}
			\hat\theta_K := \frac{2}{K(K+1)}\sum_{k=1}^K k\theta^{(k)}.
		\end{equation*}
		Then, it holds that
		\begin{equation*}
			0\leq \mathbb E [G_X^\tau(\hat\theta_K)] - G_X^\tau(\theta_X^\star) \leq \frac{4B^2}{c_{\mathrm{qg}}(K+1)},
		\end{equation*}
		where $\theta_X^\star$ denotes the unique minimiser of $G_X^\tau$.
	\end{prop}
	\begin{proof}
		The argument is that of \cite{lacoste-julien12}. We reproduce it in order to keep every constant explicit. Because $\theta_X^\star\in\mathcal B$ (Lemma \ref{lem:a priori localisation of theta}), the projection fixes $\theta_X^\star$, and since it is $1$-Lipschitz continuous, it holds
		\begin{align*}
			\|\theta^{(k+1)}-\theta_X^\star\|^2 &\leq \|\theta^{(k)}-\alpha_kg_s(y_k;\theta^{(k)})-\theta_X^\star\|^2 \\
			& = \|\theta^{(k)}-\theta_X^\star\|^2 + \alpha_k^2\|g_s(y_k;\theta^{(k)})\|^2 -2\alpha_k\langle g_s(y_k;\theta^{(k)}),\ \theta^{(k)}-\theta_X^\star \rangle.
		\end{align*}
		Taking the conditional expectation given $\theta^{(k)}$, we apply Lemma \ref{lem:stoch_grads_SD} (legitimate since $y_k$ is independent of $\theta^{(k)}$) and obtain
		\begin{align*}
			\mathbb E\left[\|\theta^{(k+1)}-\theta_X^\star\|^2\,\middle\vert\,\theta^{(k)}\right] &\leq \|\theta^{(k)}-\theta_X^\star\|^2 +\alpha_k^2 B^2 -2\alpha_k\langle \nabla_\theta G_X^\tau(\theta^{(k)}),\ \theta^{(k)}-\theta_X^\star\rangle \\
			&\leq \|\theta^{(k)}-\theta_X^\star\|^2 +\alpha_k^2 B^2 +2\alpha_k (G_X^\tau(\theta_X^\star)-G_X^\tau(\theta^{(k)})),
		\end{align*}
		where the last inequality comes from the convexity of $G_X^\tau$. Since all iterates belong to $\mathcal B$, we apply the quadratic growth property of Lemma \ref{lem:descent, stg cvxity, and quad growth} to half of the last term to obtain
		\begin{equation*}
			\mathbb E\left[\|\theta^{(k+1)}-\theta_X^\star\|^2\,\middle\vert\,\theta^{(k)}\right]\leq \alpha_k^2B^2+(1-\alpha_kc_{\mathrm{qg}})\|\theta^{(k)}-\theta_X^\star\|^2 +\alpha_k(G_X^\tau(\theta_X^\star)-G_X^\tau(\theta^{(k)})).
		\end{equation*}
		Only in this proof, we write $z_k :=\mathbb E\|\theta^{(k)}-\theta_X^\star\|^2$ and $\Delta_k:=\E{G_X^\tau(\theta^{(k)})-G_X^\tau(\theta_X^\star)}$.
		Taking the total expectation in the bound above, dividing by $\alpha_k$ and using $\alpha_k=\frac{2}{c_{\mathrm{qg}}(k+1)}$ gives
		\begin{equation*}
			\Delta_k\leq\alpha_kB^2+\left(\frac{1}{\alpha_k}-c_{\mathrm{qg}}\right)z_k-\frac{z_{k+1}}{\alpha_k}=\frac{2B^2}{c_{\mathrm{qg}}(k+1)}+\frac{c_{\mathrm{qg}}}{2}\big((k-1)z_k-(k+1)z_{k+1}\big).
		\end{equation*}
		Multiplying by $k$ yields
		\begin{equation*}
			k\Delta_k \leq \frac{2B^2}{c_{\mathrm{qg}}}\frac{k}{k+1}+\frac{c_{\mathrm{qg}}}{2}((k-1)kz_k -k(k+1)z_{k+1}),
		\end{equation*}
		Since $\frac{k}{k+1}\leq 1$, summing (the sum telescopes) gives
		\begin{equation*}
			\sum_{k=1}^K k\Delta_k \leq \frac{2B^2K}{c_{\mathrm{qg}}}-\frac{c_{\mathrm{qg}}}{2}K(K+1)z_{K+1}\leq \frac{2B^2K}{c_{\mathrm{qg}}}.
		\end{equation*}
		Finally, since $G_X^\tau$ is convex, we have
		\begin{equation*}
			G_X^\tau(\hat\theta_K)\leq\frac{2}{K(K+1)}\sum_{k=1}^K kG_X^\tau(\theta^{(k)})
		\end{equation*}
		and therefore
		\begin{equation*}
			0\leq \E{G_X^\tau(\hat\theta_K)-G_X^\tau(\theta_X^\star)}\leq\frac{2}{K(K+1)}\sum_{k=1}^K k\Delta_k \leq \frac{4B^2}{c_{\mathrm{qg}}(K+1)},
		\end{equation*}
		which concludes the proof.
	\end{proof}
	
	We finally introduce a favourable event and show it has high probability provided the total iteration number of the projected SGD algorithm is high enough.
	
	\begin{prop}\label{prop:good event}
		Let $X\in(\R^d)^N\setminus\mathbb D_N$. Define
		\begin{equation*}
			\mathcal{E}_X := \left\{\|\nabla G_X^\tau(\hat\theta_{K})\|_2\leq \frac{1}{8}N^{-(1+\frac1d)}\right\}.
		\end{equation*}
		Then, for $N\geq 2$, on $\mathcal E_X$, the following hold simultaneously:
		\begin{enumerate}
			\item $Z_{X,\hat\theta_K}\in[\frac{1}{2},\frac{3}{2}]$;
			\item $\|p(X,\hat\theta_{K})-N^{-1}\one\|_\infty\leq\frac{1}{2}N^{-(1+\frac1d)}$, hence for every index $i$ we have $p_{i}(X,\hat\theta_{K})\in[\frac{1}{2N},\frac{3}{2N}]$;
			\item $\|p(X,\hat\theta_{K})-N^{-1}\one\|_1\leq\frac{1}{2}N^{-\frac1d}$.
		\end{enumerate}
		Moreover,
		\begin{equation}\label{eq:markov}
			\mathbb P(\mathcal E_X^c)\leq\frac{512 L_+ B^2 N^{2(1+\frac1d)}}{c_{\mathrm{qg}}(K+1)},
		\end{equation}
		so that $\mathbb P(\mathcal E_X^c)\leq \delta$ as soon as
		\begin{equation}\label{eq:K}
			K \geq \frac{512 L_+ B^2N^{2(1+\frac1d)}}{c_{\mathrm{qg}}\delta}-1,
		\end{equation}
		where $B^2$ is the bound on the expected squared norm of the stochastic gradients used in the SGD algorithm \eqref{eq:pSGD_SD}, see Lemma \ref{lem:stoch_grads_SD}.
	\end{prop}
	\begin{proof}
		For the first point, we use equation \eqref{eq:1-Z} in conjunction with the fact that we are on $\mathcal E_X$, which yields
		\begin{equation*}
			\vert 1-Z_{X,\hat\theta_{K}}\vert \leq \frac{\sqrt{N}}{8}N^{-(1+\frac1d)} = \frac{1}{8}N^{-\frac{1}{2}-\frac1d}\leq\frac{1}{2},
		\end{equation*}
		where the last inequality holds for $N\geq 2$. For the second point, Lemma \ref{lem:l_infty bound} can be applied and yields $\|p(X,\hat\theta_{K})-N^{-1}\one\|_\infty\leq 4\|\nabla G_X^\tau(\hat\theta_{K})\|_2$. Using that we are on $\mathcal E_X$, it follows that for all $i$
		\begin{equation*}
			\frac{1}{N}-\frac{1}{2}N^{-(1+\frac1d)}\leq p_{i}(X,\hat\theta_{K})\leq \frac{1}{N}+\frac{1}{2}N^{-(1+\frac1d)},
		\end{equation*}
		where the lower bound is greater than $\frac{1}{2N}$ and the upper bound is lower than $\frac{3}{2N}$ whenever $N\geq 2$. For the third point, use the bound $\|\cdot\|_1\leq N\|\cdot\|_\infty$. Finally, by Markov's inequality, we have
		\begin{equation*}
			\mathbb P(\mathcal E_X^c)\leq64N^{2(1+\frac1d)}\,\mathbb E\left[ \|\nabla G_X^\tau(\hat\theta_{K})\|^2 \right].
		\end{equation*}
		Since $\hat\theta_K$ is a convex combination of iterates in the convex set $\mathcal B$, it lies in $\mathcal B$, and Lemma \ref{lem:descent, stg cvxity, and quad growth} and Proposition \ref{prop:pSGD_conv_SD} give
		\begin{align*}
			64N^{2(1+\frac1d)}\E{\|\nabla G_X^\tau(\hat\theta_K)\|^2}&\leq128L_+N^{2(1+\frac1d)}\left(\E{G_X^\tau(\hat\theta_K)}-G_X^\tau(\theta_X^\star)\right)\\
			&\leq\frac{512L_+B^2N^{2(1+\frac1d)}}{c_{\mathrm{qg}}(K+1)},
		\end{align*}
		which is \eqref{eq:markov}.
	\end{proof}

	\section{Boundedness of the barycentric map}\label{sec:barycentric map}
	
	In order for the procedure described up to now to be iterated, the absolutely continuous measure obtained after the SGD step must be discretised back onto $N$ points (Figure \ref{fig:Illust Procedure} below).
	This discretisation is done by a barycentric projection step: the mass of each cell is sent to its barycentre, in the spirit of Lloyd's algorithm \cite{lloyd82}. In this section, we show that the barycentric map is bounded.
	
	\begin{lem}\label{lem:cond barycentre}
		Let $Z\sim\mathcal N(0,I_d)$ and $A\subset\R^d$ be a Borel set such that $\mathbb P (Z\in A)\geq q$ for some $q\in (0,1]$. Then,
		\begin{equation*}
			\| \mathbb E[Z\vert Z\in A] \|\leq\sqrt{2\ln{\frac{1}{q}}}.
		\end{equation*}
	\end{lem}
	\begin{proof}
		Let $\alpha:=\mathbb P(Z\in A)\geq q>0$ and $m:=\E{Z\vert Z\in A}$. For all $v\in\R^d$, Jensen's inequality yields
		\begin{equation*}
			e^{\langle v,m\rangle}\leq \E{e^{\langle v,Z\rangle}\vert Z\in A}\leq \frac{1}{\alpha}\E{e^{\langle v,Z\rangle}}= \frac{1}{\alpha}e^{\frac{\|v\|^2}{2}},
		\end{equation*}
		where the last equality comes from the moment generating function of the one-dimensional standard Gaussian. By taking the logarithm and specifying to $v=m$, we obtain
		\begin{equation*}
			\frac12\|m\|^2\leq\ln{\frac1\alpha}\leq\ln{\frac1q},
		\end{equation*}
		yielding the stated bound.
	\end{proof}
	
	\begin{prop}\label{prop:compactness}
		Let
		\begin{equation*}
			R_\star := \frac{\sqrt{2\ln{2N}}}{\sigma}=\sqrt{\frac{2(1+\tau)}{\tau}\ln{2N}}.
		\end{equation*}
		Let also $R\geq R_\star$ and $X\in B(0,R)^N$. For every $\theta\in\R^N$ such that $p_i(X,\theta)\geq\frac{1}{2N}$ for every $i\in[\![1,N]\!]$, the barycentres $b_1(X,\theta),\dots,b_N(X,\theta)$ all belong to $B(0,R)$.
	\end{prop}
	\begin{proof}
		Fix an index $i$. By the second item of Lemma \ref{lem:structure lemma}, we have
		\begin{equation*}
			b_i(X,\theta)=\mathbb E_{\pN_{X,i}}[Y\vert Y\in\mathrm{Lag}_i(X,\theta)]=m_i+\sigma\E{Z\vert m_i+\sigma Z\in \mathrm{Lag}_i(X,\theta)},
		\end{equation*}
		where $Z\sim\mathcal N(0,I_d)$. Lemma \ref{lem:cond barycentre} then applies to the set of $z$ such that $m_i+\sigma z\in\mathrm{Lag}_i(X,\theta)$, since
		\begin{equation*}
			\mathbb P(m_i+\sigma Z\in \mathrm{Lag}_i(X,\theta))=\pN_{X,i}(\mathrm{Lag}_i(X,\theta))\geq p_i(X,\theta)\geq\frac{1}{2N},
		\end{equation*}
		where the penultimate inequality also comes from the second item of Lemma \ref{lem:structure lemma}. Lemma \ref{lem:cond barycentre} then yields
		\begin{equation*}
			\|b_i(X,\theta)-m_i\|\leq\sigma\sqrt{2\ln{2N}},
		\end{equation*}
		from which we deduce
		\begin{equation*}
			\|b_i(X,\theta)\|\leq\frac{R}{1+\tau}+\sigma\sqrt{2\ln{2N}},
		\end{equation*}
		using $\|m_i\|=\frac{\|x_i\|}{1+\tau}\leq\frac{R}{1+\tau}$. Finally, the map $R\mapsto\frac{R}{1+\tau}+\sigma\sqrt{2\ln{2N}}$ is an affine contraction of rate $(1+\tau)^{-1}< 1$, whose fixed point is $\frac{1+\tau}{\tau}\sigma\sqrt{2\ln{2N}}=R_\star$. The desired result follows, since $\frac{R}{1+\tau}+\sigma\sqrt{2\ln{2N}}\leq R$ if, and only if, $R\geq R_\star$.
	\end{proof}
	
	For $\tau\gtrsim1$, the radius $R_\star$ is of order $\sqrt{\ln{N}}$, the order of the radius of the optimal quantisers of $\gamma$ \cite{PagesSagna2012radius, Junglen2011balls}.
	For small $\tau$, it carries an additional factor $\tau^{-\frac12}$, which comes from the worst case of the proof: every cell is a distant cap of mass $\frac{1}{2N}$, and all barycentres move in the same direction.
	
	\section{An upper bound on a single approximated JKO step}\label{sec:one approx step}
	
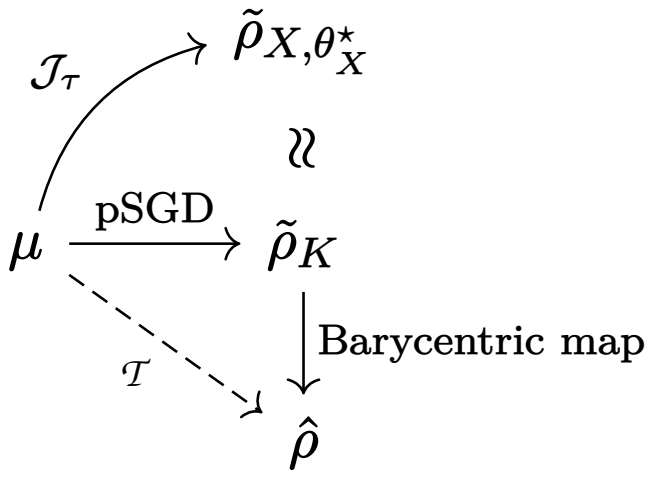
\begin{figure}[ht]
		\begin{tikzcd}
			& \tilde\rho_{X,\theta_X^\star} \arrow[d, phantom, "\rotatebox{90}{$\approx$}"] \\
			\mu \arrow[ru, bend left, "\mathcal J_\tau"] \arrow[r, "\mathrm{pSGD}"] \arrow[rd, dashed, "\mathpzc{T}"'] & \tilde\rho_K \arrow[d, "\textrm{Barycentric map}"] \\
			& \hat\rho
		\end{tikzcd}
		\caption{Illustration of one JKO step approximation $\mathpzc T$.}
		\label{fig:Illust Procedure}
	\end{figure}

	For $\mu\in\pSpace$, we denote by $\mathcal J_\tau\mu$ the exact JKO step \eqref{eq:JKO_scheme} started from $\mu$, which exists and is unique by Theorem \ref{thm:dual_JKO}, and we call $\mathcal J_\tau$ the JKO map. When $\mu=\frac1N\sum_{i=1}^N\delta_{x_i}$ is a uniform discrete measure supported on a cloud $X$ of pairwise distinct points, $\mathcal J_\tau\mu$ is identified with the Gibbs measure of the semi-discrete dual minimiser:
	\begin{equation*}
		\mathcal J_\tau\mu = \argmin{\rho\in\pSpace} \left\{ \mathcal E(\rho)+\frac{1}{2\tau}W_2(\mu,\rho)^2 \right\}=\tilde\rho_{X,\theta_X^\star}\propto \exp{\max_{1\leq i\leq N}\{\theta^\star_{X,i}-c_\tau(x_i,\cdot)\}}\gamma,
	\end{equation*}
	where $\theta_X^\star$ is the unique minimiser of $G_X^\tau$ in \eqref{eq:G_sd} (Proposition \ref{prop:unique_min_SD}).
	The procedure $\mathpzc T$ (Algorithm \ref{alg:T} and Figure \ref{fig:Illust Procedure}) approximates $\mathcal J_\tau\mu$ by another uniform discrete measure, in three stages.
	\begin{enumerate}
		\item \emph{Optimisation.} $K$ iterations of projected SGD on $G_X^\tau$ return $\hat\theta_K\in\R^N$.
		The measure $\tilde\rho_K:=\tilde\rho_{X,\hat\theta_K}$ stands in for $\mathcal J_\tau\mu$.
		\item \emph{Quantisation.} Each point $x_i$ is moved to the $\tilde\rho_K$-barycentre of its Laguerre cell $\mathrm{Lag}_i(X,\hat\theta_K)$.
		At the optimum $\theta_X^\star$, these cells carry equal masses $\frac1N$.
		Computing these barycentres exactly is intractable in high dimension, so they are estimated by Monte Carlo, from $M$ samples of a centred Gaussian.
		\item \emph{Projection.} The estimated barycentres are projected onto the ball $B(0,\rmax)$ of Proposition \ref{prop:compactness}.
		On the good event $\mathcal E_X$ of Proposition \ref{prop:good event}, the exact barycentres lie in this ball (Proposition \ref{prop:compactness}).
		Since the projection onto a closed convex set is $1$-Lipschitz and fixes them, it does not increase the error.
	\end{enumerate}
	
	\begin{algorithm}[ht]
		\caption{One step $\mathpzc T:X\mapsto\mathpzc T(X)$ of the scheme}\label{alg:T}
		\begin{algorithmic}[1]
			\Require cloud $X\in B(0,R)^N\setminus\mathbb D_N$, time step $\tau$, radius $\rmax=\max\{R,R_\star\}$, budgets $K$ and $M$
			\State \textbf{Projected SGD} (Section \ref{sec:pSGD}): Let $q:=\mathcal N(0,s^2I_d)$ with $s^2=2\sigma^2+\frac{\rmax^2}{(1+\tau)^2}$
			\State $\theta^{(1)}\gets$ the centre of $\mathcal B$
			\For{$k=1,\dots,K$}
			\State draw $y_k\sim q$ and set $i\gets\mathrm{arg}\,\mathrm{min}_j\{c_\tau(x_j,y_k)-\theta_j^{(k)}\}$
			\State $\theta^{(k+1)}\gets\mathrm{proj}_{\mathcal B}\big(\theta^{(k)}-\alpha_k\frac{\gamma(y_k)}{q(y_k)}e^{\theta_i^{(k)}-c_\tau(x_i,y_k)}e_i+\frac{\alpha_k}{N}\one\big)$, \quad $\alpha_k=\frac{2}{c_{\mathrm{qg}}(k+1)}$
			\EndFor
			\State $\hat\theta_K\gets\frac{2}{K(K+1)}\sum_{k=1}^K k\theta^{(k)}$
			\State \textbf{Monte Carlo barycentres} (Subsection \ref{subsec:MC error}): draw $Y_1,\dots,Y_M\sim q=\mathcal N(0,s^2I_d)$ independently of the above, and let $w(y):=\max_je^{\hat\theta_{K,j}-c_\tau(x_j,y)}\frac{\gamma(y)}{q(y)}$
			\For{$i=1,\dots,N$}
			\State $\hat x_i\gets\frac{\sum_{\ell=1}^MY_\ell w(Y_\ell)\one_{\mathrm{Lag}_i(X,\hat\theta_K)}(Y_\ell)}{\sum_{\ell=1}^Mw(Y_\ell)\one_{\mathrm{Lag}_i(X,\hat\theta_K)}(Y_\ell)}$ \textbf{if} some $Y_\ell$ lies in $\mathrm{Lag}_i(X,\hat\theta_K)$, \textbf{else} $\hat x_i\gets x_i$
			\State $\mathpzc T(X)_i\gets\mathrm{proj}_{B(0,\rmax)}(\hat x_i)$ \Comment{confinement, Proposition \ref{prop:compactness}}
			\EndFor
			\State \Return $\mathpzc T(X)$
		\end{algorithmic}
	\end{algorithm}
	
	Let $R>0$ be such that $X\in B(0,R)^N$, and let $\rmax:=\max\{R,R_\star\}$, where $R_\star$ is the stationary radius of Proposition \ref{prop:compactness}, so that $X\in B(0,\rmax)^N$.
	Both the projected SGD and the Monte Carlo parts of Algorithm \ref{alg:T} sample from $q=\mathcal N(0,s^2I_d)$ with $s^2=2\sigma^2+\frac{\rmax^2}{(1+\tau)^2}$.
	This variance satisfies $s\geq1$, since $2\sigma^2\geq1$ if $\tau\geq1$, and $\frac{R_\star^2}{(1+\tau)^2}\geq\ln{4}$ if $\tau\leq1$.
	Since $r_X\leq\rmax$, the following corollary of Lemma \ref{lem:stoch_grads_SD} applies with $r=\frac{\rmax}{1+\tau}$.
	
	\begin{cor}\label{cor:B importance sampling}
		Let $r\geq\frac{r_X}{1+\tau}$ be such that $s^2:=2\sigma^2+r^2\geq1$. Then, for a constant $c$ depending only on $d$,
		\begin{equation*}
			B_s^2\leq\frac1N+c\min\left\{1;\Big(\frac{(1+\tau)\sigma}{\min\{\epsilon_N;\sqrt\tau\}}\Big)^{2d}\frac{1}{N^2}\right\}\left(1+\frac r\sigma\right)^d\min\left\{N;\left(1+\frac r\sigma\right)^d\right\}.
		\end{equation*}
	\end{cor}
	\begin{proof}
		Here, $2s^2-\sigma^2=3\sigma^2+2r^2$ and $\frac{r_X}{1+\tau}\leq r$, hence every exponential factor in the definition of $B_s^2$ is at most $e^{\frac{r^2}{3\sigma^2+2r^2}}\leq\sqrt e$.
		Moreover, $\frac{s^2}{2s^2-\sigma^2}\leq\frac23$, hence $P_s\leq\big(\frac43(1+\frac{r^2}{2\sigma^2})\big)^{\frac d2}\leq(\frac43)^{\frac d2}(1+\frac r\sigma)^d$ and $K_s\leq(1+\frac{4r}{\sigma\sqrt{3\pi}})^d\leq2^d(1+\frac r\sigma)^d$.
		Inserting these bounds in Lemma \ref{lem:stoch_grads_SD}, and using $\min\{1;ax\}\leq a\min\{1;x\}$ for $a=\frac{e^{\frac14}(2\pi)^d4^d}{\omega_d^2}\geq1$, gives the result, with $c=\frac{e^{\frac34}(2\pi)^d8^d}{\omega_d^2}(\frac43)^{\frac d2}$.
	\end{proof}
	
	The goal of this section is to bound the error of one step of the scheme from a cloud $X$ separated at the isotropic scale $N^{-\frac1d}$.
	Let $\mu$ be the uniform measure on $X$, let $\mathcal J_\tau\mu$ be the exact JKO step, and let $\hat\rho$ be the output of $\mathpzc T$.
	Recall that $\tilde\rho_K$ is the Gibbs measure of the projected SGD output $\hat\theta_K$, and let $\nu$ be the uniform measure on the exact barycentres of its Laguerre cells $\mathrm{Lag}_i(X,\hat\theta_K)$.
	By the triangle inequality,
	\begin{equation}\label{eq:triangular ineq}
		\mathbb E[W_2(\hat\rho,\mathcal J_\tau\mu)]\leq \underbrace{\mathbb E[W_2(\hat\rho,\nu)]}_{\text{Monte Carlo error}}+\underbrace{\mathbb E[W_2(\nu,\tilde\rho_K)]}_{\text{Quantisation error}}+\underbrace{\mathbb E[W_2(\tilde\rho_K,\mathcal J_\tau\mu)]}_{\text{pSGD error}}.
	\end{equation}
	Subsection \ref{subsec:quant error} shows that the quantisation error is of order $N^{-\frac{1}{2d}}\ln{N}^{\frac{d+1}{4}}$, and Subsection \ref{subsec:MC error} that the Monte Carlo error is at most of the same order with of order $N\ln{N}^{\frac{d+2}{2}}$ samples, both on the good event $\mathcal E_X$ of Proposition \ref{prop:good event}.
	Subsection \ref{subsec:SGD error} shows that the pSGD error decays like $K^{-\frac14}$, times a polynomial in $N$.
	Subsection \ref{subsec:one step} gathers the three bounds (Proposition \ref{prop:one step error}) and gives their order for explicit budgets (Theorem \ref{thm:budgets}).
	
	\subsection{Quantisation error}\label{subsec:quant error}
	
	Let $X\in(\R^d)^N$. In this subsection, we work under the two following assumptions\footnote{Whether Assumption \ref{ass:isotropic packing} is propagated along the iterations of the scheme is an open question.
		The numerical experiments we conducted seem to show that it is.
		They even seem to show that the separation emerges from initial data that do not satisfy it (Figures \ref{fig:separation} and \ref{fig:anisotropy}).}.
	\begin{enumerate}[start=0,label={(\bfseries A\arabic*)}]
		\item \label{ass:isotropic packing} The point cloud $X$ is isotropically separated, that is, its minimal distance $\epsilon_N:=\min_{i\neq j}\|x_i-x_j\|$ satisfies $\epsilon_N\geq CN^{-\frac1d}$ for some constant $C>0$.
		\item \label{ass:good event} The event $\mathcal E_X$ of Proposition \ref{prop:good event} holds.
	\end{enumerate}
	For fixed $d$, the minimal distance of a computed cloud $\mathpzc T(X)$ can be computed in $\mathcal O(N\ln{N})$ operations, so that Assumption \ref{ass:isotropic packing} can be certified (or not) along a run.
	As a consequence of the second item above, all the results in this subsection hold \emph{conditionally on $\mathcal E_X$}.
	We use the radius $\rmax\geq R_\star$ defined after Algorithm \ref{alg:T}. The following lemma exhibits a ball containing the point cloud $X$ and its image by the barycentric map.
	
	\begin{lem}\label{lem:one domain to contain them all}
		Define
		\begin{equation*}
			C_2:=2(\rmax+\sigma(\sqrt{d}+1))^2+7\sigma^2,\quad R_\Omega:=\rmax+\sigma(\sqrt{d}+1)+\sigma\sqrt{2\ln{N C_2}},\quad \Omega:= B(0,R_\Omega).
		\end{equation*}
		Let $X\in B(0,\rmax)^N$ and $\theta\in\R^N$. Then, if moreover $p_i(X,\theta)\geq\frac{1}{2N}$ for all $i$, then the current point cloud $X$ and its barycentres $b_i(X,\theta)$ belong to $\Omega$.
	\end{lem}
	\begin{proof}
		Since $\rmax\leq R_\Omega$, we have $X\in B(0,\rmax)^N\subset\Omega^N$. Moreover, $\rmax\geq R_\star$ by definition, so Proposition \ref{prop:compactness} applies with $R=\rmax$ to $X$ and $\theta$ (which applies since $p_i(X,\theta)\geq\frac{1}{2N}$ for all $i$ by hypothesis), yielding that every barycentre $b_i(X,\theta)$ lies in $B(0,\rmax)\subset\Omega$.
	\end{proof}
	
	We can now state the main result of this subsection. Let
	\begin{equation*}
			\nu := \frac{1}{N}\sum_{i=1}^N\delta_{\bar x_i},
		\end{equation*}
	be the uniform measure on the exact $\tilde\rho_{K}$-barycentres $\bar x_i$ of the cells $\mathrm{Lag}_i(X,\hat\theta_K)$, that is, the output of the procedure $\mathpzc T$ with exact instead of Monte Carlo barycentres.
	
	\begin{prop}\label{prop:FDE}
		The barycentres $\bar x_i$ are well defined and letting
		\begin{equation}\label{eq:bar Q_N}
			\mathcal Q_N :=\frac{3\cdot 2^{2d-2}}{\omega_{d-1}C^{d-1}}(2R_\Omega+2)^{d+1}N^{-\frac1d}+\frac9N,
		\end{equation}
		where $\omega_{d-1}$ is the volume of the unit ball of $\R^{d-1}$, we have
		\begin{equation}\label{eq:FDE}
			W_2(\nu,\tilde\rho_{K})\leq\mathcal Q_N^\frac12+\rmax N^{-\frac{1}{2d}} \lesssim_{\tau,d,R,C} N^{-\frac{1}{2d}}\ln{N}^\frac{d+1}{4}.
		\end{equation}
	\end{prop}
	
	The proof mainly relies on a result by Mérigot, Santambrogio and Sarrazin \cite[Theorem 3]{merigot21} stating that one step of Lloyd's algorithm provides a good quantisation of any probability measure $\rho$ whose support is contained in some compact and convex set $\Omega$, if we assume the initial cloud to be ``well-separated''. However, the measure to be quantised here is $\tilde\rho_{K}$, whose support is the whole space $\R^d$. Moreover, \cite{merigot21} also assume the Lloyd step to be exact, which is not our case since the Laguerre cell have only approximate mass $\frac1N$. We therefore extend it to fit our setting.
	
	\begin{prop}\label{prop:merigot generalised}
		Let $\rho$ be an absolutely continuous probability measure. Consider a point cloud $X\in\Omega^N\setminus\mathbb{D}_N$, where $\Omega\subset\R^d$ is a compact convex set containing the origin and $\mathbb D_N$ is the generalised diagonal of Subsection \ref{subsec:SD}. Let $\theta\in\R^N$ be any potential whose Laguerre cells have masses $p_i(X,\theta):=\rho(\mathrm{Lag}_i(X,\theta))$ satisfying, for some $c_p\geq 1$,
		\begin{equation*}
			p_i(X,\theta)\leq\frac{c_p}{N},\qquad 1\leq i\leq N
		\end{equation*}
		(for $\rho=\tilde\rho_{X,\theta}$, these are the masses of Subsection \ref{subsec:SD}). Denote by $b_i(X,\theta)$ the barycentres of the cells with $p_i(X,\theta)>0$, and by
		\begin{equation*}
			\tilde\nu(X,\theta):=\sum_i p_i(X,\theta) \delta_{b_i(X,\theta)}
		\end{equation*}
		the weighted barycentric projection of $\rho$ with respect to $(X,\theta)$. If $\Omega$ contains the $b_i(X,\theta)$, then for all $0\leq \epsilon <1$,
		\begin{align}
			W_2(\rho,\tilde\nu(X,\theta))^2\leq\ &c_p\frac{2^{2d-1}}{\omega_{d-1}}\left(\mathrm{diam}(\Omega)+2\right)^{d+1}\left( \frac{\epsilon^{1-d}}{N}+1-\frac{\mathrm{Card}(I_\epsilon(X))}{N} \right) \label{eq: merigot bound}\\*
			&+T_2(\Omega)+2\mathrm{diam}(\Omega)T_1(\Omega)+\mathrm{diam}(\Omega)^2 T_0(\Omega),\notag
		\end{align}
		where $\omega_{d-1}$ is the volume of the unit ball in $\R^{d-1}$,
		\begin{equation*}
			T_k(\Omega) := \int_{\R^d\setminus\Omega}\|y\|^k\rho(\dy)
		\end{equation*}
		is the $k$-th order moment outside of $\Omega$ and $I_\epsilon(X) := \{ i\in[\![1,N]\!]\::\: \forall j\neq i,\ \|x_i-x_j\|\geq\epsilon \}$ is the set of ``well-separated'' points in $X$.
	\end{prop}
	
	The proof of Proposition \ref{prop:merigot generalised} is close to the one of M\'erigot, Santambrogio and Sarrazin \cite[Theorem 3]{merigot21}, so we do not reproduce it here.
	The reader can find it in Appendix \ref{app:merigot}.
	We are now able to prove Proposition \ref{prop:FDE}.
	
	\begin{proof}[Proof of Proposition \ref{prop:FDE}]
		By Assumption \ref{ass:good event} and Proposition \ref{prop:good event}, the cell masses are all between $\frac{1}{2N}$ and $\frac{3}{2N}$, so they are all positive and the barycentres $\bar x_i$ are well defined.
		
		By triangular inequality, we write
		\begin{equation*}
			W_2(\nu,\tilde\rho_K)\leq W_2(\nu,\tilde\nu)+W_2(\tilde\nu,\tilde\rho_K),
		\end{equation*}
		where $\tilde\nu:=\tilde\nu(X,\hat\theta_K)=\sum_{i=1}^N p_i(X,\hat\theta_K)\delta_{\bar x_i}$ (Proposition \ref{prop:merigot generalised}) is the pushforward of $\tilde\rho_{K}$ by the barycentric projection $y\mapsto \bar x_i$ on $\mathrm{Lag}_i(X,\hat\theta_K)$. The two measures $\nu$ and $\tilde\nu$ share their support and differ through their weights only. Therefore, their Wasserstein distance is bounded by
		\begin{equation*}
			W_2(\nu,\tilde\nu)^2\leq (2\rmax)^2\cdot\frac12\|p(X,\hat\theta_K)-N^{-1}\one\|_{\ell^1}\leq\rmax^2 N^{-\frac1d}.
		\end{equation*}
		The first inequality comes from using the admissible transport plan
		\begin{multline*}
			\pi:=\sum_i \min\left\{p_i(X,\hat\theta_K);\frac1N\right\}\delta_{(\bar x_i,\bar x_i)}\\
			+\frac{2}{\|p(X,\hat\theta_K)-N^{-1}\one\|_{\ell^1}}\sum_{i,j}\left(p_i(X,\hat\theta_K)-\frac1N\right)_+\left(\frac1N-p_j(X,\hat\theta_K)\right)_+\delta_{(\bar x_i,\bar x_j)},
		\end{multline*}
		(if $p(X,\hat\theta_K)=N^{-1}\one$, the second sum is empty) and using that the point cloud of barycentres $(\bar x_i)_i$ is contained in the ball $B(0,\rmax)^N$ by Proposition \ref{prop:compactness}. The last inequality comes from Assumption \ref{ass:good event} and Proposition \ref{prop:good event}'s third item to bound $\|p(X,\hat\theta_K)-N^{-1}\one\|_{\ell^1}\leq\frac12 N^{-\frac1d}$.
		
		The bound on $W_2(\tilde\nu,\tilde\rho_K)$ comes as a corollary of Proposition \ref{prop:merigot generalised}. When applying it to the case $\Omega=B(0,R_\Omega)$, $\epsilon=\epsilon_N$, which satisfies $\epsilon_N\geq CN^{-\frac1d}$ by Assumption \ref{ass:isotropic packing}, and $c_p=\frac32$ (by Assumption \ref{ass:good event} and Proposition \ref{prop:good event}), we obtain
		\begin{equation*}
			1-\frac{\mathrm{Card}(I_{\epsilon_N}(X))}{N}=0,\quad \epsilon_N^{1-d}\leq C^{1-d}N^{1-\frac1d},\quad \mathrm{diam}(\Omega)=2R_\Omega,
		\end{equation*}
		and hence the right-hand side of equation \eqref{eq: merigot bound} becomes
		\begin{equation*}
			\frac{3\cdot 2^{2d-2}}{\omega_{d-1}C^{d-1}}(2R_\Omega+2)^{d+1}N^{-\frac1d}+9T_2(\Omega),
		\end{equation*}
		where we used that $R_\Omega^2T_0(\Omega)\leq T_2(\Omega)$ and $R_\Omega T_1(\Omega)\leq T_2(\Omega)$.
		
		We conclude by bounding $T_2(\Omega)$. By Proposition \ref{prop:2nd moment tail} (in Appendix \ref{app:gaussian}) applied with $r=(1+\tau)^{-1}\rmax$ and $R=R_\Omega\geq(1+\tau)^{-1}\rmax+\sigma(\sqrt{d}+1)$, we have
		\begin{equation*}
			T_2(\Omega)\leq(R_\Omega^2+2\sigma R_\Omega)\exp{-\frac{(R_\Omega-(1+\tau)^{-1}\rmax-\sigma\sqrt{d})^2}{2\sigma^2}}.
		\end{equation*}
		We bound the two factors of this product separately, with $C_2$ and $R_\Omega$ as in Lemma \ref{lem:one domain to contain them all}.
		For the exponential, since $(1+\tau)^{-1}\rmax\leq\rmax$, the definition of $R_\Omega$ gives $R_\Omega-(1+\tau)^{-1}\rmax-\sigma\sqrt{d}\geq\sigma(1+\sqrt{2\ln{NC_2}})$, hence
		\begin{equation*}
			\exp{-\frac{(R_\Omega-(1+\tau)^{-1}\rmax-\sigma\sqrt{d})^2}{2\sigma^2}}\leq e^{-\frac{(1+\sqrt{2\ln{NC_2}})^2}{2}}=e^{-\frac12}e^{-\sqrt{2\ln{NC_2}}}(NC_2)^{-1}.
		\end{equation*}
		For the polynomial factor, using $(x+y)^2\leq2(x^2+y^2)$ twice and the definition of $C_2$, we obtain
		\begin{equation*}
			R_\Omega^2+2\sigma R_\Omega\leq(R_\Omega+\sigma)^2\leq2(\rmax+\sigma(\sqrt{d}+1))^2+4\sigma^2+8\sigma^2\ln{NC_2}=C_2-3\sigma^2+8\sigma^2\ln{NC_2}.
		\end{equation*}
		Therefore, we showed
		\begin{equation*}
			T_2(\Omega)\leq e^{-\frac12}\frac{(C_2-3\sigma^2)e^{-\sqrt{2\ln{NC_2}}}+8\sigma^2 \ln{NC_2}\, e^{-\sqrt{2\ln{NC_2}}}}{NC_2}.
		\end{equation*}
		The first term in the numerator is bounded by $C_2-3\sigma^2$, whereas the second term is at most $16e^{-2}\sigma^2$ by maximising the function $x\mapsto xe^{-\sqrt{2x}}$ over $\R_+$. Finally, since $16e^{-2}<3$, the numerator is bounded by $C_2$. We thus showed that
		\begin{equation*}
			T_2(\Omega)\leq\frac1N,
		\end{equation*}
		concluding the proof.
	\end{proof}
	
	We conclude this subsection by a quick discussion on Assumption \ref{ass:isotropic packing}. First of all, the following proposition (inspired from \cite[Proposition 25]{sarrazin_thesis}) shows that one approximate Lloyd step yields separated points, with a separation of order $N^{-1}$.
	
	\begin{prop}\label{prop: a priori separation}
		Let $X\in(\R^d)^N\setminus\mathbb D_N$. Then, on $\mathcal E_X$ (Assumption \ref{ass:good event}), the distance between the true barycentres $\bar x_i$ and $\bar x_j$ of any cells $\mathrm{Lag}_i(X,\hat\theta_K), \mathrm{Lag}_j(X,\hat\theta_K)$ for $i\neq j$ is lower bounded:
		\begin{equation*}
			\|\bar x_i -\bar x_j\|\geq \frac{1}{2N}\sqrt{\frac{2\pi\tau}{1+\tau}}.
		\end{equation*}
		In particular, for $d=1$, the exact barycentres satisfy Assumption \ref{ass:isotropic packing} with $C=\frac12\sqrt{\frac{2\pi\tau}{1+\tau}}$.
	\end{prop}
	\begin{proof}
		Let $H := \{y\in\R^d\::\: c_\tau(x_i,y)-\hat\theta_{K,i} = c_\tau(x_j,y)-\hat\theta_{K,j}\}$ be the bisector hyperplane of the two cells $\mathrm{Lag}_i(X,\hat\theta_K)$ and $\mathrm{Lag}_j(X,\hat\theta_K)$ that we write as $H=\{y\in\R^d\::\: \langle y,\ v\rangle=h\}$, where $v$ is the unit normal vector pointing from $x_i$ to $x_j$. The distance between the exact barycentres $\bar x_i$ and $\bar x_j$ is bounded from below by their 1-dimensional projection onto $v$
		\begin{equation*}
			\|\bar x_i - \bar x_j\| \geq (h - \langle \bar x_i,\ v \rangle) + (\langle \bar x_j,\ v \rangle - h).
		\end{equation*}
		The term $(h - \langle \bar x_i, v \rangle)$ represents the 1D distance from the centroid of cell $i$ to the boundary $H$. By Lemma \ref{lem:structure lemma}, the density of the measure $\tilde{\rho}_{K}$ restricted to the cell $\mathrm{Lag}_i(X,\hat\theta_K)$ is $Z_{X,\hat\theta_K}^{-1}A_i(X,\hat\theta_K) \pN_{X,i}$. Since $A_i(X,\hat\theta_K)\leq Z_{X,\hat\theta_K}$ (same lemma), the density inside the cell is bounded from above by the Gaussian density $\pn_{X,i}$.
		
		If we integrate this bounding density over an affine hyperplane $\{y\::\:\langle y,v\rangle=t\}$ orthogonal to $v$, we obtain the 1D marginal density along $v$ at $t$. Because $\pN_{X,i}$ is an isotropic Gaussian, its 1D marginal along any unit vector $v$ is a 1D Gaussian with variance $\sigma^2 = \frac{\tau}{1+\tau}$. The maximum value of this 1D marginal density occurs at its mean, yielding, for every $t\in\R$, an upper bound on the slice mass
		\begin{equation*}
			\int_{\mathrm{Lag}_i(X,\hat\theta_K) \cap \{\langle y,v\rangle=t\}} \frac{\d\tilde{\rho}_{K}}{\dy}(y) \mathcal{H}^{d-1}(\dy) \leq \int_{\{\langle y,v\rangle=t\}} \pn_{X,i}(y) \mathcal{H}^{d-1}(\dy) \leq \frac{1}{\sqrt{2\pi\sigma^2}}.
		\end{equation*}
		Let $Y$ follow the restriction of $\tilde\rho_K$ to $\mathrm{Lag}_i(X,\hat\theta_K)$, normalised by $p_i(X,\hat\theta_K)$, and consider the distribution of $h-\langle Y,v\rangle$.
		It is supported in $[0,\infty)$, since the cell lies on the side $\{\langle y,v\rangle\leq h\}$ of $H$.
		By the bound above, its density is at most $\frac{1}{p_i(X,\hat\theta_K)\sqrt{2\pi\sigma^2}}$.
		By the bathtub principle, among such distributions, the mean is smallest for the uniform distribution on $[0,p_i(X,\hat\theta_K)\sqrt{2\pi\sigma^2}]$, whose mean is $p_i(X,\hat\theta_K)\sqrt{\frac{\pi\sigma^2}{2}}$.
		Since the mean of $h-\langle Y,v\rangle$ is $h-\langle\bar x_i,v\rangle$, this yields
		\begin{equation*}
			h - \langle \bar x_i,\ v \rangle \geq  p_{i}(X,\hat\theta_K)\sqrt{\frac{\pi\sigma^2}{2}}.
		\end{equation*}
		Applying the exact same symmetric argument to the cell $\mathrm{Lag}_j(X,\hat\theta_K)$ gives $\langle \bar x_j, v \rangle - h \geq p_{j}(X,\hat\theta_K)\sqrt{\frac{\pi\sigma^2}{2}}$. Summing these two bounds gives the minimum separation
		\begin{equation*}
			\|\bar x_i - \bar x_j\| \geq \frac{1}{N}\sqrt{\frac{\pi\tau}{2(1+\tau)}} = \frac{1}{2N}\sqrt{\frac{2\pi\tau}{1+\tau}},
		\end{equation*}
		where we used Assumption \ref{ass:good event} and Proposition \ref{prop:good event} to bound $p_{i}(X,\hat\theta_K)+p_{j}(X,\hat\theta_K)\geq\frac1N$.
	\end{proof}
	
	In dimension one, the quantisation error is also smaller.
	On $\mathcal E_X$, each cell is an interval, on which $\tilde\rho_K$ is proportional to $\mathcal N(m_i,\sigma^2)$ (Lemma \ref{lem:structure lemma}).
	The variance of this restriction is at most $\sigma^2$ by the Brascamp--Lieb inequality \cite{brascamp-lieb76}, and at most a quarter of the squared length of the interval.
	Since the bounded cells lie between $\bar x_1$ and $\bar x_N$, which belong to $B(0,\rmax)$, summing over the cells gives
	\begin{equation*}
		\sum_{i=1}^N\int_{\mathrm{Lag}_i(X,\hat\theta_K)}\vert y-\bar x_i\vert^2\tilde\rho_K(\dy)\leq\frac{3}{2N}\left(\sigma\rmax+2\sigma^2\right).
	\end{equation*}
	Hence Proposition \ref{prop:FDE}, and the results below that use $\mathcal Q_N$, hold with $\mathcal Q_N$ replaced by this bound.
	For $R\leq R_\star$, it is at most $\frac{3}{2N}(\sqrt{2\ln{2N}}+2)$, independently of $\tau$, whereas $N\mathcal Q_N$ is of order $\tau^{-1}\ln{N}$ as $\tau\to0$.
	The orders in Theorem \ref{thm:budgets} are unchanged, because of the term $\rmax N^{-\frac{1}{2d}}$ of \eqref{eq:FDE}.
	
	For $d\geq2$, we do not know how to exclude strongly anisotropic cells, and we assume separation at the rate $N^{-\frac1d}$, which holds for $L^2$-optimal quantisers of measures with continuous positive density on a compact connected set \cite[Theorems 1--2]{gruber2004}.
	
	\subsection{Projected Monte Carlo error}\label{subsec:MC error}
	
	We shall now bound the Monte Carlo error term of \eqref{eq:triangular ineq}, that is, the distance between the uniform measure $\nu$ on the true barycentres $\bar x_i$ (Subsection \ref{subsec:quant error}) and its empirical counterpart $\hat\rho$ produced by the procedure $\mathpzc T$. Its Monte Carlo stage samples from the measure $q=\mathcal N(0,s^2 I_d)$ of Algorithm \ref{alg:T}, with $s^2=2\sigma^2+\frac{\rmax^2}{(1+\tau)^2}$, whose density is also denoted $q$. By completing the square and using $\|m_i\|\leq\frac{\rmax}{1+\tau}$, we have
	\begin{equation*}
		\forall i,\quad \sup_y \frac{\pn_{X,i}(y)}{q(y)}=\left(\frac{s}{\sigma}\right)^d\exp{\frac{\|m_i\|^2}{2(s^2-\sigma^2)}}\leq\sqrt{e}\left(2+\frac{\rmax^2}{\tau(1+\tau)}\right)^\frac{d}{2}.
	\end{equation*}
	Since $A_i(X,\theta)\leq Z_{X,\theta}$ (Lemma \ref{lem:structure lemma}), the ratio $\tilde\rho_{X,\theta}/q$ is bounded by the right-hand side above for all $\theta\in\R^N$. Let $M\geq 1$ and let $(Y_k)_{k=1}^M$ be i.i.d. random variables sampled from $q$, drawn independently of the SGD's sample history. We define
	\begin{equation*}
		v_q(y):=Z_{X,\hat\theta_K}^{-1} F_{\hat\theta_K}(y)\frac{\gamma(y)}{q(y)},
	\end{equation*}
	with $F_\theta$ as in Subsection \ref{subsec:SD}.
	By construction, $\mathbb E_q  [v_q(Y)\one_{\mathrm{Lag}_i(X,\hat\theta_K)}(Y)]=p_i(X,\hat\theta_K)$. The mass of the $i$-th Laguerre cell is then estimated by
	\begin{equation*}
		\hat p_i := \frac{1}{M}\sum_{k=1}^M v_q(Y_k)\one_{\mathrm{Lag}_i(X,\hat\theta_K)}(Y_k).
	\end{equation*}
	Let $U_i$ be the unnormalised barycentre of the $i$-th Laguerre cell
	\begin{equation*}
		U_i := \frac{1}{M}\sum_{k=1}^M Y_k v_q(Y_k) \one_{\mathrm{Lag}_i(X,\hat\theta_K)}(Y_k),
	\end{equation*}
	so that the estimated barycentre is
	\begin{equation*}
		\hat x_i := \left\vert \begin{array}{ll}
			\displaystyle \hat p_i^{-1} U_i & \text{if } \hat p_i>0, \\[7.5pt]
			\displaystyle x_i & \text{if } \hat p_i=0.
		\end{array}\right.
	\end{equation*}
	Finally, the procedure $\mathpzc T$ projects these estimators onto the invariant domain to yield $\mathpzc T(X)_i=\mathrm{proj}_{B(0,\rmax)}(\hat x_i)$ and forms the measure
	\begin{equation*}
		\hat\rho = \frac{1}{N}\sum_{i=1}^N \delta_{\mathpzc T(X)_i}.
	\end{equation*}
	
	The estimator $\hat x_i$ is invariant under the rescaling $v_q\mapsto Z_{X,\hat\theta_K}v_q$, which is the weight $w$ of Algorithm \ref{alg:T}, so that the algorithm never needs the normalising constant $Z_{X,\hat\theta_K}$.
	
	Before bounding the Monte Carlo error, we record the two following properties on $\mathcal{E}_X$ (Proposition \ref{prop:good event}). First, the normalised weight is uniformly bounded
	\begin{gather*}
		\forall y\in\R^d,\quad v_q(y)=\frac{\tilde\rho_{K}(y)}{q(y)}\leq V_N,\\
		V_N:=\min\left\{1;2\frac{e^{\frac18}(8\pi)^{\frac d2}}{\omega_d}\frac{(1+\tau)^d\sigma^d}{N\min\{\epsilon_N;\sqrt\tau\}^d}\right\}\sqrt{e}\left(2+\frac{\rmax^2}{\tau(1+\tau)}\right)^{\frac d2}.
	\end{gather*}
	Indeed, on $\mathrm{Lag}_i(X,\hat\theta_K)$, Lemma \ref{lem:structure lemma} gives $\tilde\rho_K=\frac{A_i(X,\hat\theta_K)}{Z_{X,\hat\theta_K}}\pn_{X,i}$ with $\frac{A_i(X,\hat\theta_K)}{Z_{X,\hat\theta_K}}\leq1$.
	Moreover, $\hat\theta_K$ is a convex combination of points of $\mathcal B$, so that $\hat\theta_K\in\mathcal B$, hence $A_i(X,\hat\theta_K)$ is at most the upper bound in \eqref{eq:useful quantities bis}, and $Z_{X,\hat\theta_K}\geq\frac12$ by Proposition \ref{prop:good event}.
	We conclude with the bound on $\pn_{X,i}/q$ above.
	
	Second, the weighted variances $\sigma_i^2:=\int_{\mathrm{Lag}_i(X,\hat\theta_K)} \|y-\bar x_i\|^2v_q(y)\tilde\rho_{K}(\dy)$ of the cells are finite, and their sum is controlled by the exact quantisation error:
	\begin{equation*}
		\sum_{i=1}^N\sigma_i^2\leq V_N\mathcal Q_N
	\end{equation*}
	on $\mathcal E_X$ (Assumption \ref{ass:good event}) and under the separation assumption \ref{ass:isotropic packing} (see the proof of Proposition \ref{prop:FDE} in Subsection \ref{subsec:quant error}).
	
	\begin{prop}\label{prop:MC Error}
		Let $\mathcal A$ be the $\sigma$-algebra generated by the samples of the projected SGD.
		On the good event $\mathcal E_X$ (Assumption \ref{ass:good event}) and under Assumption \ref{ass:isotropic packing}, for any sample size $M\geq 1$, the Monte Carlo error satisfies
		\begin{equation*}
			\mathbb E[W_2(\hat\rho,\nu)^2\vert\mathcal A]\leq\frac{16NV_N}{M}\mathcal Q_N +8\rmax^2\exp{-\frac{3M}{56V_NN}}.
		\end{equation*}
	\end{prop}
	\begin{proof}
		We start by bounding the Wasserstein distance using the identity coupling
		\begin{equation}\label{eq:MC W2 bound}
			\E{W_2(\hat\rho,\nu)^2\vert\mathcal A}\leq \frac{1}{N}\sum_{i=1}^N \E{\|\bar x_i- \mathpzc T(X)_i\|^2\vert\mathcal A}.
		\end{equation}
		Let $i\in[\![1,N]\!]$ be fixed and consider the event $\mathcal O_i :=\{\hat p_i \geq \frac{1}{2}p_i(X,\hat\theta_K)\}$, on which the mass of $\mathrm{Lag}_i(X,\hat\theta_K)$ is well approximated. We then have
		\begin{equation}\label{eq:total expectation}
			\E{\|\bar x_i-\mathpzc T(X)_i\|^2\vert\mathcal A} = \E{\|\bar x_i-\mathpzc T(X)_i\|^2\one_{\mathcal O_i}\vert\mathcal A}+\E{\|\bar x_i-\mathpzc T(X)_i\|^2\one_{\mathcal O_i^c}\vert\mathcal A}.
		\end{equation}
		On $\mathcal O_i$, since the projection step onto $B(0,\rmax)$ can only reduce the distance to the true barycentre $\bar x_i\in B(0,\rmax)$ (see Proposition \ref{prop:compactness}), we have $\|\bar x_i-\mathpzc T(X)_i\|\leq\|\bar x_i-\hat x_i\|$. We can then write
		\begin{equation*}
			\bar x_i-\hat x_i = \bar x_i-\frac{U_i}{\hat p_i}=\frac{\hat p_i \bar x_i-U_i}{\hat p_i},
		\end{equation*}
		so that
		\begin{equation*}
			\E{\|\bar x_i-\mathpzc T(X)_i\|^2\one_{\mathcal O_i}\vert\mathcal A} \leq \frac{4}{p_{i}(X,\hat\theta_K)^2}\E{\|\hat p_i \bar x_i-U_i\|^2\vert\mathcal A}.
		\end{equation*}
		Notice that
		\begin{equation*}
			\hat p_i \bar x_i-U_i = \frac{1}{M}\sum_{k=1}^M (\bar x_i-Y_k)v_q(Y_k)\one_{\mathrm{Lag}_i(X,\hat\theta_K)}(Y_k)
		\end{equation*}
		is the empirical average of i.i.d. random variables of mean zero (conditionally on $\mathcal A$). Therefore, the expectation of its squared norm is its variance divided by $M$:
		\begin{equation*}
			\E{\|\hat p_i \bar x_i-U_i\|^2\vert\mathcal A} = \frac{1}{M}\E{\| (\bar x_i-Y_1)v_q(Y_1)\one_{\mathrm{Lag}_i(X,\hat\theta_K)}(Y_1) \|^2\vert\mathcal A} = \frac{\sigma_i^2}{M}.
		\end{equation*}
		Summing this bound over all cells and using $p_{i}(X,\hat\theta_K)\geq\frac{1}{2N}$ (which holds on $\mathcal E_X$, by Assumption \ref{ass:good event}, and using Proposition \ref{prop:good event}), we obtain
		\begin{align}\label{eq:omega bound}
			\frac1N\sum_{i=1}^{N}\E{\|\bar x_i-\mathpzc T(X)_i\|^2\one_{\mathcal O_i}\vert\mathcal A}&\leq \frac1N\sum_{i=1}^{N}\frac{4\sigma_i^2}{p_{i}(X,\hat\theta_K)^2M} \notag \\
			&\leq \frac{16N}{M}\sum_{i=1}^{N}\sigma_i^2\leq\frac{16N}{M}V_N\mathcal Q_N.
		\end{align}
		
		By Assumption \ref{ass:good event}, Proposition \ref{prop:good event} and Proposition \ref{prop:compactness}, we have $\bar x_i\in B(0,\rmax)$ for all $i$.
		By construction, we also have $\mathpzc T(X)_i\in B(0,\rmax)$ for all $i$ (even when $\hat p_i=0$). Therefore, on $\mathcal O_i^c$,
		\begin{equation*}
			\|\bar x_i-\mathpzc T(X)_i\|^2\leq 4\rmax^2.
		\end{equation*}
				The variables $v_q(Y_k)\one_{\mathrm{Lag}_i(X,\hat\theta_K)}(Y_k)$ are i.i.d. conditionally on $\mathcal A$, take values in $[0,V_N]$, and have mean $p_i(X,\hat\theta_K)$ and variance at most $V_Np_i(X,\hat\theta_K)$.
		Since $\mathcal O_i^c\subset\{\vert\hat p_i-p_{i}(X,\hat\theta_K)\vert\geq\frac{1}{2}p_i(X,\hat\theta_K)\}$, Bernstein's inequality \cite[Theorem 2.10]{boucheron13} gives
		\begin{equation*}
			\mathbb P(\mathcal O_i^c\vert\mathcal A)\leq2\exp{-\frac{3Mp_i(X,\hat\theta_K)}{28V_N}},
		\end{equation*}
		and $p_i(X,\hat\theta_K)\geq\frac{1}{2N}$ yields
		\begin{align}\label{eq:omega c bound}
			\E{\|\bar x_i-\mathpzc T(X)_i\|^2\one_{\mathcal O_i^c}\vert\mathcal A} &\leq 4\rmax^2\mathbb P(\mathcal O_i^c\vert\mathcal A) \notag\\
			&\leq 8\rmax^2\exp{-\frac{3M}{56V_NN}}.
		\end{align}
		Plugging bounds \eqref{eq:omega bound} and \eqref{eq:omega c bound} back into \eqref{eq:total expectation} yields the result. 
	\end{proof}
	
	\begin{rem}\label{rem:separation maintenance}
		Proposition \ref{prop: a priori separation} separates the exact barycentres $\bar x_i$, whereas the next step uses their estimates $\mathpzc T(X)_i$.
		If each estimate lies within a quarter of the minimal separation of the exact barycentres, the estimates are separated by at least half of it.
		In dimension one, this gives Assumption \ref{ass:isotropic packing} for $\mathpzc T(X)$ with $C=\frac14\sqrt{\frac{2\pi\tau}{1+\tau}}$.
		Let $\tau\leq1$ and $\rmax=R_\star$.
		On $\mathcal E_X$ and conditionally on the samples of the projected SGD, the probability that some estimate lies farther than this quarter from its exact barycentre is at most of order $\frac{N^3\ln{N}}{\tau^2M}$, by the proof of Proposition \ref{prop:MC Error}, Chebyshev's inequality, a union bound over the cells and the bound on the variances of the cells given after Proposition \ref{prop: a priori separation}.
		This does not use Assumption \ref{ass:isotropic packing} for $X$.
	\end{rem}
	
	\begin{rem}\label{rem:MC from gamma}
		The barycentres can also be estimated from samples of $\gamma$, weighted by $\frac{\d\tilde\rho_{X,\hat\theta_K}}{\d\gamma}$.
		On $\mathcal E_X$, this weight is at most $\frac{2e^{\frac18}(8\pi)^{\frac d2}(1+\tau)^d}{\omega_dN\min\{\epsilon_N;\sqrt\tau\}^d}e^{\frac{\rmax^2}{2(1+\tau)}}$, since the factor $\sigma^d$ of \eqref{eq:useful quantities bis} cancels the factor $\sigma^{-d}$ of $\pn_{X,i}$, and Proposition \ref{prop:MC Error} holds with $V_N$ replaced by this bound.
		For $\rmax=R_\star$, the budget making the Monte Carlo term negligible then becomes $M\asymp N^{1+\frac1\tau}\ln{N}$, against $M\asymp N\ln{N}^{\frac{d+2}{2}}$ when sampling from $q$, and $M\asymp N^{1+\frac{\lambda}{1+\tau}}\ln{N}$ in the regime of Subsection \ref{subsec:gamma scale}.
	\end{rem}
	
	\subsection{Projected SGD error}\label{subsec:SGD error}
	
	We finally bound the SGD error appearing in the decomposition \eqref{eq:triangular ineq}: the Wasserstein distance between the exact JKO step $\tilde\rho_{X,\theta_X^\star}$ and its approximation $\tilde\rho_{K}$.
	Both measures are built on the same point cloud $X$ and differ only through their potentials.
	
	\begin{prop}\label{prop:SGDE}
		Define
		\begin{equation*}
			\mathcal M_4 :=\left(\frac{\rmax}{1+\tau}+\sqrt{\frac{\tau}{1+\tau}}\big[d(d+2)\big]^\frac14\right)^4.
		\end{equation*}
		Then,
		\begin{equation}\label{eq:SGDE}
			\E{W_2(\tilde\rho_{K},\tilde\rho_{X,\theta_X^\star})}\leq 2\left(\frac{4\mathcal M_4B^2}{c_{\mathrm{qg}}(K+1)}\right)^\frac14.
		\end{equation}
	\end{prop}
	\begin{proof}
		We start by bounding the $\mathrm{KL}$ divergence between the exact JKO step $\tilde\rho_{X,\theta_X^\star}$ and $\tilde\rho_{X,\theta}$, for any $\theta\in\R^N$.
		On $\mathrm{Lag}_i(X,\theta_X^\star)$, we have $-\theta^{\star,c_\tau}=\theta^\star_{X,i}-c_\tau(x_i,\cdot)$ and $-\theta^{c_\tau}\geq\theta_i-c_\tau(x_i,\cdot)$.
		Since $Z_{X,\theta_X^\star}=1$, it follows that, on this cell,
		\begin{equation*}
			\ln{\frac{\d\tilde\rho_{X,\theta_X^\star}}{\d\tilde\rho_{X,\theta}}}=\theta^{c_\tau}-\theta^{\star,c_\tau}+\ln{Z_{X,\theta}}\leq\theta^\star_{X,i}-\theta_i+\ln{Z_{X,\theta}}.
		\end{equation*}
		The cells of $\theta_X^\star$ all have mass $\frac1N$ under $\tilde\rho_{X,\theta_X^\star}$, by \eqref{eq:first_order_SD}. Integrating against $\tilde\rho_{X,\theta_X^\star}$ and using $\ln{x}\leq x-1$ therefore gives, for every $\theta$,
		\begin{equation*}
			\mathrm{KL}(\tilde\rho_{X,\theta_X^\star}\vert\tilde\rho_{X,\theta})\leq Z_{X,\theta}-1-\frac1N\sum_i (\theta_i-\theta_{X,i}^\star)=G_X^\tau(\theta)-G_X^\tau(\theta_X^\star).
		\end{equation*}
		
		Since $\|Y\|$, for $Y\sim\tilde\rho_{X,\theta}$, is stochastically dominated by $(1+\tau)^{-1}\rmax+\sigma\|Z\|$ (where $Z\sim\mathcal N(0,I_d)$, see the proof of Proposition \ref{prop:2nd moment tail} in Appendix \ref{app:gaussian}), Minkowski's inequality yields
		\begin{equation*}
			\int_{\R^d}\|y\|^4\tilde\rho_{X,\theta}(\dy)\leq \left(\frac{\rmax}{1+\tau}+\sqrt{\frac{\tau}{1+\tau}}\big[d(d+2)\big]^\frac14\right)^4=\mathcal M_4,
		\end{equation*}
		for every parameter $\theta\in\R^N$ (in particular it also holds for $\theta_X^\star$). Let $f^\star,f_\theta$ respectively denote the densities of $\tilde\rho_{X,\theta_X^\star}$ and $\tilde\rho_{X,\theta}$. The concavity inequality $-\ln{t}\geq 2(1-\sqrt t)$ integrated against $f^\star$ with $t=f_\theta/f^\star$ yields $\int(\sqrt{f^\star}-\sqrt{f_\theta})^2\dy\leq \mathrm{KL}(\tilde\rho_{X,\theta_X^\star}\vert\tilde\rho_{X,\theta})$. We also use the following general fact \cite[Theorem 6.15]{villani_old_new}: for all probability measures $\mu,\nu$ with finite second-order moment,
		\begin{equation*}
			W_2(\mu,\nu)^2\leq 2\int_{\R^d}\|y\|^2\vert\mu-\nu\vert(\dy).
		\end{equation*}
		Therefore, combining this with the Cauchy--Schwarz inequality gives
		\begin{align*}
			W_2(\tilde\rho_{X,\theta},\tilde\rho_{X,\theta_X^\star})^2 &\leq 2\int_{\R^d}\|y\|^2\vert f^\star-f_\theta\vert(y)\dy \\
			&\leq 2\left(\int\left(\sqrt{f^\star}-\sqrt{f_\theta}\right)^2\dy\right)^\frac12\left(\int\|y\|^4\left(\sqrt{f^\star(y)}+\sqrt{f_\theta(y)}\right)^2\dy\right)^\frac12 \\
			&\leq 4\sqrt{\mathcal M_4\,\mathrm{KL}(\tilde\rho_{X,\theta_X^\star}\vert\tilde\rho_{X,\theta})}\leq 4\sqrt{\mathcal M_4 \big(G_X^\tau(\theta)-G_X^\tau(\theta_X^\star)\big)}.
		\end{align*}
		We conclude by applying this bound to $\theta=\hat\theta_K$, using Jensen's inequality and Proposition \ref{prop:pSGD_conv_SD} to obtain \eqref{eq:SGDE}.
	\end{proof}
	
	Unlike Propositions \ref{prop:FDE} and \ref{prop:MC Error}, Proposition \ref{prop:SGDE} does not require the event $\mathcal E_X$.
	
	\subsection{The one-step error}\label{subsec:one step}
	
	We end this section by gathering the three bounds into a bound on the error made by our scheme to approximate the next JKO iterate.
	
	\begin{prop}\label{prop:one step error}
		Let $N\geq2$, $\tau>0$ and $R>0$, and let $X\in B(0,R)^N$ satisfy Assumption \ref{ass:isotropic packing} for some $C>0$. Let $\mu:=\frac1N\sum_{i=1}^N\delta_{x_i}$, let $\mathcal J_\tau\mu$ be the exact JKO step, and let $\hat\rho$ be the output of $\mathpzc T$ run with $K$ iterations of \eqref{eq:pSGD_SD}, with the step sizes of Proposition \ref{prop:pSGD_conv_SD}, and $M\geq1$ Monte Carlo samples. Let $\delta\in(0,1]$ and assume that $K$ satisfies \eqref{eq:K}. Then
		\begin{align}\label{eq:one step error}
			\E{W_2(\hat\rho,\mathcal J_\tau\mu)}&\leq\mathcal Q_N^\frac12+\rmax N^{-\frac{1}{2d}}+\left(\frac{16NV_N}{M}\mathcal Q_N+8\rmax^2\exp{-\frac{3M}{56V_NN}}\right)^{\frac12} \notag \\
			&\phantom{\leq}+2\left(\frac{4\mathcal M_4B^2}{c_{\mathrm{qg}}(K+1)}\right)^{\frac14}+\left(\rmax+\mathcal M_4^{\frac14}\right)\delta,
		\end{align}
		where $\rmax=\max\{R,R_\star\}$, $V_N$ is the constant of Subsection \ref{subsec:MC error}, and $\mathcal Q_N$ and $\mathcal M_4$ are the constants of Propositions \ref{prop:FDE} and \ref{prop:SGDE}.
	\end{prop}
	\begin{proof}
		Let $\mathcal A$ be the $\sigma$-algebra generated by the samples of the projected SGD, as in Proposition \ref{prop:MC Error}.
		Then $\hat\theta_K$, $\tilde\rho_K$ and $\mathcal E_X$ are $\mathcal A$-measurable.
		On $\mathcal E_X$, the measure $\nu$ of Proposition \ref{prop:FDE}, uniform over the exact $\tilde\rho_K$-barycentres $(\bar x_i)_i$ of the Laguerre cells $\mathrm{Lag}_i(X,\hat\theta_K)$ is $\mathcal A$-measurable as well.
		The Monte Carlo samples, however, are independent of $\mathcal A$. By the triangle inequality,
		\begin{equation}\label{eq:one step triangle}
			W_2(\hat\rho,\mathcal J_\tau\mu)\leq W_2(\hat\rho,\tilde\rho_K)\one_{\mathcal E_X} + W_2(\hat\rho,\tilde\rho_K)\one_{\mathcal E_X^c} + W_2(\tilde\rho_K,\mathcal J_\tau\mu).
		\end{equation}
		
		On $\mathcal E_X$, Assumption \ref{ass:good event} holds, and Assumption \ref{ass:isotropic packing} holds by hypothesis, hence the barycentres $(\bar x_i)_i$ are well defined (by Proposition \ref{prop:good event}) and Proposition \ref{prop:FDE} gives
		\begin{equation*}
			W_2(\nu,\tilde\rho_K)\leq \mathcal Q_N^\frac12 +\rmax N^{-\frac{1}{2d}}.
		\end{equation*}
		Since $\mathcal E_X\in\mathcal A$, Jensen's inequality and Proposition \ref{prop:MC Error} give
		\begin{align*}
			\E{W_2(\hat\rho,\nu)\one_{\mathcal E_X}} &= \E{\one_{\mathcal E_X}\E{W_2(\hat\rho,\nu)\vert\mathcal A}} \leq \E{\one_{\mathcal E_X}\E{W_2(\hat\rho,\nu)^2\vert\mathcal A}^\frac12} \\
			&\leq \left( \frac{16NV_N}{M}\mathcal Q_N+8\rmax^2\exp{-\frac{3M}{56NV_N}} \right)^\frac12.
		\end{align*}
		Therefore, using that $\mathbb P(\mathcal E_X)\leq 1$, we showed that
		\begin{equation*}
			\E{W_2(\hat\rho,\tilde\rho_K)\one_{\mathcal E_X}}\leq \mathcal Q_N^\frac12+\rmax N^{-\frac{1}{2d}}+\left(\frac{16NV_N}{M}\mathcal Q_N+8\rmax^2\exp{-\frac{3M}{56V_NN}}\right)^{\frac12}.
		\end{equation*}
		
		On $\mathcal E_X^c$, the barycentres $(\bar x_i)_i$ might be undefined due to empty cells. However, the support of $\hat\rho$ always lies in $B(0,\rmax)$ thanks to the projection step. Hence, we use the triangle inequality
		\begin{equation*}
			W_2(\hat\rho,\tilde\rho_K)\leq W_2(\hat\rho,\delta_0)+W_2(\delta_0,\tilde\rho_K).
		\end{equation*}
		The first term in the right-hand side above is bounded by $\rmax$. For the second term, the proof of Proposition \ref{prop:SGDE} shows that $\int\|y\|^4\tilde\rho_{X,\theta}\leq\mathcal M_4$, therefore using Jensen's inequality yields
		\begin{equation*}
			W_2(\delta_0,\tilde\rho_K)=\left(\int\|y\|^2\tilde\rho_K(\dy)\right)^\frac12\leq \mathcal M_4^\frac14.
		\end{equation*}
		Since $K$ satisfies \eqref{eq:K} by assumption, Proposition \ref{prop:good event} yields $\mathbb P(\mathcal E_X^c)\leq\delta$, which together with the above bounds gives
		\begin{equation*}
			\E{W_2(\hat\rho,\tilde\rho_K)\one_{\mathcal E_X^c}}\leq \left(\rmax+\mathcal M_4^{\frac14}\right)\delta.
		\end{equation*}
		
		Finally, Proposition \ref{prop:SGDE} gives
		\begin{equation*}
			\E{W_2(\tilde\rho_K,\mathcal J_\tau\mu)}\leq 2\left(\frac{4\mathcal M_4B^2}{c_{\mathrm{qg}}(K+1)}\right)^{\frac14}.
		\end{equation*}
		Taking the expectation in \eqref{eq:one step triangle} and plugging all the bounds derived above yields the result.
	\end{proof}
	
	With explicit budgets, the bound of Proposition \ref{prop:one step error} is of the following order.
	
	\begin{thm}[One-step error]\label{thm:budgets}
		Let $N\geq3$, $\tau\in(0,1]$ and $R>0$, and let $X\in B(0,R)^N$ satisfy Assumption \ref{ass:isotropic packing} for some $C>0$, with moreover $\epsilon_N\leq\sqrt\tau$. Let $\rmax=\max\{R;R_\star\}$, where $R_\star=\sqrt{\frac{2(1+\tau)}{\tau}\ln{2N}}$ is the radius of Proposition \ref{prop:compactness}, and $\lambda:=\frac{\rmax^2}{2\ln{N}}$. There exist constants $c_1,c_2>0$, depending only on $d$ and $C$, such that if
		\begin{gather*}
			K\geq c_1\max\{1;\tau^{\frac{d+1}{2}}N^{\frac1d}\}(1+\lambda)^d\ln{N}^{d+1}N^{3+\frac{5}{2d}}\qquad\text{and}\\
			M\geq c_1(1+\lambda)^{\frac d2}\ln{N}^{\frac d2}N\ln{N(1+\lambda)},
		\end{gather*}
		then $K$ satisfies \eqref{eq:K} with $\delta=N^{-\frac{1}{2d}}$, and the output $\hat\rho$ of $\mathpzc T$, run as in Proposition \ref{prop:one step error}, satisfies, with $\mu:=\frac1N\sum_{i=1}^N\delta_{x_i}$,
		\begin{equation*}
			\E{W_2(\hat\rho,\mathcal J_\tau\mu)}\leq c_2(1+\lambda)^{\frac{d+1}{4}}\ln{N}^{\frac{d+1}{4}}N^{-\frac{1}{2d}}.
		\end{equation*}
	\end{thm}
	\begin{proof}
		In this proof, $a\lesssim b$ means $a\leq cb$ for a constant $c$ depending only on $d$ and $C$. 
		Only in this proof, we write $L:=(1+2\lambda)\ln{N}=\ln{N}+\rmax^2$, so that $L\geq1+\rmax^2$ using $N\geq 3$, and $L\leq2(1+\lambda)\ln{N}$.
		Since $\tau\leq1$, we have $\sigma^2\leq\frac12$.
		Since moreover $\epsilon_N\leq\sqrt\tau$ and $N\epsilon_N^d\geq C^d$, the upper bound on the $A_i$ in \eqref{eq:useful quantities bis} is at most $\frac{e^{\frac18}(2\pi)^{\frac d2}4^d}{\omega_dC^d}\sigma^d$.
		
		\emph{Step 1: the constants.} The constant $C_2$ of Lemma \ref{lem:one domain to contain them all} satisfies $C_2\lesssim1+\rmax^2\leq L$, hence $\ln{NC_2}\lesssim L$ and $R_\Omega\lesssim\sqrt L$, so that
		\begin{equation*}
			\mathcal Q_N\lesssim L^{\frac{d+1}{2}}N^{-\frac1d}\qquad\text{and}\qquad\mathcal M_4\lesssim L^2.
		\end{equation*}
		The constant $V_N$ of Subsection \ref{subsec:MC error} satisfies
		\begin{equation*}
			V_N\leq\frac{2e^{\frac58}(2\pi)^{\frac d2}4^d}{\omega_dC^d}\sigma^d\left(2+\frac{\rmax^2}{\tau(1+\tau)}\right)^{\frac d2}\lesssim\sigma^d\left(2+\frac{\rmax^2}{\tau(1+\tau)}\right)^{\frac d2}=\left(2\sigma^2+\frac{\rmax^2}{(1+\tau)^2}\right)^{\frac d2}\leq L^{\frac d2}.
		\end{equation*}
		With $r=\frac{\rmax}{1+\tau}$, Corollary \ref{cor:B importance sampling} gives
		\begin{equation*}
			B^2\lesssim\frac1N+\sigma^{2d}\left(1+\frac r\sigma\right)^{2d}=\frac1N+(\sigma+r)^{2d}\lesssim L^d.
		\end{equation*}
		Finally, we bound the smoothness constant $L_+$ of Lemma \ref{lem:descent, stg cvxity, and quad growth}.
		Since $\sqrt{\tau(1+\tau)}=(1+\tau)\sigma\leq2\sigma$, $N\epsilon_N^d\geq C^d$ and $N\epsilon_N^{d+1}\geq C^{d+1}N^{-\frac1d}$, the same bound on the upper end of \eqref{eq:useful quantities bis} gives
		\begin{equation*}
			L_+\leq\max\left\{1;e^{\frac1N}\frac{e^{\frac18}(2\pi)^{\frac d2}4^d}{\omega_d}\left(\frac{\sigma^d}{C^d}+\frac{4d^{\frac14}\sigma^{d+1}}{C^{d+1}}N^{\frac1d}\right)\right\}.
		\end{equation*}
		Since $\sigma^2\leq\tau\leq1$ and $\ln{N}-1+\frac1N\geq\frac13\ln{N}$ for $N\geq3$, we obtain
		\begin{equation*}
			L_+\lesssim\max\{1;\tau^{\frac{d+1}{2}}N^{\frac1d}\}\qquad\text{and}\qquad\frac{1}{c_{\mathrm{qg}}}\leq3N\ln{N}.
		\end{equation*}
		
		\emph{Step 2: the condition on $K$.} With $\delta=N^{-\frac{1}{2d}}$, the bounds of Step 1 give
		\begin{equation*}
			\frac{512L_+B^2N^{2(1+\frac1d)}}{c_{\mathrm{qg}}\delta}\lesssim\underbrace{\max\{1;\tau^{\frac{d+1}{2}}N^{\frac1d}\}}_{L_+}\cdot\underbrace{L^d}_{B^2}\cdot N^{2+\frac2d}\cdot\underbrace{N\ln{N}}_{c_{\mathrm{qg}}^{-1}}\cdot\underbrace{N^{\frac{1}{2d}}}_{\delta^{-1}},
		\end{equation*}
		and the right-hand side is at most a constant times $\max\{1;\tau^{\frac{d+1}{2}}N^{\frac1d}\}(1+\lambda)^d\ln{N}^{d+1}N^{3+\frac{5}{2d}}$.
		Hence the first condition of the theorem implies \eqref{eq:K} for $c_1$ large enough, and Proposition \ref{prop:one step error} applies.
		
		\emph{Step 3: the condition on $M$.} The Monte Carlo term of \eqref{eq:one step error} is at most $(\mathcal Q_N+N^{-\frac1d})^{\frac12}$ as soon as
		\begin{equation*}
			M\geq16NV_N\qquad\text{and}\qquad M\geq\frac{56}{3}V_NN\ln{8\rmax^2N^{\frac1d}},
		\end{equation*}
		since the first condition bounds the first term under the square root by $\mathcal Q_N$, and the second one bounds the second term by $N^{-\frac1d}$. Since $V_N\lesssim L^{\frac d2}$ and $\ln{8\rmax^2N^{\frac1d}}\leq\ln{8LN}\lesssim\ln{N(1+\lambda)}$, both conditions hold as soon as $M\gtrsim L^{\frac d2}N\ln{N(1+\lambda)}$.
		Since $L\leq2(1+\lambda)\ln{N}$, this is implied by the second condition of the theorem for $c_1$ large enough.
		
		\emph{Step 4: the bound.} By Step 2, $\frac{4B^2}{c_{\mathrm{qg}}(K+1)}\lesssim\frac{L^dN\ln{N}}{K}\lesssim N^{-2}$. Together with Steps 1 and 3, the five terms of \eqref{eq:one step error} satisfy
		\begin{equation*}
			\begin{gathered}
				\mathcal Q_N^{\frac12}\lesssim L^{\frac{d+1}{4}}N^{-\frac{1}{2d}},\quad \left(\frac{16NV_N}{M}\mathcal Q_N+8\rmax^2e^{-\frac{3M}{56V_NN}}\right)^{\frac12}\lesssim L^{\frac{d+1}{4}}N^{-\frac{1}{2d}},\\
				\rmax N^{-\frac{1}{2d}}\leq L^{\frac12}N^{-\frac{1}{2d}},\quad 2\big(\frac{4\mathcal M_4B^2}{c_{\mathrm{qg}}(K+1)}\big)^{\frac14}\lesssim L^{\frac12}N^{-\frac12},\quad (\rmax+\mathcal M_4^{\frac14})\delta\lesssim L^{\frac12}N^{-\frac{1}{2d}}.
			\end{gathered}
		\end{equation*}
		Since $L\geq1$, $d\geq1$ and $N^{-\frac12}\leq N^{-\frac1{2d}}$, each of them is at most a constant times $L^{\frac{d+1}{4}}N^{-\frac{1}{2d}}\lesssim(1+\lambda)^{\frac{d+1}{4}}\ln{N}^{\frac{d+1}{4}}N^{-\frac{1}{2d}}$, which gives the bound.
	\end{proof}
	
	\begin{rem}\label{rem:budgets}
		Apart from the factor $\max\{1;\tau^{\frac{d+1}{2}}N^{\frac1d}\}$ of the budget on $K$, which comes from $L_+$ and is at most $N^{\frac1d}$, Theorem \ref{thm:budgets} depends on $\tau$ only through $\lambda$.
		For $N$ large, $\rmax=R_\star$ and $\lambda$ is of order $\frac1\tau$, so that the budgets and the bound are polynomial in $\frac1\tau$.
		This comes from the radius $R_\star$ of the projection, which is the worst case of a single step (Proposition \ref{prop:compactness}).
		In the regime of Subsection \ref{subsec:gamma scale}, with the sampler of that subsection, the proof of Theorem \ref{thm:budgets} holds with $\lambda$ replaced by a constant depending only on the $\lambda$ of that subsection, and, for $\tau\leq1$, the budgets and the bound contain no negative power of $\tau$.
		
		The binding constraint on $K$ is \eqref{eq:K}, which ensures the good event $\mathcal E_X$.
		The SGD term of \eqref{eq:one step error} is already of the order of the bound for $K\gtrsim(1+\lambda)\ln{N}^2N^{1+\frac2d}$, smaller by a factor at least $N^{2+\frac{1}{2d}}$.
		The threshold \eqref{eq:K} comes from Markov's inequality in the proof of Proposition \ref{prop:good event}, which makes it affine in $\frac1\delta$.
		With samples from $\gamma$, that is, $s=1$, the bound $B_1^2$ carries the factor $(2N)^{\frac{2}{\tau(2+\tau)}}$ at $\rmax=R_\star$, which adds $\frac{2}{\tau(2+\tau)}$ to the exponent of $N$ in the budget on $K$. In the regime of Subsection \ref{subsec:gamma scale}, this addition is at most $\lambda$.
	\end{rem}
	
	\section{Convergence to the Fokker--Planck flow}\label{sec:multi step}
	
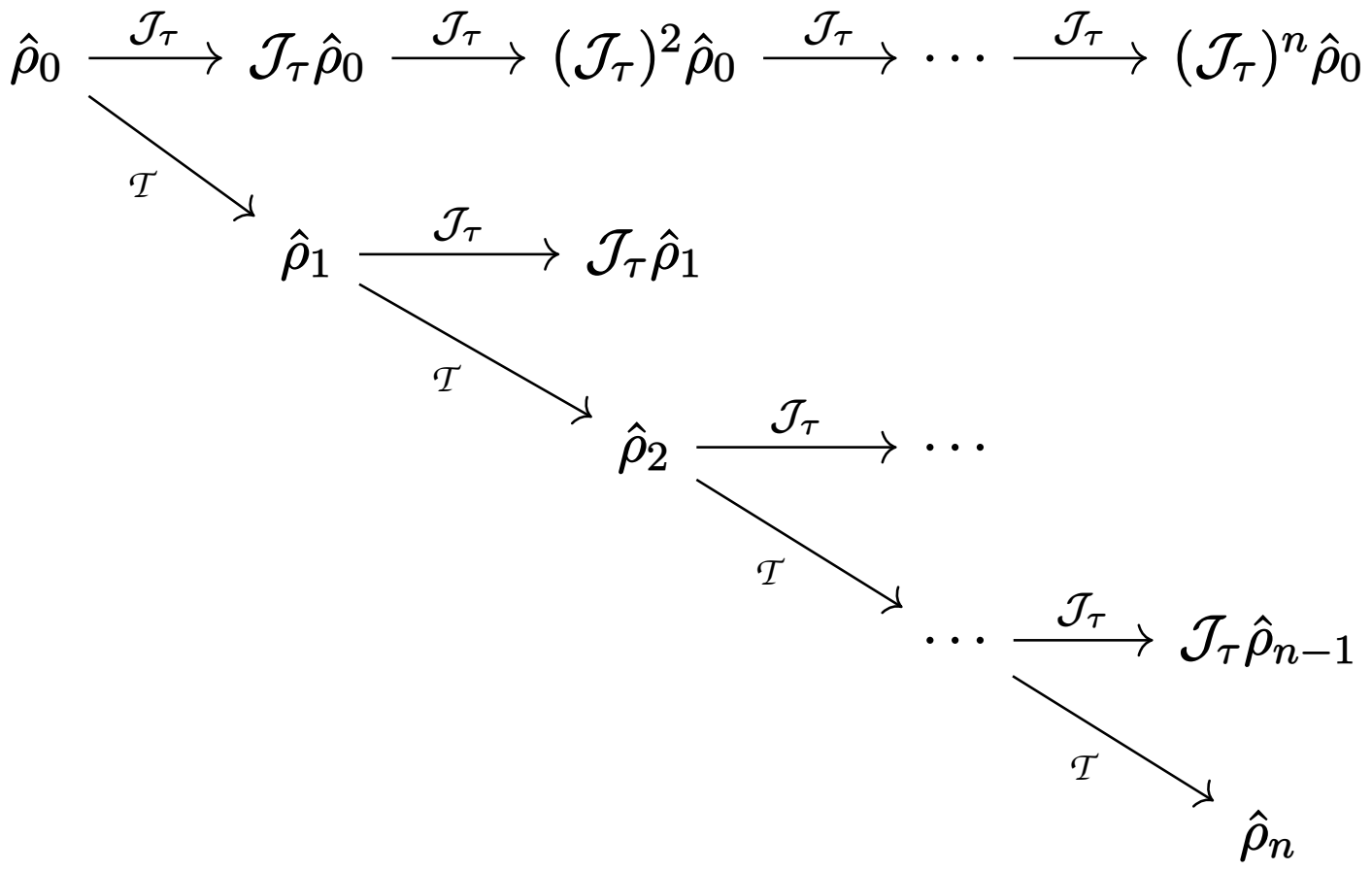
\begin{figure}[ht]
		\begin{tikzcd}
			\hat\rho_0 \arrow[r, "\mathcal J_\tau"] \arrow[rd, "\mathpzc{T}"'] & \mathcal J_\tau\hat\rho_0 \arrow[r, "\mathcal J_\tau"]                           & (\mathcal J_\tau)^2\hat\rho_0 \arrow[r, "\mathcal J_\tau"]                           & \cdots \arrow[r, "\mathcal J_\tau"]                            & (\mathcal J_\tau)^n\hat\rho_0       \\
			& \hat\rho_1 \arrow[rd, "\mathpzc{T}"'] \arrow[r, "\mathcal J_\tau"] & \mathcal J_\tau\hat\rho_1                                               &                                                             &                   \\
			&                                                                 & \hat\rho_2 \arrow[rd, "\mathpzc{T}"'] \arrow[r, "\mathcal J_\tau"] & \cdots                                                      &                   \\
			&                                                                 &                                                                 & \cdots \arrow[rd, "\mathpzc{T}"'] \arrow[r, "\mathcal J_\tau"] & \mathcal J_\tau\hat\rho_{n-1} \\
			&                                                                 &                                                                 &                                                             & \hat\rho_n       
		\end{tikzcd}
		\caption{Iterations of the scheme $\mathpzc{T}$ to approximate the Fokker--Planck flow.}
		\label{fig:procedure}
	\end{figure}

	In this section, we iterate the procedure $\mathpzc T$ to approximate successive JKO steps.
	In the rest of the paper, the initial condition is $\hat\rho_0$, and its exact JKO iterates are $(\mathcal J_\tau)^n\hat\rho_0$.
	The output of the scheme after $n$ steps is $\hat\rho_n:=\mathpzc T^n\hat\rho_0$, supported on the point cloud $\hat X^{(n)}$.
	At step $n$, the projected SGD runs $K_n$ iterations and returns the potential $\hat\theta_{K_n}$ and the measure $\tilde\rho_{K_n}$, which approximates $\mathcal J_\tau\hat\rho_{n-1}$ (Figure \ref{fig:procedure}).
	
	Throughout, we will denote by $\mathcal F_n$ the filtration generated by the algorithm up to time $n$:
	\begin{equation*}
		\mathcal F_n:=\sigma\left(\hat\rho_0,\text{SGD and Monte Carlo samples for all steps }1,\dots, n\right).
	\end{equation*}
	The point cloud $\hat X^{(n-1)}$, hence the semi-dual functional $G^\tau_{\hat X^{(n-1)}}$ of step $n$ and its minimiser, are $\mathcal F_{n-1}$-measurable.
	The samples drawn during step $n$, both for the stochastic gradients and for Monte Carlo, are independent of $\mathcal F_{n-1}$.
	Consequently, all expectations and high-probability events concerning the $n$-th iteration are to be understood conditionally on $\mathcal F_{n-1}$.
	Within step $n$, the parameter $\hat\theta_{K_n}$ is measurable with respect to $\sigma(\mathcal F_{n-1},\text{SGD}_n)$, whereas the Monte Carlo samples of step $n$ are independent of this $\sigma$-algebra, which plays the role of $\mathcal A$ in Proposition \ref{prop:MC Error}.
	
	Let $C>0$, $\delta\in(0,1]$ and $M\geq 1$ be fixed. Throughout this section, we assume the following.
	\begin{enumerate}[label={(\bfseries S)}]
		\item\label{ass:standing} For every step $n\geq 1$, the point cloud $\hat X^{(n-1)}$ satisfies Assumption \ref{ass:isotropic packing} with constant $C$, except on an event of probability at most $\delta$:
		\begin{equation*}
			\mathbb P\Big(\min_{i\neq j}\|\hat X^{(n-1)}_i-\hat X^{(n-1)}_j\|<CN^{-\frac1d}\Big)\leq\delta.
		\end{equation*}
		Outside this event, the budget $K_n$ satisfies \eqref{eq:K} for $\hat X^{(n-1)}$.
	\end{enumerate}
	Assumption \ref{ass:standing} lets the separation fail at each step with probability $\delta$, as \eqref{eq:K} already lets the good event of Proposition \ref{prop:good event} fail.
	With the budgets of Theorem \ref{thm:budgets}, $\delta=N^{-\frac{1}{2d}}$, and the orders given below take $C$ independent of $N$ and $\tau$.
	Assumptions of this kind are usual for Lloyd-type and Lagrangian schemes, where they bear on exact, deterministic objects: the separation of the cloud from which a Lloyd step starts \cite[Theorem 3 and Corollary 4]{merigot21}, or the quantisation error of the barycentres of the Laguerre cells along an exact Lagrangian scheme \cite[Theorems 2.1 and 3.1]{lmss2020}.
	Here, the clouds are made of Monte Carlo estimates of barycentres, which are random, and the assumption bears on their law.
	We do not prove it.
	From any cloud, on the good event, one step separates the exact barycentres at the scale $N^{-1}$ (Proposition \ref{prop: a priori separation}), which is $N^{-\frac1d}$ when $d=1$.
	In the experiments of Subsection \ref{subsec:num separation}, the minimal distance, normalised by $N^{-\frac1d}$, grows along the first steps, even from independent samples of $\gamma$, and then stays between $1$ and $2.3$.
	
	\subsection{The one-step error along the iterations}\label{subsec:iterated one step}
	
	The constants $B$, $L_+$ and $V_N$ depend on the point cloud, and we replace them by bounds holding for every cloud in $B(0,\rmax)^N$ satisfying Assumption \ref{ass:isotropic packing}.
	The upper bound on the $A_i$ in \eqref{eq:useful quantities bis} is non-increasing in $\epsilon_N$, and so are the bound of Corollary \ref{cor:B importance sampling}, $L_+$ and $V_N$.
	Every such cloud therefore satisfies these bounds with $\epsilon_N$ replaced by $CN^{-\frac1d}$.
	When $CN^{-\frac1d}\leq\sqrt\tau\leq1$, the upper bound in \eqref{eq:useful quantities bis} is then at most $\frac{e^{\frac18}(2\pi)^{\frac d2}4^d}{\omega_dC^d}\sigma^d$, with a factor in front of $\sigma^d$ independent of $N$ and $\tau$.
	With $r=\frac{\rmax}{1+\tau}$, let $\bar B^2$ be the right-hand side of Corollary \ref{cor:B importance sampling} with $\epsilon_N$ replaced by $CN^{-\frac1d}$, so that $B^2\leq\bar B^2$.
	We bound $L_+$ and $V_N$ in the same way, so that the budget condition \eqref{eq:K} holds for every such cloud as soon as it holds with these bounds.
	For $K\geq 1$, let $\bar\eta(K,\delta)$ denote the right-hand side of \eqref{eq:one step error}, with $B$ and $V_N$ replaced by these bounds, and with its last term doubled:
	\begin{align}\label{eq:bar eta}
		\bar\eta(K,\delta):=\ &\mathcal Q_N^\frac12+\rmax N^{-\frac{1}{2d}}+\left(\frac{16NV_N}{M}\mathcal Q_N+8\rmax^2\exp{-\frac{3M}{56V_NN}}\right)^{\frac12} \notag \\
		&+2\left(\frac{4\mathcal M_4\bar B^2}{c_{\mathrm{qg}}(K+1)}\right)^{\frac14}+2\left(\rmax+\mathcal M_4^{\frac14}\right)\delta,
	\end{align}
	where $V_N$ now denotes its bound.
	The factor $2$ in the last term accounts for two failures, each of probability at most $\delta$: that of the good event $\mathcal E_X$, and that of the separation in Assumption \ref{ass:standing}.
	Finally, write
	\begin{equation*}
		\eta_n:=W_2(\hat\rho_n,\mathcal J_\tau\hat\rho_{n-1})
	\end{equation*}
	for the error committed at step $n$.
	
	\begin{cor}\label{cor:iterated one step}
		Let $K\geq 1$ and assume that for all $n\geq 1$, $K_n\geq K$.
		Then, for every $n\geq1$,
		\begin{equation*}
			\E{\eta_n}\leq\bar\eta(K,\delta).
		\end{equation*}
	\end{cor}
	\begin{proof}
		Conditionally on $\mathcal F_{n-1}$, the cloud $\hat X^{(n-1)}$ is fixed and the samples drawn at step $n$ are independent of $\mathcal F_{n-1}$.
		Consider first the event on which $\hat X^{(n-1)}$ satisfies Assumption \ref{ass:isotropic packing} with constant $C$, which is $\mathcal F_{n-1}$-measurable.
		On this event, $K_n$ satisfies \eqref{eq:K} by Assumption \ref{ass:standing}, and $B(\hat X^{(n-1)})\leq\bar B$.
		Since $K_n\geq K$, the optimisation bound $\frac{4B^2}{c_{\mathrm{qg}}(K_n+1)}$ of Proposition \ref{prop:pSGD_conv_SD} is then at most $\frac{4\bar B^2}{c_{\mathrm{qg}}(K+1)}$.
		Since moreover $V_N$ is at most its bound in \eqref{eq:bar eta}, which holds for every such cloud, Proposition \ref{prop:one step error} gives, on this event,
		\begin{equation*}
			\E{\eta_n\vert\mathcal F_{n-1}}\leq\bar\eta(K,\delta)-\left(\rmax+\mathcal M_4^{\frac14}\right)\delta.
		\end{equation*}
		On the complement, the argument used on $\mathcal E_X^c$ in the proof of Proposition \ref{prop:one step error}, with the exact step $\mathcal J_\tau\hat\rho_{n-1}$ in place of $\tilde\rho_K$, gives $\eta_n\leq\rmax+\mathcal M_4^{\frac14}$.
		This argument uses neither Assumption \ref{ass:isotropic packing} nor the event $\mathcal E_X$, only the projection onto $B(0,\rmax)$ and the bound $\int\|y\|^4\tilde\rho_{X,\theta}(\dy)\leq\mathcal M_4$ of the proof of Proposition \ref{prop:SGDE}, which holds for every $\theta$ and every cloud $X$ in $B(0,\rmax)^N$, hence for $\mathcal J_\tau\hat\rho_{n-1}=\tilde\rho_{X,\theta_X^\star}$ with $X=\hat X^{(n-1)}$.
		Since the complement has probability at most $\delta$ by Assumption \ref{ass:standing}, taking expectations gives the result.
	\end{proof}
	
	\subsection{Convergence to the flow of the Fokker--Planck equation}\label{subsec:flow tracking}
	
	Let $\varrho_0\in\pSpace$ with $\mathrm{KL}(\varrho_0\vert\vert\gamma)<+\infty$, and let $(\varrho_t)_{t\geq 0}$ be the Wasserstein gradient flow of $\mathcal E$ started at $\varrho_0$, which is the weak solution of \eqref{eq:FPE}.
	We write $\bar\varrho_n:=(\mathcal J_\tau)^n\varrho_0$ for the exact JKO iterates started at $\varrho_0$.
	
	Since $\mathcal E$ is $1$-convex along generalised geodesics, the JKO map satisfies the discrete Evolution Variational Inequality (EVI) \cite[Theorem 4.1.2]{ambrosio-gigli-savare}: for every $u\in\pSpace$ and every $v$ with $\mathcal E(v)<+\infty$,
	\begin{equation}\label{eq:EVI}
		(1+\tau)W_2(\mathcal J_\tau u,v)^2\leq W_2(u,v)^2-W_2(u,\mathcal J_\tau u)^2+2\tau\left[\mathcal E(v)-\mathcal E(\mathcal J_\tau u)\right].
	\end{equation}
	
	Whether $\mathcal J_\tau$ is a contraction in $W_2$ for $d\geq 2$ was an open question \cite{carlen-craig13,muratori-savare18}, which a recent preprint answers for $\mathcal E$ (Remark \ref{rem:two-point contraction}); the proofs below do not use it.
	Applying \eqref{eq:EVI} twice gives instead the following two-point estimate, in which the energy decrease of one of the two measures plays the role of a remainder.
	Baradat and Cherf state and prove it \cite[Theorem 3.1]{baradat-cherf26}, and attribute it to Ambrosio, Gigli and Savaré \cite{ambrosio-gigli-savare}.
	We recall the proof in our notation.
	Related almost contraction inequalities are \cite[Lemma 4.2.4]{ambrosio-gigli-savare} and \cite[Theorem 1.3]{carlen-craig13}.
	\begin{lem}\label{lem:doubled EVI}
		For every $\mu,\nu\in\pSpace$ with $\mathcal E(\mu)<+\infty$,
		\begin{equation}\label{eq:doubled EVI}
			(1+\tau)^2W_2(\mathcal J_\tau\mu,\mathcal J_\tau\nu)^2\leq W_2(\mu,\nu)^2+2\tau(1+\tau)\left[\mathcal E(\mu)-\mathcal E(\mathcal J_\tau\mu)\right].
		\end{equation}
	\end{lem}
	\begin{proof}
		Apply \eqref{eq:EVI} twice: once with $u=\nu$ and $v=\mu$ (legitimate since $\mathcal E(\mu)<+\infty$), and once with $u=\mu$ and $v=\mathcal J_\tau\nu$ (legitimate since $\mathcal J_\tau\nu$ has finite energy). This gives
		\begin{align*}
			(1+\tau)W_2(\mathcal J_\tau\nu,\mu)^2&\leq W_2(\mu,\nu)^2-W_2(\nu,\mathcal J_\tau\nu)^2+2\tau\left[\mathcal E(\mu)-\mathcal E(\mathcal J_\tau\nu)\right], \\
			(1+\tau)W_2(\mathcal J_\tau\mu,\mathcal J_\tau\nu)^2&\leq W_2(\mu,\mathcal J_\tau\nu)^2-W_2(\mu,\mathcal J_\tau\mu)^2+2\tau\left[\mathcal E(\mathcal J_\tau\nu)-\mathcal E(\mathcal J_\tau\mu)\right].
		\end{align*}
		Summing the two inequalities, the energy of $\mathcal J_\tau\nu$ cancels, and dropping $-W_2(\mu,\mathcal J_\tau\mu)^2\leq0$ yields
		\begin{equation*}
			(1+\tau)W_2(\mathcal J_\tau\mu,\mathcal J_\tau\nu)^2+\tau W_2(\mu,\mathcal J_\tau\nu)^2+W_2(\nu,\mathcal J_\tau\nu)^2\leq W_2(\mu,\nu)^2+2\tau\left[\mathcal E(\mu)-\mathcal E(\mathcal J_\tau\mu)\right].
		\end{equation*}
		By the triangle inequality and the inequality $(x+y)^2\leq(1+\tau)x^2+\frac{1+\tau}{\tau}y^2$, we have $\frac{\tau}{1+\tau}W_2(\mu,\nu)^2\leq\tau W_2(\mu,\mathcal J_\tau\nu)^2+W_2(\nu,\mathcal J_\tau\nu)^2$.
		Inserting this bound and multiplying by $1+\tau$ gives \eqref{eq:doubled EVI}.
	\end{proof}
	
	Since $\gamma$ minimises $\mathcal E$, it is a fixed point of $\mathcal J_\tau$, and Lemma \ref{lem:doubled EVI} with $\mu=\gamma$ gives a contraction towards the equilibrium, which is also \cite[Lemma 3.19]{dimarino-farinelli-naldi26} with one of the two measures equal to $\gamma$.
	\begin{lem}\label{lem:fixed point contraction}
		For every $\mu\in\pSpace$ and every $\tau>0$,
		\begin{equation*}
			W_2(\mathcal J_\tau\mu,\gamma)\leq(1+\tau)^{-1}W_2(\mu,\gamma).
		\end{equation*}
	\end{lem}
	\begin{proof}
		Apply Lemma \ref{lem:doubled EVI} with $\gamma$ in place of $\mu$ and $\mu$ in place of $\nu$, and use $\mathcal J_\tau\gamma=\gamma$.
	\end{proof}
	
	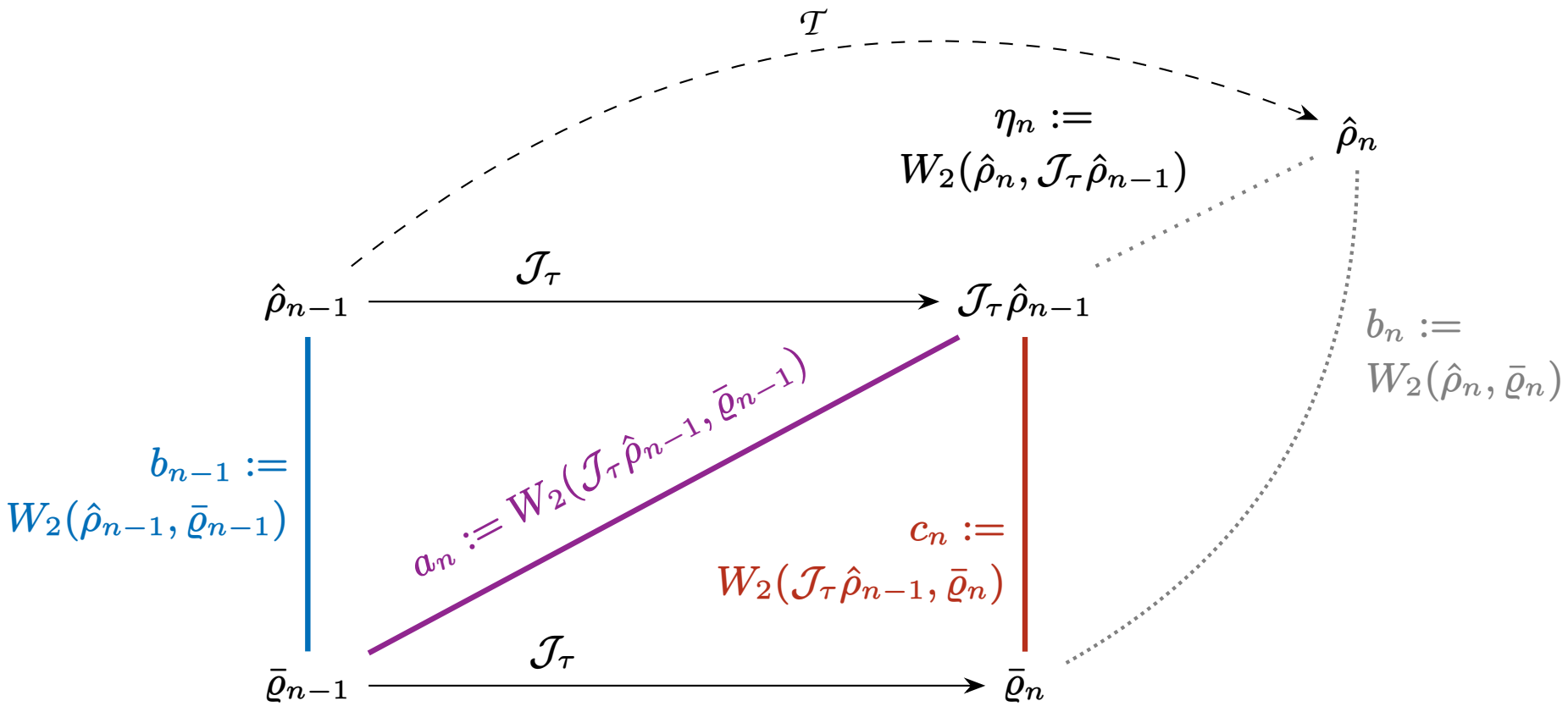
\begin{figure}[ht]
		\centering
		\begin{tikzpicture}[font=\footnotesize,>=Stealth]
			\node (u) at (0,3) {$\hat\rho_{n-1}$};
			\node (rt) at (5.6,3) {$\mathcal J_\tau\hat\rho_{n-1}$};
			\node (rh) at (8.2,4.3) {$\hat\rho_n$};
			\node (v) at (0,0) {$\bar\varrho_{n-1}$};
			\node (vn) at (5.6,0) {$\bar\varrho_n$};
			\draw[->] (u)--(rt) node[pos=0.3,above] {$\mathcal J_\tau$};
			\draw[->] (v)--(vn) node[pos=0.3,above] {$\mathcal J_\tau$};
			\draw[->,dashed] (u) to[bend left=30] node[midway,above] {$\mathpzc T$} (rh);
			\draw[gray,dotted,thick] (rt)--(rh) node[midway,above left,black,align=center] {$\eta_n:=$\\ $W_2(\hat\rho_n,\mathcal J_\tau\hat\rho_{n-1})$};
			\draw[NavyBlue,very thick] (u)--(v) node[midway,left,align=right] {$b_{n-1}:=$\\ $W_2(\hat\rho_{n-1},\bar\varrho_{n-1})$};
			\draw[Plum,very thick] (rt)--(v) node[pos=0.55,sloped,above=3pt] {$a_n:=W_2(\mathcal J_\tau\hat\rho_{n-1},\bar\varrho_{n-1})$};
			\draw[BrickRed,very thick] (rt)--(vn) node[pos=0.72,left,align=right] {$c_n:=$\\ $W_2(\mathcal J_\tau\hat\rho_{n-1},\bar\varrho_n)$};
			\draw[gray,thick,densely dotted] (rh) to[bend left=30] node[pos=0.3,right=4pt,align=left] {$b_n:=$\\ $W_2(\hat\rho_n,\bar\varrho_n)$} (vn);
		\end{tikzpicture}
		\caption{Lemma \ref{lem:doubled EVI} with $\mu=\bar\varrho_{n-1}$ and $\nu=\hat\rho_{n-1}$: the discrete EVI is applied twice through the intermediate distance $a_n$, first from the computed side (blue), then from the exact side (red). The energy of $\mathcal J_\tau\hat\rho_{n-1}$ cancels in the sum, and the remainders $\tau a_n^2$ and $W_2(\hat\rho_{n-1},\mathcal J_\tau\hat\rho_{n-1})^2$ bound $\frac{\tau}{1+\tau}b_{n-1}^2$ through the triangle they form with $b_{n-1}$.}
		\label{fig:doubled EVI}
	\end{figure}
	
	\begin{thm}\label{thm:flow tracking}
		Let $N\geq3$ and $\tau\in(0,1]$ with $CN^{-\frac1d}\leq\sqrt\tau$, let $\hat\rho_0$ be the uniform measure on a cloud in $B(0,R)^N$, for some $R>0$, and let $\delta=N^{-\frac{1}{2d}}$.
		Let $M$ and $K$ satisfy the budget conditions of Theorem \ref{thm:budgets}, and assume that $K_n\geq K$ for all $n\geq1$.
		Under Assumption \ref{ass:standing}, there exists a constant $c>0$, depending only on $d$, $C$ and $R$, such that for every $n\geq0$,
		\begin{equation*}
			\E{W_2(\hat\rho_n,\varrho_{n\tau})}\leq (1+\tau)^{-n}W_2(\hat\rho_0,\varrho_0)+6\sqrt{\tau\mathrm{KL}(\varrho_0\vert\vert\gamma)}+c\,\tau^{-1-\frac{d+1}{4}}\ln{N}^{\frac{d+1}{4}}N^{-\frac{1}{2d}},
		\end{equation*}
		where $(\varrho_t)_{t\geq0}$ solves \eqref{eq:FPE} with $\mathrm{KL}(\varrho_0\vert\vert\gamma)<+\infty$.
	\end{thm}
	\begin{proof}
		Let $b_n:=W_2(\hat\rho_n,\bar\varrho_n)$, $c_n:=W_2(\mathcal J_\tau\hat\rho_{n-1},\bar\varrho_n)$ and $s_n:=2\tau\left[\mathcal E(\bar\varrho_{n-1})-\mathcal E(\bar\varrho_n)\right]$, which is non-negative since the JKO iterates are energy-decreasing.
		By the triangle inequality and Lemma \ref{lem:doubled EVI} with $\mu=\bar\varrho_{n-1}$ and $\nu=\hat\rho_{n-1}$ (Figure \ref{fig:doubled EVI}), we have, almost surely,
		\begin{equation*}
			b_n \leq \eta_n+c_n,\qquad\text{and}\qquad c_n\leq(1+\tau)^{-1}\sqrt{b_{n-1}^2+(1+\tau)s_n},
		\end{equation*}
		where we recall that $\eta_n=W_2(\hat\rho_n,\mathcal J_\tau\hat\rho_{n-1})$.
		We show by induction that, almost surely, for every $n\geq 0$,
		\begin{equation}\label{eq:pathwise flow tracking}
			b_n\leq\sum_{k=1}^n(1+\tau)^{k-n}\eta_k+Y_n,\qquad Y_n:=\left((1+\tau)^{-2n}b_0^2+\sum_{k=1}^n(1+\tau)^{2(k-n)-1}s_k\right)^\frac12.
		\end{equation}
		It holds at $n=0$.
		If it holds at rank $n-1$, then the monotonicity of $x\mapsto\sqrt{x^2+(1+\tau)s_n}$ on $\R_+$ and the inequality $\sqrt{(u+v)^2+w}\leq u+\sqrt{v^2+w}$, valid for $u,v,w\geq0$, give
		\begin{equation*}
			\sqrt{b_{n-1}^2+(1+\tau)s_n}\leq\sum_{k=1}^{n-1}(1+\tau)^{k-n+1}\eta_k+\sqrt{Y_{n-1}^2+(1+\tau)s_n}.
		\end{equation*}
		Since $(1+\tau)^{-1}\sqrt{Y_{n-1}^2+(1+\tau)s_n}=Y_n$, equation \eqref{eq:pathwise flow tracking} holds at rank $n$.
		
		Since $\sum_{k\geq1}s_k\leq2\tau\left[\mathcal E(\varrho_0)-\mathcal E(\gamma)\right]=2\tau\mathrm{KL}(\varrho_0\vert\vert\gamma)$ by telescoping, we have $Y_n\leq(1+\tau)^{-n}b_0+\sqrt{\frac{2\tau\mathrm{KL}(\varrho_0\vert\vert\gamma)}{1+\tau}}$.
		The quantities $b_0$, $s_k$ and $Y_n$ are deterministic and Corollary \ref{cor:iterated one step} gives $\E{\eta_k}\leq\bar\eta(K,\delta)$ for every $k$. Taking expectations in \eqref{eq:pathwise flow tracking} and using $\sum_{j\geq0}(1+\tau)^{-j}=\frac{1+\tau}{\tau}$, we obtain
		\begin{equation*}
			\E{b_n}\leq(1+\tau)^{-n}b_0+\sqrt{\frac{2\tau\mathrm{KL}(\varrho_0\vert\vert\gamma)}{1+\tau}}+\frac{1+\tau}{\tau}\bar\eta(K,\delta).
		\end{equation*}
		Finally, $\E{W_2(\hat\rho_n,\varrho_{n\tau})}\leq\E{b_n}+W_2(\bar\varrho_n,\varrho_{n\tau})$.
		Since $\mathcal{E}$ is $1$-convex, we apply \cite[Theorem 4.0.10]{ambrosio-gigli-savare} with convexity modulus $1$ at the time $n\tau$.
		Its exponential factor, of rate $\frac{\ln{1+\tau}}{\tau}$, equals $e^{-2\frac{\ln{1+\tau}}{\tau}n\tau}=(1+\tau)^{-2n}$, and it gives
		\begin{equation*}
			W_2(\bar\varrho_n,\varrho_{n\tau})^2\leq(1+\tau)\left(1+\sqrt{2n\tau}\right)^4\tau\mathrm{KL}(\varrho_0\vert\vert\gamma)(1+\tau)^{-2n},
		\end{equation*}
		and, together with the bound on $\E{b_n}$ above,
		\begin{align}\label{eq:flow tracking}
			\E{W_2(\hat\rho_n,\varrho_{n\tau})}&\leq (1+\tau)^{-n}W_2(\hat\rho_0,\varrho_0)+\frac{1+\tau}{\tau}\bar\eta(K,\delta) \notag\\
			&\phantom{\leq}+\left(\sqrt{\frac{2}{1+\tau}}+\left(1+\sqrt{2n\tau}\right)^2(1+\tau)^{-(n-\frac12)}\right)\sqrt{\tau\mathrm{KL}(\varrho_0\vert\vert\gamma)}.
		\end{align}
		Since $\ln{1+\tau}\geq\tau\ln{2}$ for $\tau\in(0,1]$, the factor in front of $\sqrt{\tau\mathrm{KL}(\varrho_0\vert\vert\gamma)}$ is at most $\sqrt2+\sqrt2\sup_{x\geq0}(1+\sqrt{2x})^22^{-x}\leq6$.
		The proof of Theorem \ref{thm:budgets}, with $\epsilon_N$ replaced by $CN^{-\frac1d}\leq\sqrt\tau$, gives $\bar\eta(K,\delta)\leq 2c_2(1+\lambda)^{\frac{d+1}{4}}\ln{N}^{\frac{d+1}{4}}N^{-\frac{1}{2d}}$, where $1+\lambda=1+\frac{\rmax^2}{2\ln{N}}\leq\frac{5+R^2}{\tau}$ since $N\geq3$ and $\tau\leq1$.
		Inserting these two bounds and $\frac{1+\tau}{\tau}\leq\frac2\tau$ in \eqref{eq:flow tracking} gives the result.
	\end{proof}
	
	The discretisation error does not accumulate with $n$.
	For fixed $t=n\tau$ and $\tau\to0$, the first term of \eqref{eq:flow tracking} tends to $e^{-t}W_2(\hat\rho_0,\varrho_0)$, and the last one is of order $\sqrt\tau$, uniformly in $n$.
	If $\varrho_0$ has finite relative Fisher information, the second estimate of \cite[Theorem 4.0.10]{ambrosio-gigli-savare} improves the comparison of the exact JKO iterates with the flow to order $\tau$.
	In the second term, the factor $\frac{1+\tau}{\tau}=\sum_{j\geq0}(1+\tau)^{-j}$ means that the one-step errors accumulate over about $\frac1\tau$ steps before being contracted.
	
	The right-hand side of Theorem \ref{thm:flow tracking} vanishes, uniformly in $n$, as $W_2(\hat\rho_0,\varrho_0)\to0$, $N\to\infty$ and $\tau\to0$ jointly, as soon as $\tau\geq N^{-\frac{2}{d(d+5)}+\epsilon}$ for some $\epsilon>0$.
	In the regime of Subsection \ref{subsec:gamma scale}, the factor $\tau^{-\frac{d+1}{4}}$ disappears, and $\tau\geq N^{-\frac{1}{2d}+\epsilon}$ suffices.
	
	The negative powers of $\tau$ in $\bar\eta(K,\delta)$ come from the radius $R_\star$ only.
	Indeed, under Assumption \ref{ass:isotropic packing} and $\epsilon_N\leq\sqrt\tau\leq1$, the factor $\sigma^d$ of \eqref{eq:useful quantities bis}, which enters $B^2$ and $V_N$, compensates their powers of $\sigma^{-1}$, so that the constants of Proposition \ref{prop:one step error} depend on $\tau$ only through $\rmax$.
	The radius $R_\star$ is the worst case of a single step.
	Along the exact barycentric steps, Corollary \ref{cor:subgaussian along scheme} keeps the Gaussian moment of Appendix \ref{app:moment} bounded, so that $\max_i\|x_i\|^2$ stays of order $\ln{N}$ with a constant independent of $\tau$.
	This is the regime of Subsection \ref{subsec:gamma scale} below, and it extends to the exact barycentres of the computed cells, on the good events, when $\tau\gtrsim N^{-\frac1d}$.
	We do not prove it for the computed clouds, because the Monte Carlo error does not preserve this moment.
	The remaining factor $\frac1\tau$ in Theorem \ref{thm:flow tracking} is of a different nature: it comes from the accumulation of the one-step errors.
	
	\begin{rem}\label{rem:two-point contraction}
		The map $\mathcal J_\tau$ is in fact $(1+\tau)^{-1}$-Lipschitz continuous in $W_2$.
		In dimension one, $\mathcal P_2(\R)$ is isometric, through the quantile functions, to a closed convex cone of $L^2(0,1)$, along whose segments $\mathcal E$ is $1$-convex.
		When $d\geq2$, Han and Zhu have recently shown that the JKO map of the entropy $\rho\mapsto\int_{\R^d}\rho(x)\ln{\rho(x)}\dx$ is non-expansive in $W_2$ for every time step \cite[Theorem 1.4 and Section 7.2]{han-zhu26}.
		Since $\frac12\|x\|^2+\frac{1}{2\tau}\|x-y\|^2=\frac{1}{2\sigma^2}\|x-\frac{y}{1+\tau}\|^2+\frac{\|y\|^2}{2(1+\tau)}$, the measure $\mathcal J_\tau\mu$ is the JKO step of this entropy, with time step $\sigma^2$, started from the image of $\mu$ by $x\mapsto\frac{x}{1+\tau}$, which gives the claim.
		Using it instead of Lemma \ref{lem:doubled EVI}, the proof of Theorem \ref{thm:flow tracking} gives \eqref{eq:flow tracking} without the term $\sqrt{\frac{2\tau\mathrm{KL}(\varrho_0\vert\vert\gamma)}{1+\tau}}$, which does not change the orders in $N$ and $\tau$.
	\end{rem}
	
	\subsection{Clouds at the scale of $\gamma$}\label{subsec:gamma scale}
	
	Let $\tau\leq 1$ and $N\geq 3$, with $CN^{-\frac1d}\leq\sqrt\tau$, and assume, besides Assumption \ref{ass:standing}, that the initial cloud lies in $B(0,R)$ with $R=\sqrt{2\lambda\ln{N}}$, for some $\lambda\geq1$ independent of $N$ and $\tau$, and that almost surely every cloud $\hat X^{(n)}$ stays in this ball.
	This is the scale of $N$ samples of $\gamma$ and of the optimal quantisers of $\gamma$ \cite{PagesSagna2012radius, Junglen2011balls}, and we expect it unless the initial cloud is unusually spread out.
	Let both samplers of Algorithm \ref{alg:T} use the variance $s^2=2\sigma^2+\frac{R^2}{(1+\tau)^2}$, which satisfies $s\geq1$, while keeping the projection onto $B(0,\rmax)$, where $\rmax=\max\{R;R_\star\}\geq R$.
	The proof of Proposition \ref{prop:compactness} places the exact barycentres in $B(0,R_b)$, with $R_b:=\frac{R}{1+\tau}+\sigma\sqrt{2\ln{2N}}\leq\rmax$, so that the projection still fixes them.
	The proofs of Section \ref{sec:one approx step} then hold with $\rmax$ replaced by $R$ where it bounds a cloud, and by $R_b$ where it bounds the exact barycentres.
	
	Since $R$ and $R_b$ are of order $\sqrt{\ln{N}}$, Corollary \ref{cor:B importance sampling} and the definition of $V_N$ give, with constants depending only on $d$, $C$ and $\lambda$,
	\begin{equation*}
		B^2\lesssim\min\{N\tau^{\frac d2}\ln{N}^{\frac d2};\ln{N}^d\},\qquad V_N\lesssim\ln{N}^{\frac d2},\qquad\mathcal M_4\lesssim\ln{N}^2,\qquad R_\Omega\lesssim\sqrt{\ln{N}}.
	\end{equation*}
	The one-step bound is then of order $\ln{N}^{\frac{d+1}{4}}N^{-\frac{1}{2d}}$, without the factor $\tau^{-\frac{d+1}{4}}$, for budgets $K\gtrsim\max\{1;\tau^{\frac{d+1}{2}}N^{\frac1d}\}\ln{N}^{d+1}N^{3+\frac{5}{2d}}$ and $M\gtrsim N\ln{N}^{\frac{d+2}{2}}$.
	The second term of \eqref{eq:flow tracking} and the floor of \eqref{eq:cv to gaussian} become of order $\tau^{-1}N^{-\frac{1}{2d}}\ln{N}^{\frac{d+1}{4}}$.
	
	\subsection{Long-time behaviour}\label{subsec:long time}

	\begin{thm}\label{thm:cv to gaussian}
		Under the assumptions of Theorem \ref{thm:flow tracking}, there exists a constant $c>0$, depending only on $d$, $C$ and $R$, such that for every $n\geq0$,
		\begin{equation*}
			\E{W_2(\hat\rho_n,\gamma)}\leq (1+\tau)^{-n}W_2(\hat\rho_0,\gamma)+c\,\tau^{-1-\frac{d+1}{4}}\ln{N}^{\frac{d+1}{4}}N^{-\frac{1}{2d}}.
		\end{equation*}
	\end{thm}
	\begin{proof}
		By the triangle inequality and Lemma \ref{lem:fixed point contraction} applied to $\mu=\hat\rho_{n-1}$,
		\begin{equation*}
			W_2(\hat\rho_n,\gamma)\leq\eta_n+(1+\tau)^{-1}W_2(\hat\rho_{n-1},\gamma).
		\end{equation*}
		Taking expectations and using Corollary \ref{cor:iterated one step}, we obtain
		\begin{equation*}
			\E{W_2(\hat\rho_n,\gamma)}\leq\bar\eta(K,\delta)+(1+\tau)^{-1}\E{W_2(\hat\rho_{n-1},\gamma)}.
		\end{equation*}
		Iterating the above steps and summing the geometric series, with $\sum_{j\geq0}(1+\tau)^{-j}=\frac{1+\tau}{\tau}$, gives
		\begin{equation}\label{eq:cv to gaussian}
			\E{W_2(\hat\rho_n,\gamma)}\leq (1+\tau)^{-n}W_2(\hat\rho_0,\gamma)+\frac{1+\tau}{\tau}\bar\eta(K,\delta).
		\end{equation}
		The bound on $\bar\eta(K,\delta)$ at the end of the proof of Theorem \ref{thm:flow tracking} then gives the result.
	\end{proof}
	In the regime of Subsection \ref{subsec:gamma scale}, the floor of Theorem \ref{thm:cv to gaussian} is of order $\tau^{-1}N^{-\frac{1}{2d}}\ln{N}^{\frac{d+1}{4}}$.
	
	\begin{rem}\label{rem:L1 bound}
		The measures $\tilde\rho_{K_n}$ have densities, so their distance to $\gamma$ can also be measured in total variation.
		The proof of Proposition \ref{prop:SGDE} bounds $\mathrm{KL}(\mathcal J_\tau\hat\rho_{n-1}\vert\vert\tilde\rho_{K_n})$ by the optimisation gap of step $n$, and the minimality of $\mathcal J_\tau \hat\rho_{n-1}$ gives $\mathrm{KL}(\mathcal J_\tau\hat\rho_{n-1}\vert\vert\gamma)\leq\frac{1}{2\tau}W_2(\hat\rho_{n-1},\gamma)^2$.
		Pinsker's and Jensen's inequalities and Proposition \ref{prop:pSGD_conv_SD} when $\hat X^{(n-1)}$ is separated, and the bound $\mathrm{TV}\leq1$ on the event of probability at most $\delta$ of Assumption \ref{ass:standing} where it is not, then yield
		\begin{equation*}
			\E{\mathrm{TV}(\tilde\rho_{K_n},\gamma)}\leq\left(\frac{2\bar B^2}{c_{\mathrm{qg}}(K+1)}\right)^\frac12+\delta+\frac{1}{2\sqrt{\tau}}\E{W_2(\hat\rho_{n-1},\gamma)}.
		\end{equation*}
		With Theorem \ref{thm:cv to gaussian}, this gives a stationary $L^1$ bound of the same order in $N$ as the Wasserstein floor, larger by a factor $\tau^{-\frac12}$.
	\end{rem}
	
	\subsection{Beyond the Gaussian equilibrium}\label{subsec:beyond}
	
	Throughout the paper, we take $V=\frac12\|\cdot\|^2$, so that every constant can be made explicit.
	This choice is not essential to the method: the scheme extends to an equilibrium $\gamma_V:=Z_V^{-1}e^{-V}$, with $Z_V:=\int e^{-V}$, when $V$ grows quadratically, and its analysis extends when $V$ is moreover strongly convex and smooth.
	
	The Gaussian form of $\gamma$ enters the analysis in three places.
	The first one is the sampling, since Algorithm \ref{alg:T} uses the weight $\frac{\gamma}{q}$.
	The second one is the structure of the measures $\tilde\rho_{X,\theta}$, whose components are Gaussian (Lemma \ref{lem:structure lemma}).
	The third one is the rate of the flow, which comes from the $1$-convexity of the energy \eqref{eq:free_energy}.
	The next paragraphs go through these three places when $V$ is strongly convex and smooth.
	The last paragraph treats potentials that are strongly convex only outside a ball.
	
	\paragraph{Setting and Gaussian envelope.}
	Let $V$ be $\alpha$-strongly convex and $\beta$-smooth, with $0<\alpha\leq\beta$, and assume without loss of generality that $V$ is minimal at $0$.
	The measure $e^{\theta_i-c_\tau(x_i,y)-V(y)}\dy$ is then a multiple of the probability measure $\nu_i$ whose density is proportional to $e^{-c_\tau(x_i,\cdot)-V}$, which replaces the Gaussian $\pN_{X,i}$.
	Since $c_\tau(x_i,\cdot)+V$ is $(\frac1\tau+\alpha)$-strongly convex and $(\frac1\tau+\beta)$-smooth, with minimiser $\mathrm{prox}_{\tau V}(x_i)$, the density of $\nu_i$ is at most $e^{\Lambda_\tau}$ times the density of $\mathcal N(\mathrm{prox}_{\tau V}(x_i),\sigma_\alpha^2I_d)$, where
	\begin{equation*}
		\sigma_\alpha^2:=\frac{\tau}{1+\alpha\tau}\qquad\text{and}\qquad\Lambda_\tau:=\frac d2\ln{\frac{1+\beta\tau}{1+\alpha\tau}}\leq\frac{d(\beta-\alpha)\tau}{2}.
	\end{equation*}
	The constant $\Lambda_\tau$ measures the departure from the Gaussian case.
	It vanishes when $\alpha=\beta$ and as $\tau\to0$.
	
	\paragraph{Sampling without the normalising constant.}
	Algorithm \ref{alg:T} uses the equilibrium only through the weight $\frac{\gamma}{q}$, and $Z_V$ is in general unknown.
	We therefore use the unnormalised weight $\frac{e^{-V}}{q}$, in the exponential term of \eqref{eq:pSGD_SD} and in the Monte Carlo step.
	Since $\mu_i(X,\theta+c\one)=e^c\mu_i(X,\theta)$, the projected SGD then minimises $\theta\mapsto G_X^\tau(\theta+\ln{Z_V}\one)+\ln{Z_V}$, whose minimiser defines the same Laguerre cells and the same measure as $\theta_X^\star$.
	The first part of the proof of Lemma \ref{lem:a priori localisation of theta} places this minimiser in an explicit box of width $\ln{N}+\Lambda_\tau$, which does not involve $Z_V$ and replaces $\mathcal B$.
	In the Monte Carlo step, $Z_V$ cancels in the ratios $U_i/\hat p_i$.
	
	\paragraph{One step.}
	With $\nu_i$ in place of $\pN_{X,i}$, Lemma \ref{lem:structure lemma} holds: the density of $\tilde\rho_{X,\theta}$ is the maximum of the weighted components, and $b_i(X,\theta)$ is the mean of $\nu_i$ conditioned on $\mathrm{Lag}_i(X,\theta)$.
	Wherever Sections \ref{sec:pSGD} to \ref{sec:one approx step} bound a component density from above, the envelope above gives the same bound, with $\sigma$ and $m_i$ replaced by $\sigma_\alpha$ and $\mathrm{prox}_{\tau V}(x_i)$, with $e^{\Lambda_\tau}$ in place of the upper bound in \eqref{eq:useful quantities bis}, and with an extra factor $e^{\Lambda_\tau}$ for each density so bounded.
	Indeed, the mass $e^{\theta_i}\int e^{-c_\tau(x_i,y)-V(y)}\dy$ of the $i$-th component, which replaces $A_i(X,\theta)$, is at most $e^{\Lambda_\tau}$ on the box of the previous paragraph.
	The quadratic growth constant of Lemma \ref{lem:descent, stg cvxity, and quad growth} only uses the width of the box.
	
	In particular, since $\mathrm{prox}_{\tau V}$ is $\frac{1}{1+\alpha\tau}$-Lipschitz and fixes $0$, Proposition \ref{prop:compactness} holds with $R_\star$ replaced by
	\begin{equation*}
		\frac{1+\alpha\tau}{\alpha\tau}\sigma_\alpha\sqrt{2\ln{2N}+2\Lambda_\tau}.
	\end{equation*}
	Algorithm \ref{alg:T} then takes $s^2=2\sigma_\alpha^2+\frac{\rmax^2}{(1+\alpha\tau)^2}$, so that $s^2>\sigma_\alpha^2$, as the Monte Carlo weights require.
	Lemma \ref{lem:stoch_grads_SD} holds for $2s^2>\sigma_\alpha^2$ instead of $s\geq1$, without its bound on the last minimum, which uses $(1+\tau)\sigma^2=\tau$.
	Proposition \ref{prop:2nd moment tail} holds with $\sigma$ replaced by $\sigma_\alpha$ and for every $r\geq\max_i\frac{\|x_i\|}{1+\alpha\tau}$, since $V-\frac\alpha2\|\cdot\|^2$ is convex and minimal at $0$, hence non-decreasing along every ray from $0$.
	
	This covers every other result of Sections \ref{sec:pSGD} to \ref{sec:one approx step}, with two exceptions.
	The first one consists of Corollary \ref{cor:B scale} and Theorem \ref{thm:budgets}, which use the factor $\sigma^d$ of \eqref{eq:useful quantities bis}.
	This factor relies on the components being translates of one Gaussian.
	The second one is Appendix \ref{app:moment}, which uses the generator of the Ornstein--Uhlenbeck process.
	
	\paragraph{Rates.}
	The energy $\mathcal E$ is $\alpha$-convex along generalised geodesics \cite{ambrosio-gigli-savare}.
	Hence \eqref{eq:EVI} holds with $1+\alpha\tau$ in place of $1+\tau$.
	The proofs of this section therefore hold with $\tau$ replaced by $\alpha\tau$ in every contraction factor, and with $e^{\Lambda_\tau}$ in place of the upper bound in \eqref{eq:useful quantities bis}.
	In particular, the bounds \eqref{eq:flow tracking} and \eqref{eq:cv to gaussian} hold with $\tau$ replaced by $\alpha\tau$ in their rates and in the factors in front of $\bar\eta(K,\delta)$, whereas the last term of \eqref{eq:flow tracking} keeps the factor $\sqrt{\tau\mathrm{KL}(\varrho_0\vert\vert\gamma_V)}$.
	The orders in $\tau$ of Theorems \ref{thm:flow tracking} and \ref{thm:cv to gaussian}, and of Subsection \ref{subsec:gamma scale} and the discussion before it, use the factor $\sigma^d$ of \eqref{eq:useful quantities bis}, and do not carry over as stated.
	
	\paragraph{Quadratic growth outside a ball.}
	Assume now that $V$ is $\beta$-smooth and only strictly asymptotically convex in the sense of \cite[Definition 1.1]{chaintron25}, which for such $V$ amounts to the existence of $\alpha_\infty,L>0$ such that
	\begin{equation*}
		\langle\nabla V(x)-\nabla V(y),x-y\rangle\geq\alpha_\infty\|x-y\|^2-L\|x-y\|\qquad\text{for all }x,y.
	\end{equation*}
	This class contains the potentials that are strongly convex outside a ball, such as double wells with quadratic confinement.
	Such a $V$ grows quadratically, so that rejection from a Gaussian still produces exact samples of $\gamma_V$.
	For $\beta\tau<1$, the map $\mathrm{prox}_{\tau V}$ is well defined and contracts towards a minimiser of $V$ up to an additive term $\tau L$, so that the confinement of Section \ref{sec:barycentric map} carries over.
	
	The rates, however, do not carry over.
	The energy $\mathcal E$ is then only semi-convex along generalised geodesics, and the argument of Lemma \ref{lem:doubled EVI} only yields a version of Theorem \ref{thm:flow tracking} on bounded time intervals, with constants growing exponentially with the horizon.
	Since $\gamma_V$ is the image of the standard Gaussian by a Lipschitz map \cite[Theorem 1.4]{chaintron25}, it satisfies a logarithmic Sobolev inequality, and we nevertheless expect the following.
	
	\begin{conj}\label{conj:beyond}
		For such a potential $V$, the iterates of the scheme converge to $\gamma_V$ in $W_2$, in expectation, up to a stationary error of the order of Theorem \ref{thm:cv to gaussian}.
	\end{conj}
	
	\noindent This question is left open.
	
	\section{Numerical experiments}\label{sec:numerics}
	
	This section shows a few numerical experiments with Algorithm \ref{alg:T}.
	They do not cover every result of the paper.
	They illustrate three things: the scheme follows the Fokker--Planck flow up to a plateau, the computed clouds stay separated, and one step of the scheme behaves as expected when $\tau$ is large.
	
	The code is available at \url{https://github.com/quentingiton/sdjko}.
	It runs every experiment below, and a few more.
	The computed points of every experiment are available at \url{doi:10.5281/zenodo.24938930}.
	
	\subsection{Implementation}\label{subsec:implementation}
	
	The code implements Algorithm \ref{alg:T} as stated, except that its box uses the upper bound $\min\{1;1/(N\gamma(B(0,\frac{\epsilon_N}{2(1+\tau)\sigma})))\}$ given by the first ball in the proof of Lemma \ref{lem:a priori localisation of theta}.
	This box lies in $\mathcal B$ and contains $\theta_X^\star$, so the results of Section \ref{sec:pSGD} still hold with the same constants.
	
	For the number of Monte Carlo samples, we take the second condition of Step 3 in the proof of Theorem \ref{thm:budgets}, namely
	\begin{equation*}
		M=\left\lceil\frac{56}{3}V_NN\ln{8\rmax^2N^{\frac1d}}\right\rceil,
	\end{equation*}
	where $V_N$ is the bound of Subsection \ref{subsec:MC error}.
	
	For the number of projected SGD updates, the threshold \eqref{eq:K} is far too large to be used in practice.
	We take instead a fixed budget of $K=4\times10^6$ updates per step, and $K=4\times10^7$ for the first step.
	With this budget, condition \eqref{eq:K} does not hold, so that Theorems \ref{thm:flow tracking} and \ref{thm:cv to gaussian} do not apply.
	This smaller budget does not prevent convergence in practice: the computed clouds follow the flow up to a plateau that decreases as $N$ grows (Subsection \ref{subsec:num flow tracking}).
	
	The code also adds one thing to Algorithm \ref{alg:T}: after each step, it checks whether the mass condition of Proposition \ref{prop:compactness} holds.
	To do so, we estimate the cell masses $p_i(X,\hat\theta_K)$ on a fresh sample from $\gamma$, of size $256e^{\max_i\hat\theta_{K,i}}N$.
	The check passes when every estimated mass, minus twice its standard error, is at least $\frac{1}{2N}$.
	We record the check's outcome, and move on to computing the barycentre in both cases.
	
	\subsection{A faster variant}\label{subsec:fast variant}
	
	The fixed budget $K$ does not grow with $N$.
	At large $N$, each cell receives too few updates, and the mass check fails at most steps.
	In dimension one, this happens from $N=256$ on.
	
	The figures below are therefore computed with a faster variant of the code, which differs in four ways.
	The projected SGD averages its stochastic gradient over $32$ samples from $\gamma$ per update.
	Each step $n\geq2$ starts from the potential computed at step $n-1$, instead of the centre of $\mathcal B$.
	The budget grows with $N$: each step runs $K=\frac{10^6}{512}\min\{1;10\tau\}N$ updates, and the first step runs about $\max\{1;\frac{1}{10\tau}\}$ times more.
	Finally, the barycentres are estimated from samples of $\gamma$, with $M$ between $262{,}144$ and $10^7$.
	
	In dimension one, with $N\leq128$, the faithful code passes its mass check at every step of every run.
	There, the plateaus of the two codes, defined below, differ by less than $1\%$.
	
	\subsection{Tracking the Fokker--Planck flow}\label{subsec:num flow tracking}
	
	We start in dimension $d=1$, the initial cloud is made of $N$ quantiles of the mixture $\frac12\mathcal N(-2,0.2^2)+\frac12\mathcal N(2,0.2^2)$.
	
	The exact Fokker--Planck flow $\varrho_t$ started from the mixture is known in closed form: it stays a balanced mixture of two Gaussians, with centres $\pm2e^{-t}$ and variance $1+(0.2^2-1)e^{-2t}$.
	In dimension one, the distance $W_2(\hat\rho_n,\varrho_{n\tau})$ bounded by Theorem \ref{thm:flow tracking} can thus be computed exactly, through the quantile functions.
	
	We run the flow up to the time $t=n\tau=3$, for $\tau\in\{0.01;0.03;0.1\}$ and $N\in\{64;\allowbreak128;\allowbreak256;\allowbreak512\}$.
	Figure \ref{fig:flow tracking} below shows the distance $W_2(\hat\rho_n,\varrho_{n\tau})$ against the time $t=n\tau$.
	
	For $\tau=0.01$ and $\tau=0.03$, the distance grows during the first steps, then stays flat from $t\approx1$ on.
	For $\tau=0.1$, it starts higher and decreases along the whole flow, towards a similar level.
	In every case, this level decreases as $N$ grows.
	The distance does not grow with $n$: the one-step errors do not accumulate along the flow, as Theorem \ref{thm:flow tracking} predicts.
	
	We do not draw the bound of Theorem \ref{thm:flow tracking} on this figure, since the runs use a budget $K$ below the threshold \eqref{eq:K}.
	
	The distance $W_2(\hat\rho_n,\gamma)$ to the stationary solution behaves in the same way: it decreases with the flow, then stops at a plateau.
	We define this plateau as the median of the last ten distances to $\gamma$.
	Fitted against $N$, it decreases like $N^{-0.63}$, $N^{-0.60}$ and $N^{-0.52}$ for $\tau=0.01$, $0.03$ and $0.1$.
	Theorem \ref{thm:cv to gaussian} predicts a floor of order $N^{-\frac12}\ln{N}^{\frac12}$ in dimension one.
	The measured plateau thus decreases slightly faster than this prediction.
	
	\begin{figure}[ht]
		\centering
		\includegraphics[width=\textwidth]{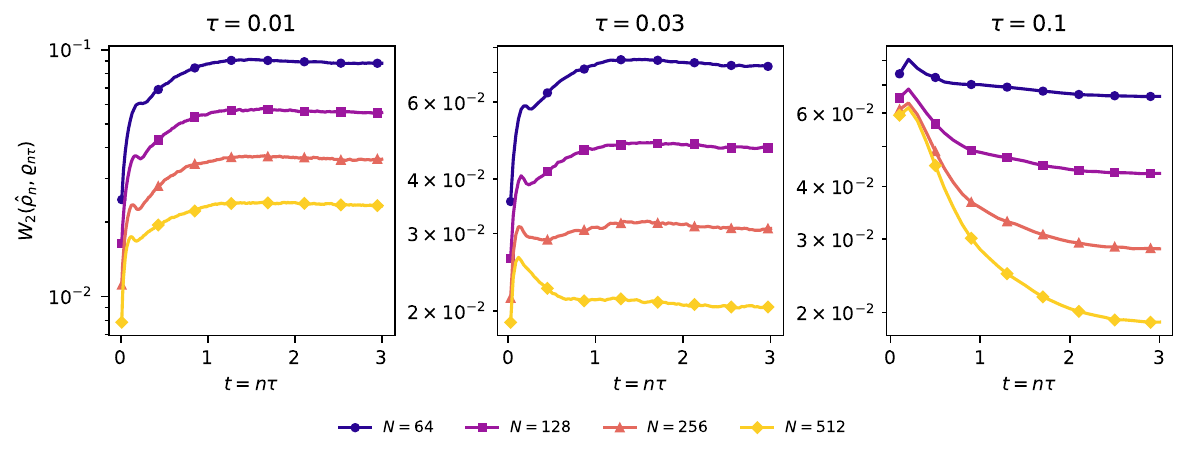}
		\caption{The distance $W_2(\hat\rho_n,\varrho_{n\tau})$ between the computed cloud and the exact Fokker--Planck flow, against the time $t=n\tau$, in dimension one, from the same two-Gaussian mixture. One panel per $\tau$, one curve per $N$.}
		\label{fig:flow tracking}
	\end{figure}
	
	\subsection{Separation of the points}\label{subsec:num separation}
	
	The bound on one step of the scheme rests on Assumption \ref{ass:isotropic packing}: the points are separated at the scale $N^{-\frac1d}$.
	We check whether the computed clouds satisfy it.
	
	We start from $N$ independent samples of $\gamma$, in dimension $d\in\{2;3;5\}$, with $N\in\{128;512\}$ and $\tau\in\{0.01;0.03;0.1\}$.
	Each setting is run $10$ times, up to the time $t=3$.
	Along each flow, we compute the normalised minimal distance $N^{\frac1d}\min_{i\neq j}\|x_i-x_j\|$.
	
\begin{figure}[ht]
		\centering
		\includegraphics[width=\textwidth]{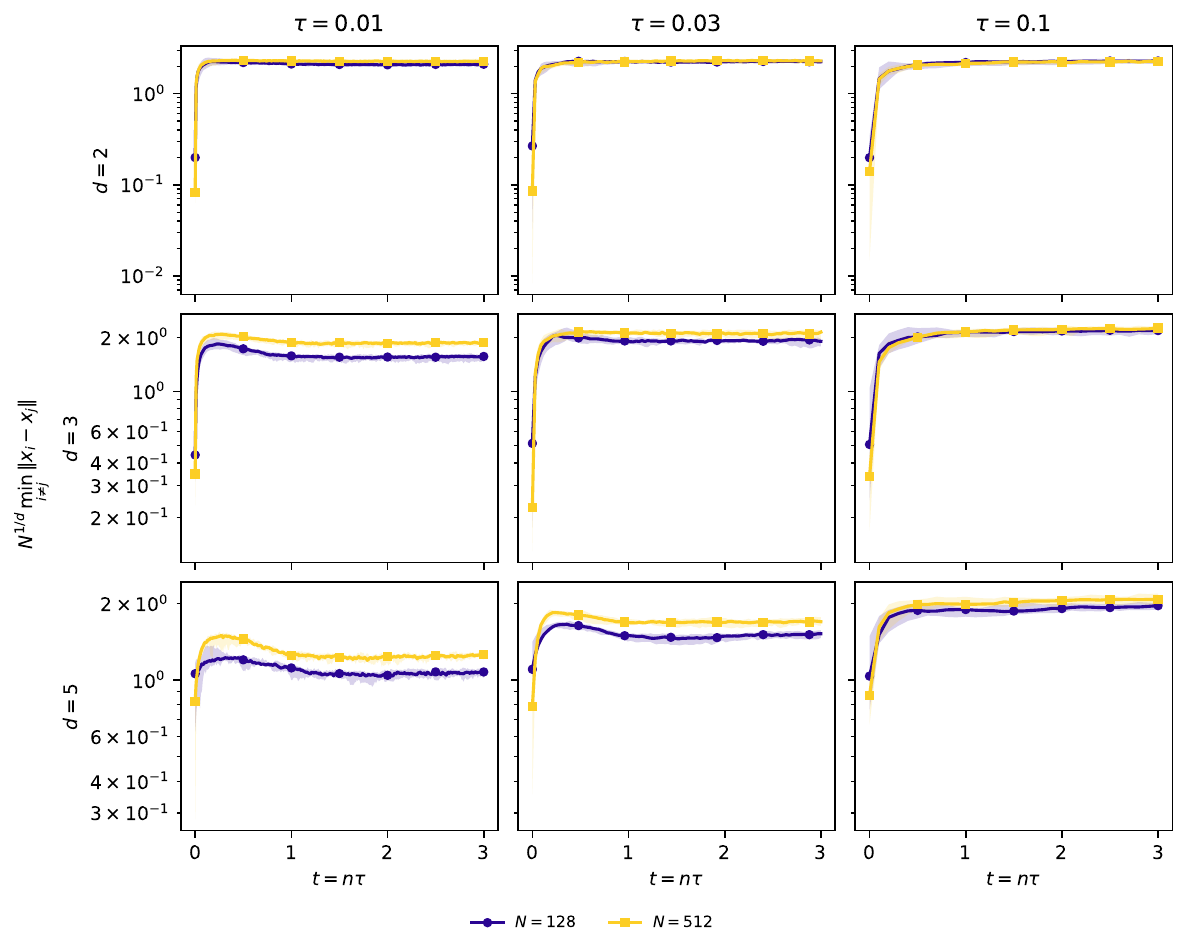}
		\caption{The normalised minimal distance $N^{\frac1d}\min_{i\neq j}\|x_i-x_j\|$ plotted as a function of the time $t=n\tau$, from independent samples of $\gamma$. One row per dimension $d$, one column per $\tau$, one curve per $N$. Solid line: the median over $10$ runs. Shaded band: their range.}
		\label{fig:separation}
	\end{figure}

	Figure \ref{fig:separation} below pictures this quantity as a function of $t=n\tau$.
	The initial clouds are independent samples, so their points do not satisfy Assumption \ref{ass:isotropic packing}.
	Within the first unit of time, this distance grows and then stays stable.
	It settles between $1$ and $2.3$, in every dimension and for both values of $N$.
	The computed clouds thus satisfy Assumption \ref{ass:isotropic packing} along the flow, although the initial clouds do not.
	
	In dimension one, separated points rule out thin cells.
	In higher dimension, they do not: separated points can still have strongly elongated cells, which we do not know how to exclude (Section \ref{sec:one approx step}).
	We therefore also measure, in dimension $d=2$, the shape of every cell.
	We define it as the ratio of the largest to the smallest eigenvalue of the covariance of $\tilde\rho_K$ restricted to the cell.
	A ratio of $1$ means a round cell.
	
\begin{figure}[ht]
		\centering
		\includegraphics[width=\textwidth]{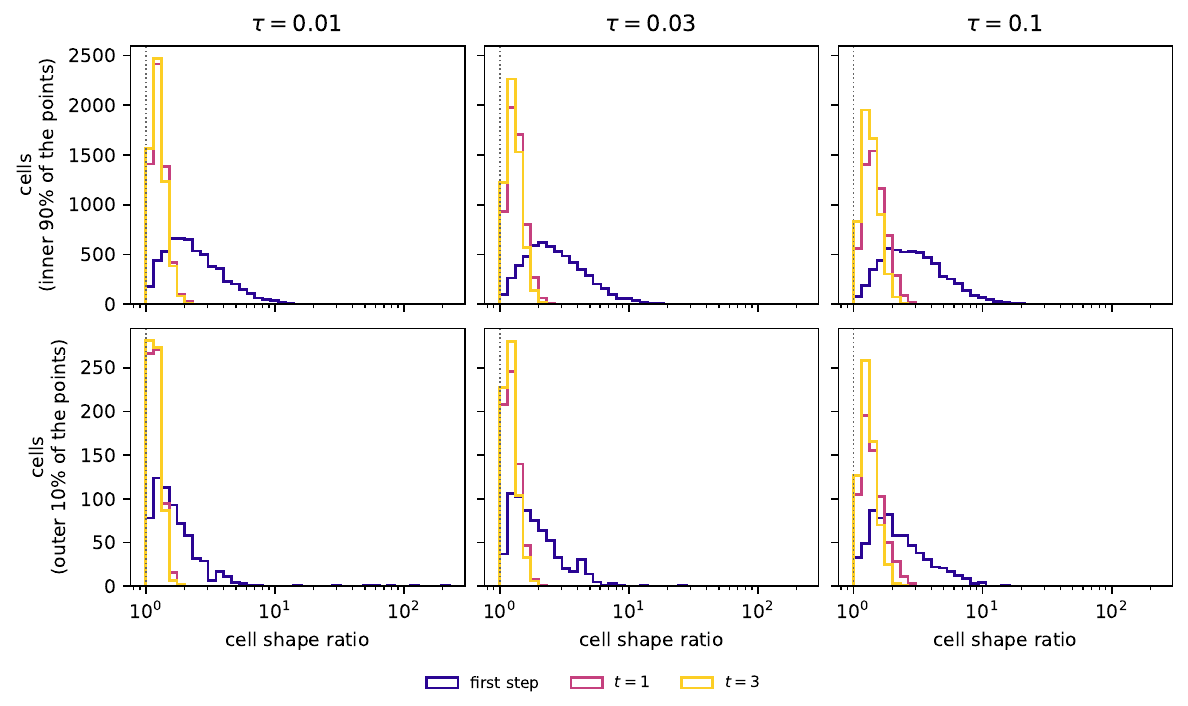}
		\caption{Distribution of the cell shape ratio in dimension two, over all cells of all runs with $N\in\{128;512\}$, on a logarithmic scale. One column per $\tau$. Top: the inner $90\%$ of the points. Bottom: the outer $10\%$. One curve per step: the first step, the step nearest $t=1$, and the last step. Vertical line: ratio $1$.}
		\label{fig:anisotropy}
	\end{figure}

	Figure \ref{fig:anisotropy} shows the distribution of this ratio, over all cells of all runs, at three steps.
	We separate the inner $90\%$ of the points, by distance to the origin, from the outer $10\%$.
	After the first step, many cells are elongated, a trace of the independent initial cloud.
	A few ratios exceed $10$.
	From the time $t=1$ on, these elongated cells have disappeared, and almost all ratios are below $2$.
	
	\subsection{One step with a large time step}\label{subsec:num large tau}
	
	For a large $\tau$, one step of the scheme is close to a known object.
	The Laguerre cells of $(X,\theta)$ can be written as
	\begin{equation*}
		\mathrm{Lag}_i(X,\theta)=\left\{y\in\R^d:\ i\in\argmax{j}\left\{\tau\theta_j-\frac{\|x_j-y\|^2}{2}\right\}\right\}.
	\end{equation*}
	As $\tau$ grows, the JKO step $\mathcal J_\tau\mu$ tends to $\gamma$.
	Formally, its cells then tend to the cells of the optimal transport from $\gamma$ onto $\mu$, and $\tau\theta$ tends to its potential.
	The new cloud, made of the barycentres of these cells, tends to one step of Lloyd's algorithm for the quantisation of $\gamma$ \cite{lloyd82,merigot21}.
	
	We check this on one step from $N=128$ points, drawn from two noisy half-circles (the ``two moons'').
	The projected SGD runs $1000$ times the budget of Subsection \ref{subsec:fast variant}, since the cells compare $\theta$ with costs of order $\frac1\tau$.
	We compute the optimal transport from $\gamma$ onto the initial cloud with the semi-discrete solver \texttt{pysdot} (\url{https://github.com/sd-ot/pysdot}), $\gamma$ being described on a grid of $1024\times1024$ pixels on $[-7,7]^2$.
	
\begin{figure}[ht]
		\centering
		\includegraphics[width=\textwidth]{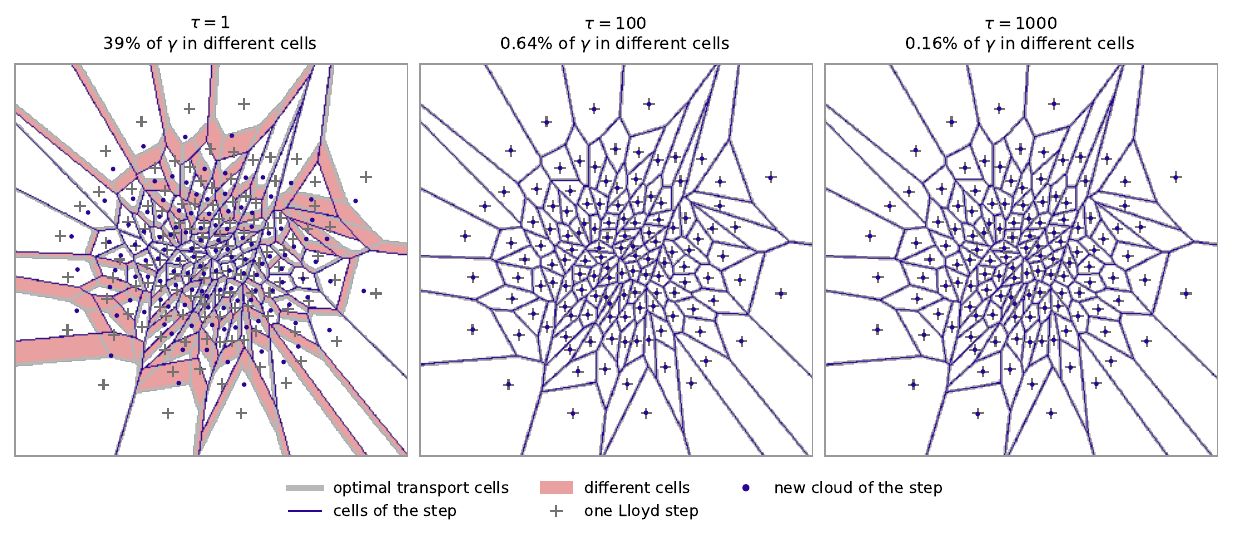}
		\caption{One step of the scheme from the same $128$ points, for $\tau\in\{1;100;1000\}$. Wide grey lines: the cells of the optimal transport from $\gamma$. Thin dark lines: the cells of the step. Red: where the two partitions differ. Grey $+$: the cloud after one Lloyd step. Dark dots: the new cloud of the step.}
		\label{fig:large tau}
	\end{figure}

	Figure \ref{fig:large tau} compares the two partitions.
	The share of the mass of $\gamma$ that they assign to different cells is $39\%$ for $\tau=1$, $0.64\%$ for $\tau=100$ and $0.16\%$ for $\tau=1000$.
	
	The new clouds get closer too.
	The distance between the new cloud of the scheme and the cloud after one Lloyd step is $0.19$ for $\tau=1$.
	It drops to about $0.005$ at $\tau=100$, and stops decreasing beyond.
	For comparison, the initial cloud is at distance $0.67$ from the cloud after one Lloyd step.
	
	\subsection{An example in dimension two}\label{subsec:num moons}
	
\begin{figure}[ht]
		\centering
		\includegraphics[width=\textwidth]{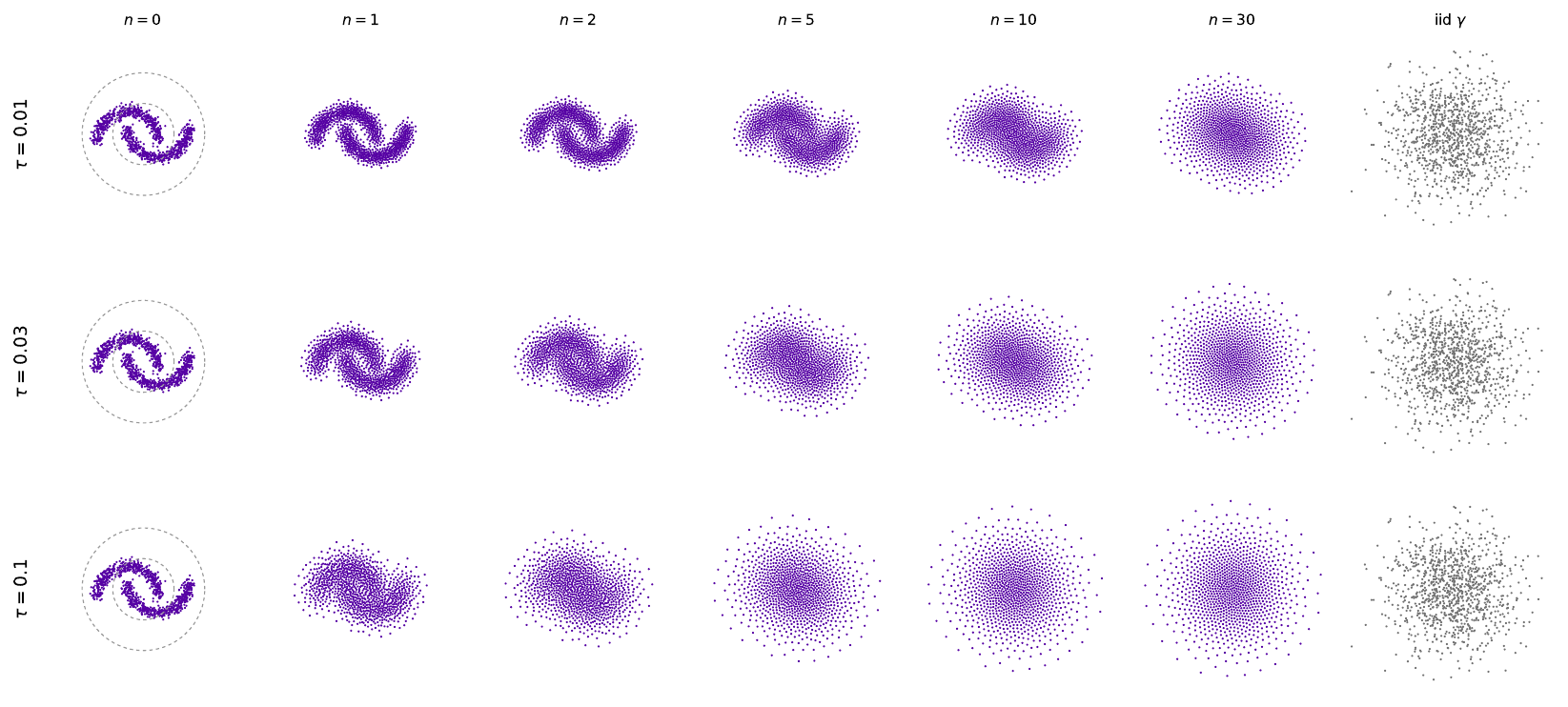}
		\caption{The cloud $\hat\rho_n$ in dimension two, with $N=1024$, from the two moons. One row per $\tau\in\{0.01;0.03;0.1\}$, one column per step $n\in\{0;1;2;5;10;30\}$. The three rows start from the same cloud. Dashed circles, at $n=0$ only: radii $1$ and $2$. Last column: one independent sample of $\gamma$ of the same size, the same in every row.}
		\label{fig:moons}
	\end{figure}

	Finally, Figure \ref{fig:moons} shows the flow in dimension two, with $N=1024$, from the two moons.
	Along a row, the cloud spreads and converges towards $\gamma$.
	After a few steps, its points are arranged far more regularly than an independent sample of $\gamma$, shown in the last column.
	
	Down a column, the three clouds are at the same step $n$, but at different times $n\tau$.
	So the larger $\tau$, the further a single step moves the cloud towards $\gamma$.
	
	\section{Perspectives}
	\label{sec:conclusion}
	
	The experiments of Section \ref{sec:numerics} agree with the qualitative picture given by the theory.
	The computed clouds follow the Fokker--Planck flow, the error does not accumulate along the iterations, and the clouds stay separated.
	Quantitatively, the proven rates are pessimistic, and the proven budgets are far larger than the ones used in practice.
	Several questions are left open.
	
	\paragraph{Separation of the points.}
	Our bounds rely on Assumption \ref{ass:isotropic packing}, which we do not prove for the clouds produced by the scheme, and which we assume at every step up to an event of small probability (Assumption \ref{ass:standing}).
	In dimension one, it holds for the exact barycentres (Proposition \ref{prop: a priori separation}).
	It transfers to the computed cloud at the cost of the budget of Remark \ref{rem:separation maintenance}.
	Beyond dimension one, the experiments suggest more: the flow creates separation from initial clouds that do not have it, and, in dimension two, its cells become round.
	Proving this would also exclude the strongly elongated cells that our analysis cannot rule out in dimension $d\geq2$.
	
	\paragraph{The rate in $N$.}
	The proven floor is of order $N^{-\frac{1}{2d}}$, up to logarithmic factors, whereas the optimal quantisation of $\gamma$ achieves $N^{-\frac1d}$.
	The square root is lost in the proof of Proposition \ref{prop:merigot generalised} (Appendix \ref{app:merigot}).
	There, the squared distance from a point of a cell to its barycentre is bounded by the diameter of the cell times $\mathrm{diam}(\Omega)$, instead of the squared diameter of the cell.
	
	The experiments suggest that this gap may be an artefact of the proof.
	In dimension one, the measured plateau decreases slightly faster than $N^{-\frac12}$.
	The plateaus measured in dimension $2$, $3$ and $5$ decay at rates close to $N^{-\frac1d}$.
	Over the tested range of $N$, from $2^6$ to $2^{11}$, logarithmic factors cannot be told apart, so these exponents should be read with care.
	
	\paragraph{The budgets.}
	The number of projected SGD updates required by our bounds is of order $N^{3+\frac{7}{2d}}$, up to logarithmic factors (Theorem \ref{thm:budgets}).
	It is far beyond what can be run, and the experiments use much smaller fixed budgets.
	The binding constraint comes from the good event of Proposition \ref{prop:good event}, through Markov's inequality (Remark \ref{rem:budgets}).
	A faster decay of the optimisation gap than the rate of Proposition \ref{prop:pSGD_conv_SD} would lower it.
	
	In practice, the faster variant of Subsection \ref{subsec:fast variant} passes the mass check at sizes $N$ where Algorithm \ref{alg:T}, with a fixed budget, fails it, although none of its changes is covered by our analysis.
	Its warm start, in particular, suggests that the optimisation gap need not be paid again at every step, since consecutive steps solve close problems when the cloud moves little.
	
	\paragraph{Beyond the Gaussian.}
	Subsection \ref{subsec:beyond} describes how the analysis extends to an equilibrium $e^{-V}$, with $V$ strongly convex and smooth.
	Whether Theorem \ref{thm:cv to gaussian} extends to asymptotically strongly convex potentials (Conjecture \ref{conj:beyond}) is open.
	The equilibrium then satisfies a logarithmic Sobolev inequality \cite[Theorem 1.4]{chaintron25}, under which the entropy decays geometrically along the exact JKO iterates.
	However, the stability of the scheme in $W_2$ is only available on bounded time intervals.
	
	\section*{Acknowledgements}
	The authors would like to thank Quentin M\'erigot for the numerous discussions and help he provided.
	The first two authors were financed by the Agence Nationale de la Recherche, through the PEPR PDE-AI project (ANR-23-PEIA-0004).
	The third author has been partially financed by the French government under the France 2030 program, reference ANR-11-IDEX-0003 within the OI H-Code.
	
	\section*{Declarations}
	\paragraph{Use of large language models.}
	The authors used an LLM to assist with proofreading, English translation and implementation of the numerical experiments.
	All numerical results were verified by the authors, who take full responsibility for the content.
	
	\bibliographystyle{plainnat}
	\bibliography{bibi}
	
	
	\newpage
	\appendix
	
	\section{Proof of Theorem \ref{thm:dual_JKO}}\label{app:proof of 2.1}
	
	\begin{proof}
		Write $\mathcal F:=\mathcal F_\mu^\tau$ and, for $\rho\in\pSpace$ and $\psi\in\phiSpace{\mu}$, $\Lambda(\rho,\psi):=\mathcal E(\rho)+\int\psi\d\mu+\int\psi^{c_\tau}\d\rho$. 
		By Kantorovich duality, $\mathcal F(\rho)=\sup_\psi\Lambda(\rho,\psi)$. 
		Since $\mathcal E(\rho)=\mathrm{KL}(\rho\vert\vert\gamma)-\frac d2\ln{2\pi}$, the Gibbs variational principle gives $\inf_\rho\Lambda(\rho,\psi)=-\frac d2\ln{2\pi}-\tilde J^\tau(\psi)$, and this infimum is attained only at the Gibbs measure $\rho_\psi:=Z(\psi)^{-1}e^{-\psi^{c_\tau}}\gamma$. 
		In particular, for every $\rho$ and $\psi$,
		\begin{equation*}
			\mathcal F(\rho)\geq\Lambda(\rho,\psi)\geq-\frac d2\ln{2\pi}-\tilde J^\tau(\psi).
		\end{equation*}
		
		\emph{Point (2).} The functionals $\mathrm{KL}(\cdot\vert\vert\gamma)$ and $W_2(\mu,\cdot)^2$ are lower semi-continuous for the narrow convergence, and so is $\mathcal F$. 
		The sublevel sets of $\mathcal F$ are tight, since those of $\mathrm{KL}(\cdot\vert\vert\gamma)$ are, and they have uniformly bounded second moments, since $W_2(\mu,\cdot)$ is bounded on them. 
		Therefore, a minimising sequence has a narrowly converging subsequence, whose limit belongs to $\pSpace$ and minimises $\mathcal F$. 
		This minimiser $\rho^\star$ is unique, since $\mathrm{KL}(\cdot\vert\vert\gamma)$ is strictly convex and $W_2(\mu,\cdot)^2$ is convex along linear interpolations $(1-t)\rho_0+t\rho_1$.
		
		\emph{Point (3).} Let $\psi^\star\in\phiSpace{\mu}$ be an optimal potential for $\frac{1}{2\tau}W_2(\mu,\rho^\star)^2$ in the dual formulation, which exists by \cite[Theorem 5.10]{villani_old_new}, so that $\Lambda(\rho^\star,\psi^\star)=\mathcal F(\rho^\star)$. 
		It remains to show that $\rho^\star=\rho_{\psi^\star}$, that is, that $\ln{\rho^\star}+V+\psi^{\star,c_\tau}$ is constant almost everywhere. 
		For measures supported on a compact set, this is \cite[Proposition 8.7]{santambrogio_optimal_2015}. On $\R^d$, we proceed in three steps. 
		First, $\rho^\star$ is positive almost everywhere, by the perturbation argument of \cite[Lemma 8.6]{santambrogio_optimal_2015} run towards $\gamma$ instead of the uniform measure. 
		Second, the inner variations of \cite{jordan_variational_1998}, written with the Brenier map from $\rho^\star$ to $\mu$ (so that $\mu$ may be singular), give the Euler--Lagrange equation $\nabla\rho^\star=-\rho^\star\nabla(V+\psi^{\star,c_\tau})$. 
		Third, the convex function $\frac{\|\cdot\|^2}{2\tau}-\psi^{\star,c_\tau}$ is finite $\rho^\star$-almost everywhere, hence finite everywhere since $\rho^\star$ charges every open set; this is the only step without counterpart on a compact domain. 
		Therefore, $\psi^{\star,c_\tau}$ is locally Lipschitz on $\R^d$, and integrating the Euler--Lagrange equation on the whole space gives $\rho^\star=\rho_{\psi^\star}$.
		
		\emph{Point (1) and end of the proof of point (3).} Since $\rho^\star=\rho_{\psi^\star}$ minimises $\Lambda(\cdot,\psi^\star)$,
		\begin{equation*}
			-\frac d2\ln{2\pi}-\tilde J^\tau(\psi^\star)=\Lambda(\rho^\star,\psi^\star)=\mathcal F(\rho^\star)=\inf\mathcal F.
		\end{equation*}
		Together with the inequality above, this proves point (1) and shows that $\psi^\star$ minimises $\tilde J^\tau$. 
		Finally, let $\psi$ be any minimiser of $\tilde J^\tau$. 
		Then $\Lambda(\rho^\star,\psi)\leq\mathcal F(\rho^\star)=-\frac d2\ln{2\pi}-\tilde J^\tau(\psi)=\inf_\rho\Lambda(\rho,\psi)$, so that $\rho^\star$ minimises $\Lambda(\cdot,\psi)$ and $\rho^\star=\rho_\psi$, which is \eqref{eq:gibbs recovery}.
	\end{proof}

	\begin{rem}
		The Gibbs identity can also be obtained by the outer variations of \cite[Proposition 8.7]{santambrogio_optimal_2015}. 
		This requires two properties: the potentials of the perturbed measures must form a relatively compact family and the potential of $\rho^\star$ must be finite everywhere. 
		On a compact set, these two properties follow from the uniform continuity of the cost function. 
		On $\R^d$, the former property can be obtained using Brenier's theorem and the uniqueness of an optimal plan from $\rho^\star$ to $\mu$, whereas the latter one comes from $\rho^\star$ having full support (as in the proof above).
	\end{rem}
	
	\section{Proof of Proposition \ref{prop:merigot generalised}}\label{app:merigot}
	
	\begin{proof}
		The transport plan sending each cell to its barycentre pushes $\rho$ onto $\tilde\nu(X,\theta)$, therefore
		\begin{align*}
			W_2(\rho,\tilde\nu(X,\theta))^2&\leq \sum_{i=1}^N\int_{\mathrm{Lag}_i(X,\theta)} \|y-b_i(X,\theta)\|^2\rho(\dy) \\*
			&= \sum_{i=1}^N\int_{L_{i,\Omega}} \|y-b_i(X,\theta)\|^2\rho(\dy)+\sum_{i=1}^N\int_{L_{i,\Omega^c}} \|y-b_i(X,\theta)\|^2\rho(\dy),
		\end{align*}
		where $L_{i,\Omega}:=\mathrm{Lag}_i(X,\theta)\cap\Omega$ and $L_{i,\Omega^c}:=\mathrm{Lag}_i(X,\theta)\setminus\Omega$. The work of \cite{merigot21} tackles the former term, which is bounded above by
		\begin{equation*}
			\sum_{i=1}^N\int_{L_{i,\Omega}} \|y-b_i(X,\theta)\|^2\rho(\dy) \leq c_p\frac{2^{2d-1}}{\omega_{d-1}}\left(\mathrm{diam}(\Omega)+2\right)^{d+1}\left( \frac{\epsilon^{1-d}}{N}+1-\frac{\mathrm{Card}(I_\epsilon(X))}{N} \right).
		\end{equation*}
		We briefly recall their proof here for completeness, adapted to our setting: the mass assumption is relaxed from equal masses to $p_i\leq\frac{c_p}{N}$, and the constant $(\mathrm{diam}(\Omega)+2)^{d+1}$ is slightly larger than the $(\mathrm{diam}(\Omega)+1)^{d+1}$ of \cite[Theorem 3]{merigot21}.
		
		For $t\in[0,1]$, we define $L_i^t:=\mathrm{Lag}_i(X,t\theta)\cap\Omega'$, where $\Omega' := \Omega\oplus B(0,1)$ (here, the symbol $\oplus$ denotes the Minkowski sum). The inequalities defining $\mathrm{Lag}_i(X,\theta)$ are affine in the pair $(y,\theta)$, and $\Omega'$ is convex. Hence, for any $t\in[0,1]$,
		\begin{equation*}
			(1-t)L_i^0\oplus tL_i^1\subseteq L_i^t.
		\end{equation*}
		For $i\in I_\epsilon(X)$, the ball $B(x_i,\frac{\epsilon}{2})$ lies in the Voronoi cell $\mathrm{Lag}_i(X,0)$ of $x_i$, and in $\Omega'$ since $x_i\in\Omega$ and $\frac\epsilon2<1$; so it is contained in $L_i^0$.
		On the other hand, $L_i^1$ contains a segment $S_i$ of length $\mathrm{diam}(L_i^1)\geq\mathrm{diam}(L_{i,\Omega})$, since $L_{i,\Omega}\subset L_i^1$. Hence the previous inclusion with $t=\frac12$ gives
		\begin{equation*}
			\frac12\left( B\Big(x_i,\frac{\epsilon}{2}\Big)\oplus S_i \right) \subseteq L_i^\frac{1}{2},
		\end{equation*}
		from which we deduce
		\begin{equation*}
			2^{-d}\left( \omega_{d-1}\frac{\epsilon^{d-1}}{2^{d-1}}\mathrm{diam}(L_{i,\Omega}) \right) \leq \vert L_i^\frac{1}{2}\vert.
		\end{equation*}
		Since the cells $L_i^\frac{1}{2}$ form a tessellation of $\Omega'$, it follows that
		\begin{equation*}
			\sum_{i\in I_\epsilon(X)}\mathrm{diam}(L_{i,\Omega}) \leq \frac{2^{2d-1}}{\omega_{d-1}}\vert\Omega'\vert\epsilon^{1-d} \leq \frac{2^{2d-1}}{\omega_{d-1}} (\mathrm{diam}(\Omega)+2)^d \epsilon^{1-d},
		\end{equation*}
		where the last inequality uses the isodiametric inequality and $\omega_d\leq2^d$:
		\begin{equation*}
			\vert\Omega'\vert\leq\omega_d\left(\frac{\mathrm{diam}(\Omega')}{2}\right)^d\leq(\mathrm{diam}(\Omega)+2)^d.
		\end{equation*}
		We now bound the distance from a point of a cell to its barycentre.
		Each Laguerre cell is convex, so $b_i(X,\theta)\in\mathrm{Lag}_i(X,\theta)$.
		Combined with the assumption $b_i(X,\theta)\in\Omega$, this gives $b_i(X,\theta)\in L_{i,\Omega}$, hence
		\begin{equation*}
			\|y-b_i(X,\theta)\|\leq\mathrm{diam}(L_{i,\Omega})\qquad\text{for all }y\in L_{i,\Omega}.
		\end{equation*}
		We then use the crude bound
		\begin{equation*}
			\mathrm{diam}(L_{i,\Omega})^2\leq\mathrm{diam}(L_{i,\Omega})\,\mathrm{diam}(\Omega).
		\end{equation*}
		This is the step where the rate $N^{-\frac{1}{2d}}$, rather than $N^{-\frac1d}$, comes from.
		It follows that
		\begin{align*}
			&\sum_{i=1}^N\int_{L_{i,\Omega}} \|y-b_i(X,\theta)\|^2\rho(\dy)\\*
			&\quad= \sum_{i\in I_\epsilon(X)}\int_{L_{i,\Omega}} \|y-b_i(X,\theta)\|^2\rho(\dy) + \sum_{i\not\in I_\epsilon(X)}\int_{L_{i,\Omega}} \|y-b_i(X,\theta)\|^2\rho(\dy) \\*
			&\quad\leq \sum_{i\in I_\epsilon(X)}\underbrace{\rho(L_{i,\Omega})}_{\leq\frac{c_p}{N}}\mathrm{diam}(L_{i,\Omega})\mathrm{diam}(\Omega) + \sum_{i\not\in I_\epsilon(X)} \mathrm{diam}(\Omega)^2\rho(L_{i,\Omega}) \\*
			&\quad\leq \frac{c_p}{N}\mathrm{diam}(\Omega)\sum_{i\in I_\epsilon(X)} \mathrm{diam}(L_{i,\Omega}) + (N-\mathrm{Card}(I_\epsilon(X)))\mathrm{diam}(\Omega)^2\frac{c_p}{N} \\*
			&\quad\leq c_p\frac{2^{2d-1}}{\omega_{d-1}}(\mathrm{diam}(\Omega)+2)^{d+1} \frac{\epsilon^{1-d}}{N}+\mathrm{diam}(\Omega)^2\left(c_p-\frac{c_p\mathrm{Card}(I_\epsilon(X))}{N}\right),
		\end{align*}
		which concludes their proof by using $\mathrm{diam}(\Omega)^2\leq \frac{2^{2d-1}}{\omega_{d-1}}(\mathrm{diam}(\Omega)+2)^{d+1}$ (which holds for all $d\geq 1$).
		
		Now, we just have to control the tail part as well. Since $0\in\Omega$, we can bound $\|y-b_i(X,\theta)\|\leq \|y\|+\mathrm{diam}(\Omega)$. Expanding the square in the tail term yields
		\begin{align*}
			\sum_{i=1}^N\int_{L_{i,\Omega^c}} \|y-b_i(X,\theta)\|^2\rho(\dy) & \leq \sum_{i=1}^N\int_{L_{i,\Omega^c}} \left(\|y\|+\mathrm{diam}(\Omega)\right)^2\rho(\dy) \\*
			&\leq \sum_{i=1}^N\int_{L_{i,\Omega^c}} \left(\|y\|^2+2\mathrm{diam}(\Omega)\|y\|+\mathrm{diam}(\Omega)^2\right)\rho(\dy) \\
			&\leq T_2(\Omega)+2\mathrm{diam}(\Omega)T_1(\Omega)+\mathrm{diam}(\Omega)^2 T_0(\Omega),
		\end{align*}
		which ends the proof.
	\end{proof}
	
	\section{Properties of Gaussian-like measures}\label{app:gaussian}
	
	The next lemma shows that, when restricted to a Laguerre cell, the semi-discrete JKO iterate is a Gaussian $\pN_{X,i}=\mathcal N (\frac{x_i}{1+\tau},\frac{\tau}{1+\tau}I_d)$ scaled by a factor $A_i(X,\theta)/Z_{X,\theta}\leq 1$. We recall that $\pn_{X,i}$ denotes the density (with respect to the Lebesgue measure) of $\pN_{X,i}$.
	
	\begin{lem}\label{lem:structure lemma}
		Let $X\in(\R^d)^N$ and $\theta\in\R^N$. Then,
		\begin{enumerate}
			\item The density of $\tilde\rho_{X,\theta}$ with respect to the Lebesgue measure is
			\begin{equation*}
				\frac{\d\tilde\rho_{X,\theta}}{\dy}(y)=\max_{1 \leq i \leq N} \frac{A_i(X,\theta)}{Z_{X,\theta}}\pn_{X,i}(y),
			\end{equation*}
			with $\frac{A_i(X,\theta)}{Z_{X,\theta}}\in(0;1]$ for all $i$ and for \emph{all} $\theta\in\R^N$;
			\item If $p_i(X,\theta)>0$,
			\begin{equation*}
				b_i(X,\theta)=\mathbb{E}_{Y\sim \pN_{X,i}}\left[Y\vert Y\in\mathrm{Lag}_i(X,\theta)\right]\quad\text{and}\quad \pN_{X,i}(\mathrm{Lag}_i(X,\theta))\geq p_i(X,\theta);
			\end{equation*}
			\item Over all $\R^d$,
			\begin{equation*}
				\frac{\d\tilde\rho_{X,\theta}}{\dy}\leq\sum_{i=1}^N \pn_{X,i} \quad\text{and}\quad \frac{\d\tilde\rho_{X,\theta}}{\dy}\leq(2\pi\sigma^2)^{-\frac{d}{2}}=\left(\frac{1+\tau}{2\pi\tau}\right)^\frac{d}{2}.
			\end{equation*}
		\end{enumerate}
	\end{lem}
	\begin{proof}
		By completing the square, we have
		\begin{equation*}
			e^{\theta_i-c_\tau(x_i,y)}\gamma(y)=A_i(X,\theta) \pn_{X,i}(y)
		\end{equation*}
		that holds over all $\R^d$.
		Since $\exp{\max_i t_i}=\max_i\exp{t_i}$, plugging this identity into the definition of $\tilde\rho_{X,\theta}$ yields the density expression.
		Integrating \eqref{eq:sq completion} over $\R^d$ gives
		\begin{equation*}
			\int_{\R^d} e^{\theta_i-c_\tau(x_i,y)}\gamma(\dy)=A_i(X,\theta).
		\end{equation*}
		Since the maximum under the integral in the definition of $Z_{X,\theta}$ dominates its $i$-th term, we have $Z_{X,\theta}\geq A_i(X,\theta)$ for every index $i$, which implies that $\frac{A_i(X,\theta)}{Z_{X,\theta}}\leq 1$, for all $i$.
		
		The equality $\tilde\rho_{X,\theta}=\frac{A_i(X,\theta)}{Z_{X,\theta}} \pN_{X,i}$ on $\mathrm{Lag}_i(X,\theta)$ follows from the fact that the cell $\mathrm{Lag}_i(X,\theta)$ is exactly the region of $\R^d$ on which the maximum is attained at index $i$. Therefore,
		\begin{equation*}
			b_i(X,\theta)=\frac{1}{p_i(X,\theta)}\int_{\mathrm{Lag}_i(X,\theta)} y\tilde\rho_{X,\theta}(\dy) = \frac{1}{\pN_{X,i}(\mathrm{Lag}_i(X,\theta))}\int_{\mathrm{Lag}_i(X,\theta)} y \pN_{X,i}(\dy).
		\end{equation*}
		Finally, $\pN_{X,i}(\mathrm{Lag}_i(X,\theta))=\frac{Z_{X,\theta}p_i(X,\theta)}{A_i(X,\theta)}\geq p_i(X,\theta)$.
		
		For the third point, the first inequality comes from the fact that a maximum of positive terms is lower than the sum of these terms. The second inequality comes from $\pn_{X,i}(y)\leq (2\pi\sigma^2)^{-\frac{d}{2}}$ for all $y\in\R^d$.
	\end{proof}
	
	\begin{prop}\label{prop:2nd moment tail}
		Let $X\in(\R^d)^N$ and let $r\geq\frac{\max_i\|x_i\|}{1+\tau}$. Then, for all $\theta\in\R^N$ and all $R\geq r+\sigma(\sqrt{d}+1)$, we have
		\begin{equation*}
			\int_{\{\|y\|\geq R\}}\|y\|^2\tilde\rho_{X,\theta}(\dy)\leq (R^2+2\sigma R)\exp{-\frac{(R-r-\sigma\sqrt d)^2}{2\sigma^2}}.
		\end{equation*}
	\end{prop}
	\begin{proof}
		Recall $\sigma^2=\frac{\tau}{1+\tau}$ and let $Y\sim\tilde\rho_{X,\theta}$. By developing the square, the density of $Y$ is proportional to
		\begin{equation*}
			\exp{-\frac{\|y\|^2}{2\sigma^2}+\mathcal V(y)},\qquad\text{where}\quad \mathcal V(y)=\max_i \left\{ \theta_i-\frac{\|x_i\|^2}{2\tau}+\frac{\langle m_i,y\rangle}{\sigma^2} \right\},
		\end{equation*}
		and where we recall that $m_i=\frac{x_i}{1+\tau}$. Since $\|m_i\|\leq r$, we have, for every unit vector $u$ and all $t_2\geq t_1\geq 0$,
		\begin{equation*}
			\mathcal V(t_2 u)-\mathcal V(t_1 u)\leq \frac{r}{\sigma^2}(t_2-t_1).
		\end{equation*}
		We are going to deduce that $\|Y\|$ is stochastically dominated by $r+\sigma\|Z\|$, where $Z\sim\mathcal N(0,I_d)$. Let $U\sim\mathcal U(\mathbb S^{d-1})$ and let $A(t):=\E{e^{\mathcal V(tU)}}$. The above inequality shows that $t\mapsto e^{-\frac{rt}{\sigma^2}}A(t)$ is non-increasing. Switching to polar coordinates, the density $f_{\|Y\|}$ of $\|Y\|$ and the density $f_S$ of $S:=\sigma\|Z\|$ are, for $t>0$, respectively proportional to
		\begin{equation*}
			t^{d-1}e^{-\frac{t^2}{2\sigma^2}}A(t)\qquad\text{and}\qquad t^{d-1}e^{-\frac{t^2}{2\sigma^2}}.
		\end{equation*}
		For $s>0$, their ratio after translation, $\Phi(s):=\frac{f_{\|Y\|}(r+s)}{f_S(s)}$, is therefore a positive multiple of
		\begin{equation*}
			\left(1+\frac rs\right)^{d-1}e^{-\frac{rs}{\sigma^2}}A(r+s).
		\end{equation*}
		The factor $(1+\frac rs)^{d-1}$ is non-increasing, and so is $e^{-\frac{rs}{\sigma^2}}A(r+s)=e^{\frac{r^2}{\sigma^2}}e^{-\frac{r(r+s)}{\sigma^2}}A(r+s)$, by the monotonicity of $t\mapsto e^{-\frac{rt}{\sigma^2}}A(t)$. Therefore $\Phi$ is non-increasing as well. Moreover,
		\begin{equation*}
			\E{\Phi(S)}=\int_0^\infty f_{\|Y\|}(r+s)\d s=\mathbb P(\|Y\|>r)\leq 1.
		\end{equation*}
		Since $\Phi$ is non-increasing and $\one_{\{S>u\}}$ is non-decreasing in $S$, Chebyshev's association inequality gives $\E{\Phi(S)\one_{\{S>u\}}}\leq\E{\Phi(S)}\mathbb P(S>u)$. So, for all $u\geq 0$,
		\begin{align*}
			\mathbb P(\|Y\|>r+u)&=\E{\Phi(S)\one_{\{S>u\}}}\\
			&\leq \E{\Phi(S)}\mathbb P(S>u)\leq\mathbb P(S>u),
		\end{align*}
		showing the stated domination. The Gaussian concentration inequality of Tsirelson, Ibragimov and Sudakov (see for instance \cite[Theorem 5.6]{boucheron13}, applied to the $1$-Lipschitz function $y\mapsto\|y\|$, with $\E{\|Z\|}\leq\sqrt{d}$) yields for $t\geq r+\sigma\sqrt d$
		\begin{equation*}
			\mathbb P(\|Y\|>t)\leq\exp{-\frac{(t-r-\sigma\sqrt d)^2}{2\sigma^2}}.
		\end{equation*}
		To conclude, let $R\geq r+\sigma(\sqrt{d}+1)$ and set $b:=r+\sigma\sqrt d$ as well as $a:=\frac{R-b}{\sigma}\geq 1$, so that the exponent in the statement is $-\frac{a^2}{2}$. Integrating the tails gives
		\begin{align*}
			\int_{\{\|y\|\geq R\}}\|y\|^2\tilde\rho_{X,\theta}(\dy)&=R^2\mathbb P(\|Y\|\geq R)+2\int_R^\infty t\mathbb P(\|Y\|>t)\d t \\
			&\leq R^2e^{-\frac{a^2}{2}}+2\sigma b\int_a^\infty e^{-\frac{s^2}{2}}\d s+2\sigma^2 e^{-\frac{a^2}{2}} \\
			&\leq \left(R^2+\frac{2\sigma b}{a}+2\sigma^2\right)e^{-\frac{a^2}{2}} \\
			&=\left(R^2+\frac{2\sigma R}{a}\right)e^{-\frac{a^2}{2}}\leq(R^2+2\sigma R)e^{-\frac{a^2}{2}},
		\end{align*}
		where we used $\int_a^\infty e^{-s^2/2}\d s\leq a^{-1}e^{-a^2/2}$ then $R=b+\sigma a$ and $a\geq 1$.
	\end{proof}
	
	\section{Propagation of a Gaussian moment}\label{app:moment}
	
	For $a\in(0,1)$, let $f_a(y):=e^{\frac{a\|y\|^2}{2}}$, $M_a(X):=\frac{1}{N}\sum_{i=1}^N f_a(x_i)$ and $K_a:=e^{\frac{ad}{2(1-a)}}$.
	This appendix concerns the projected SGD \eqref{eq:pSGD_SD} with $s=1$, that is, with samples from $\gamma$. 
	Let $a_\tau:=\frac{2}{(1+\tau)(2+\tau)}\in(0,1)$. 
	Since $(1+\tau)^2(2-\sigma^2)=(1+\tau)(2+\tau)$, the first argument of the last minimum defining $B_1^2$ in Lemma \ref{lem:stoch_grads_SD} equals $NM_{a_\tau}(X)$.
	Hence $B_1^2-\frac1N$ is at most $P_1NM_{a_\tau}(X)$ times the first minimum in the definition of $B_1^2$, and controlling $M_{a_\tau}$ along the scheme controls $B_1^2$.
	
	\begin{prop}\label{prop:subgaussian propagation}
		Let $a\in(0,1)$, $X\in(\R^d)^N\setminus\mathbb D_N$ and $\theta\in\R^N$. Let $p_i:=p_i(X,\theta)$, and let $\bar x_i:=b_i(X,\theta)$ be the barycentre of $\tilde\rho_{X,\theta}$ restricted to $\mathrm{Lag}_i(X,\theta)$, with the convention that the terms with $p_i=0$ vanish. Then,
		\begin{equation*}
			\sum_{i=1}^N p_i f_a(\bar x_i)\leq\int f_a\d\tilde\rho_{X,\theta}\leq\frac{\sum_{i=1}^N p_i f_a(x_i)+2\tau(1-a) K_a}{1+2\tau(1-a)}.
		\end{equation*}
	\end{prop}
	\begin{proof}
		The first inequality is Jensen's applied to $f_a$, which is convex, and to $p_i^{-1}\tilde\rho_{X,\theta}$ restricted to $\mathrm{Lag}_i(X,\theta)$.
		
		For the second one, we write $\rho:=\tilde\rho_{X,\theta}$ to lighten the notation. On the interior of $\mathrm{Lag}_i(X,\theta)$, we have $\rho=Z_{X,\theta}^{-1}e^{\theta_i-c_\tau(x_i,\cdot)}\gamma$, hence
		\begin{equation*}
			x_i-y=\tau\nabla\ln{\frac{\rho}{\gamma}}(y)=\tau\left(\frac{\nabla\rho(y)}{\rho(y)}+y\right).
		\end{equation*}
		Since $f_a$ is convex, we have $f_a(x_i)\geq f_a(y)+\langle\nabla f_a(y),x_i-y\rangle$ for such $y$.
		Integrating against $\rho$ over each cell, whose mass is $p_i$, and summing over $i$ gives
		\begin{equation*}
			\sum_{i=1}^N p_i f_a(x_i)\geq\int f_a\d\rho+\tau\int\langle\nabla f_a,\nabla\rho\rangle\dy+\tau\int\langle\nabla f_a(y),y\rangle\rho(\dy)=\int f_a\d\rho-\tau\int\mathcal Lf_a\d\rho,
		\end{equation*}
		where $\mathcal L:=\Delta-\langle y,\nabla\rangle$ is the generator of the Ornstein--Uhlenbeck process.
		The above integration by parts is legitimate since $\rho$ is locally Lipschitz-continuous, and $\rho$ and $\vert\nabla\rho\vert$ are bounded by finite sums of Gaussian functions of variance $\sigma^2<\frac1a$ (by Lemma \ref{lem:structure lemma}), against which $f_a$ and its derivatives are integrable, so that the boundary terms on large spheres vanish.
		Since $\nabla f_a(y)=ayf_a(y)$ and $\Delta f_a(y)=(ad+a^2\|y\|^2)f_a(y)$, we have $\mathcal Lf_a=a(d-(1-a)\|y\|^2)f_a$.
		Letting $u:=\frac{a\|y\|^2}{2}$ and $u_\star:=\frac{ad}{2(1-a)}$, we have
		\begin{equation*}
			\mathcal Lf_a+2(1-a)f_a=2(1-a)(1+u_\star-u)e^u\leq 2(1-a)e^{u_\star}=2(1-a) K_a,
		\end{equation*}
		since $u\mapsto(1+u_\star-u)e^u$ is maximal at $u=u_\star$.
		Therefore, $\sum_i p_i f_a(x_i)\geq(1+2\tau(1-a))\int f_a\d\rho-2\tau(1-a)K_a$, which is the second inequality.
	\end{proof}
	
	\begin{cor}\label{cor:subgaussian along scheme}
		Let $a\in(0,1)$ and let $\bar X:=(\bar x_i)_i$ be as in Proposition \ref{prop:subgaussian propagation}.
		\begin{enumerate}
			\item If $p_i(X,\theta)=\frac1N$ for all $i$, then $M_a(\bar X)\leq\frac{M_a(X)+2\tau(1-a)K_a}{1+2\tau(1-a)}\leq\max\{M_a(X);K_a\}$.
			\item On the event $\mathcal E_X$ of Proposition \ref{prop:good event}, with $\theta=\hat\theta_K$, we have
			\begin{equation*}
				M_a(\bar X)\leq(1+2N^{-\frac1d})\frac{M_a(X)+2\tau(1-a)K_a}{1+2\tau(1-a)}.
			\end{equation*}
			In particular, if $2N^{-\frac1d}\leq\tau(1-a)$ and $D\geq2(1+2N^{-\frac1d})K_a$, then $M_a(X)\leq D$ implies $M_a(\bar X)\leq D$.
		\end{enumerate}
	\end{cor}
	\begin{proof}
		The first item is Proposition \ref{prop:subgaussian propagation} with $p_i=\frac1N$, the middle term being a convex combination of $M_a(X)$ and $K_a$. 
		
		In general, $M_a(\bar X)$ is at most $\max_i\frac{1}{Np_i}$ times $\sum_ip_if_a(\bar x_i)$, and $\sum_ip_if_a(x_i)$ is at most $\max_iNp_i$ times $M_a(X)$.
		Proposition \ref{prop:subgaussian propagation} therefore gives
		\begin{equation*}
			M_a(\bar X)\leq\Big(\max_i\frac{1}{Np_i}\Big)\frac{\big(\max_iNp_i\big)M_a(X)+2\tau(1-a)K_a}{1+2\tau(1-a)}.
		\end{equation*}
		
		On $\mathcal E_X$, Proposition \ref{prop:good event} gives $Np_i\in[1-\frac12N^{-\frac1d},1+\frac12N^{-\frac1d}]$, hence $\max_i\frac{1}{Np_i}\leq1+N^{-\frac1d}$, and the product of the two maxima is at most $1+2N^{-\frac1d}$. 
		Finally, the inequality $(1+2N^{-\frac1d})(D+2\tau(1-a)K_a)\leq(1+2\tau(1-a))D$ is equivalent to
		\begin{equation*}
			(1+2N^{-\frac1d})\,2\tau(1-a)K_a\leq\big(2\tau(1-a)-2N^{-\frac1d}\big)D,
		\end{equation*}
		which holds when $2N^{-\frac1d}\leq\tau(1-a)$ and $D\geq2(1+2N^{-\frac1d})K_a$.
	\end{proof}
	
	\begin{rem}\label{rem:subgaussian level}
		For $a=a_\tau$, the level $K_{a_\tau}=e^{\frac{d}{\tau(3+\tau)}}$ is exponential in $\frac1\tau$, whereas the moment $\int f_{a_\tau}\d\gamma=(1-a_\tau)^{-\frac d2}$ of the equilibrium is polynomial in $\frac1\tau$.
		This level cannot be lowered to the latter, since already the exact JKO step of a suitable Gaussian $\mathcal N(m,\frac14I_d)$ whose moment equals $(1-a_\tau)^{-\frac d2}$ increases it by a factor $e^{d\tau+O(\tau^2\ln{\frac1\tau})}$ as $\tau\to0$.
		Since the scheme approximates the JKO step as $N$ grows, the same limitation is expected for the scheme.
		For the continuous flow, by contrast, $\int f_a\d\varrho_t\leq(1-a)^{-\frac d2}\int f_a\d\varrho_0$ for every $t$, and a bound of this form for the scheme would make the constant in $B_1^2$ polynomial in $\frac1\tau$.
	\end{rem}

\end{document}